\pdfoutput=1
\documentclass[12pt,leqno]{amsart}
\usepackage{amssymb,amsmath,amsthm,bm}
\usepackage{graphicx}
\usepackage{color}
\usepackage[bookmarksopen,bookmarksdepth=3,colorlinks,citecolor=red,pagebackref,hypertexnames=true]{hyperref}
\usepackage[msc-links,nobysame,sorted-cites,initials]{amsrefs}
\usepackage[inline]{enumitem}
\setlist[enumerate]{font=\upshape}
\usepackage{mathtools}
\mathtoolsset{showonlyrefs}
\definecolor{darkblue}{RGB}{0,0,160}

\usepackage[lining]{libertine}   
\usepackage{cabin}
\usepackage[libertine]{newtxmath}

\def\d{{\mathrm d}}
\def\e{{\mathrm e}}
\def\dist{\mathrm {dist}}

\def\R {\mathbb{R}}
\def\N {\mathbb{N}}

\def\C {{\mathbb C}}

\def\M {{\mathrm M}}
\def\Z {{\mathbb Z}}

\def\P {\mathbb P}
\def\T {\mathbb T}
\def\ind{\mathbf{1}}

\newcommand{\diam}{\operatorname{diam}}
\newcommand{\osc}{\operatorname{osc}}
\newcommand{\supp}{\operatorname{supp}}

\newcommand{\HM}{\operatorname{HM}}

\newcommand{\B}{\mathcal B}
\newcommand{\Y}{\mathcal Y}

\newcommand{\tr}{\mathsf T}
\newcommand{\bT}{\mathbf T}
\newcommand{\calU}{\mathcal U}
\newcommand{\calD}{\mathcal D}
\newcommand{\Car}{\mathsf C}
\newcommand{\size}{\mathsf s}
\newcommand{\Sm}{\mathsf{Sm}}
\newcommand{\av}[1]{\langle #1\rangle}
\newcommand{\re}{\operatorname{Re}}
\newcommand{\cl}[1]{\overline{#1}}
\newcommand{\ogo}[1]{{\fontencoding{T1}\selectfont\k{#1}}}

 \def\Xint#1{\mathchoice
     {\XXint\displaystyle\textstyle{#1}}%
     {\XXint\textstyle\scriptstyle{#1}}%
     {\XXint\scriptstyle\scriptscriptstyle{#1}}%
     {\XXint\scriptscriptstyle\scriptscriptstyle{#1}}%
     \!\int}
   \def\XXint#1#2#3{{\setbox0=\hbox{$#1{#2#3}{\int}$}
       \vcenter{\hbox{$#2#3$}}\kern-.5\wd0}}
   
   \def\avgint{\Xint-}

\makeatletter
\DeclareRobustCommand\widecheck[1]{{\mathpalette\@widecheck{#1}}}
\def\@widecheck#1#2{%
    \setbox\z@\hbox{\m@th$#1#2$}%
    \setbox\tw@\hbox{\m@th$#1%
       \widehat{%
          \vrule\@width\z@\@height\ht\z@
          \vrule\@height\z@\@width\wd\z@}$}%
    \dp\tw@-\ht\z@
    \@tempdima\ht\z@ \advance\@tempdima2\ht\tw@ \divide\@tempdima\thr@@
    \setbox\tw@\hbox{%
       \raise\@tempdima\hbox{\scalebox{1}[-1]{\lower\@tempdima\box
\tw@}}}%
    {\ooalign{\box\tw@ \cr \box\z@}}}
\makeatother

\newcounter{counter}

\numberwithin{equation}{section}
\numberwithin{counter2}{section}

\newtheorem{theorem}[counter]{Theorem}

\numberwithin{withinsub}{subsection}
\newtheorem{corollary}{Corollary}
\numberwithin{corollary}{counter}
\newtheorem{theoremsub}[corollary]{Theorem}
\newtheorem{theoremAtwo}{Theorem}

\newtheorem{lemma}[subsection]{Lemma} 
 
\newtheorem{proposition}[subsection]{Proposition}

\theoremstyle{definition}
\newtheorem{definition}[subsection]{Definition}
 
\newtheorem*{remark*}{Remark}
\newtheorem*{warn*}{A word of warning}

\newtheorem{remark}[subsection]{Remark} 
 
\theoremstyle{definition}
\newtheorem{question}[subsection]{Question}

 \theoremstyle{plain}

\numberwithin{figure}{section}

\begin{document}

\title[Carleson's theorem in every UMD space]{Carleson's theorem in every UMD space}

\author[F.\ Di Plinio]{Francesco Di Plinio}
\address[F.\ Di Plinio]{Dipartimento di Matematica e Applicazioni ``R.\ Caccioppoli'' \\ \newline\indent Universit\`a di Napoli ``Federico II'', Via Cintia, Monte S.\ Angelo 80126 Napoli, Italy}
\email{\href{mailto:francesco.diplinio@unina.it}{\textnormal{francesco.diplinio@unina.it}}}
\thanks{The author is partially supported by the FRA 2022--2026 Program of University of Napoli Federico II, project ReSinAPAS -- Regularity and Singularity in Analysis, PDEs, and Applied Sciences.}

\subjclass{Primary: 42B20. Secondary: 42A20, 46B20, 46E40}
\keywords{Carleson operator, Fourier series, UMD spaces, superreflexive spaces, time-frequency analysis}
\date{\today}

\begin{abstract}
We prove that the Carleson maximal operator is bounded from $L^p(\mathbb{R};\mathcal{B})$ to $L^p(\mathbb{R})$, $1<p<\infty$, for every UMD Banach space $\mathcal{B}$. By transference, the Fourier series of every $f\in L^p(\mathbb{T};\mathcal{B})$ converges almost everywhere in the norm of $\mathcal{B}$ to $f$. This answers a question of Rubio de Francia in the affirmative. For each fixed $p$ in this range, almost everywhere convergence for every such $f$ characterizes UMD spaces.

The proof has two steps. The first establishes a Bessel-type inequality for single separated tiles in every UMD space. It rests on Clarkson's inequality, which holds after renorming in every superreflexive space, and on a local orthogonality estimate for well separated frequencies, with constant close to one, which uses Dirichlet's simultaneous approximation theorem and is iterated over frequency clusters. We also give a proof of the characterization of superreflexive spaces by this single tile packing property. The second step shows that the single tile packing property suffices for the time-frequency analysis. It yields a size lemma, and pointwise estimates outside exceptional sets, based on phase-space projections of trees, complete the proof. Only the second step requires the UMD property.
\end{abstract}
\maketitle

\section{Introduction}\label{s:intro}
The celebrated result of Carleson \cite{Car66}, see also Hunt \cite{Hun68}, is that the Fourier series of every $f\in L^p(\T)$, $1<p<\infty$, converges almost everywhere to $f$. For functions with values in a complex Banach space $\B$, the uniform boundedness and norm convergence of the Fourier partial sums on $L^p(\T;\B)$ are equivalent to the boundedness of the $\mathcal B$-valued Hilbert transform. The latter, by theorems of Burkholder \cite{Bur83} and Bourgain \cite{Bou83}, is in turn equivalent to the UMD property of $\B$. The Banach space $\B$ is UMD\footnote{The acronym stands for unconditional martingale differences.} if for some, equivalently every, $1<p<\infty$, the UMD constant $\beta_p(\B)$, the least constant in
\[
\Big\|\sum_{k=0}^n\varepsilon_kd_k\Big\|_{L^p(\Omega;\B)}\leq\beta_p(\B)\Big\|\sum_{k=0}^nd_k\Big\|_{L^p(\Omega;\B)}
\]
over all $n\in\N$, $\varepsilon_k\in\{-1,1\}$ and all $\B$-valued martingale difference sequences $\{d_k\}$ on any probability space $\Omega$, is finite. Rubio de Francia \cite{Rubio86}*{Problem 4, p.~220} asked whether the UMD property of $\mathcal B$ suffices for $\mathcal B$-valued almost everywhere convergence, see also \cite{HNVW16}*{Problem O.4, p.~496}.

We answer this question in the affirmative. Let $\Car$ be the Carleson maximal operator, acting on Schwartz functions $f:\R\to\B$ by
\begin{equation}\label{e:carl}
\Car f(x)\coloneqq\sup_{N\in\R}\Big|\int_{-\infty}^N\widehat f(\xi)\e^{ix\xi}\d\xi\Big|_\B,\qquad x\in\R.
\end{equation}
\begin{theorem}\label{t:A}
Let $\B$ be a UMD space and $1<p<\infty$. Then
\[
\|\Car f\|_{L^p(\R)}\lesssim\|f\|_{L^p(\R;\B)},
\]
with constant depending only on $p$ and the UMD constant $\beta_p(\B)$ of $\B$.
\end{theorem}

For $f\in L^1(\T;\B)$, let $S_nf$, $n\in\N$, be the symmetric partial sums of its Fourier series. By transference, see Subsection \ref{ss:pfA}, Theorem \ref{t:A} yields the following corollary.
\begin{corollary}\label{c:T}
Let $\B$ be a UMD space and $1<p<\infty$. Then
\[
\Big\|\sup_{n\in\N}|S_nf|_\B\Big\|_{L^p(\T)}\lesssim\|f\|_{L^p(\T;\B)},
\]
and the Fourier series of every $f\in L^p(\T;\B)$ converges almost everywhere in the norm of $\B$ to $f$.
\end{corollary}
Conversely, almost everywhere convergence for every $f\in L^p(\T;\B)$, for a single $1<p<\infty$, implies that $\B$ is UMD. Thus the last assertion of Corollary \ref{c:T} characterizes UMD spaces. For Fourier integrals on $\R$ with independent endpoints, necessity is due to Hyt\"onen and Lacey \cite{HL13}*{Proposition 2.1}. For the symmetric partial sums on $\T$, Shakhmurov and Shahmurov \cite{SSconv}*{Theorem A} show that convergence in measure along a fixed infinite subsequence, for every continuous $\B$-valued function, already forces the UMD property.

There have been partial results preceding Theorem \ref{t:A}. Rubio de Francia \cite{Rubio86} proved Carleson's theorem for UMD Banach lattices and singled out the case of the Schatten ideals. For arbitrary UMD spaces, Parcet, Soria and Xu \cite{PSX13} proved that $|S_nf|_\B=o(\log\log n)$ almost everywhere for every $f\in L\log^{1+\delta}L(\T;\B)$, $\delta>0$. Hyt\"onen and Lacey \cite{HL13} introduced the Fourier tile type of a Banach space, a Bessel-type inequality for strongly disjoint families of lacunary trees, and showed that UMD together with finite Fourier tile type suffices for Theorem \ref{t:A}. By complex interpolation they verified the latter property for the intermediate UMD spaces $[Y,H]_\theta$, with $Y$ a UMD space, $H$ a Hilbert space and $0<\theta<1$, settling in particular the case of the Schatten ideals. Amenta and Uraltsev \cite{AU22} subsequently obtained variation norm estimates for intermediate UMD spaces, in a range depending on $\theta$.

The proof of Theorem \ref{t:A} is articulated into two main steps. First, we prove a suitable Bessel-type inequality for single tiles. Subsequently, we show that in a UMD space this suffices for Carleson's theorem.

\subsection{The single tile packing property}
A unit tile $u$ is a pair of a dyadic interval $I_u$ and a frequency $\xi_u$. Its size $\size(u;f)$ is the supremum of the $L^\infty$ norms, localized near $I_u$, of adapted smooth Fourier multipliers applied to $f$, with symbols supported in the interval of  reciprocal length to $I_u$ and centered at $\xi_u$, see Subsection \ref{ss:tiles}. The single tile packing property $(\mathsf{SP}_q)$ of Definition \ref{d:SP} is the inequality
\[
\sum_{u\in\calU}|I_u|\lesssim\lambda^{-q}|F|,
\]
whenever $|f|_\B\leq\ind_F$, $|F|<\infty$, and $\calU$ is a finite strongly disjoint collection of unit tiles with $\size(u;f)\geq\lambda>0$.

In the Walsh case, a stronger form of this inequality was proved by Amenta and Uraltsev \cite{AU20}*{Proposition 3.8} for the class of $r$-Hilbertian spaces, in particular covering intermediate UMD spaces. Chang, Jiao, Os\ogo{e}kowski and Wu \cite{CJOW26} recently proved the Walsh inequality in every UMD space, obtained the Walsh counterpart of Theorem \ref{t:A} in variation norm, and showed that UMD spaces have finite Walsh tile type \cite{CJOW26}*{Theorem 1.4}. We had independently obtained the Walsh tile type of UMD spaces and, through it, the Walsh counterpart of Theorem \ref{t:A}, see \cite{DPnote}. The trigonometric counterparts of \cite{CJOW26}*{Corollaries 1.2 and 1.3} are announced there as forthcoming work of Chang, Jiao, Wu and Zhou.

Our first step is the following Fourier counterpart of the single tile inequality.
\begin{theorem}\label{t:B}
Every UMD space has the single tile packing property $(\mathsf{SP}_q)$ for some $2\leq q<\infty$.
\end{theorem}
The proof of Theorem \ref{t:B} starts, as do both Walsh proofs, from Clarkson's inequality, which holds after renorming in every superreflexive space. In the Walsh case, two wave packets with the same spatial interval and sibling frequency intervals agree on one half of the spatial interval and are opposite on the other half. Thus, on passing to the two halves, two coefficients $a,b$ are replaced by $a+b,a-b$, precisely the two terms of Clarkson's inequality. 

An immediate difficulty encountered in the Fourier case is that there is no such rule for restricting two exponentials to a shorter interval.
By Lemma \ref{l:same}, a single local Fourier coefficient of $f$ detects a tile of large size. By duality we are thus led to estimate sums of exponentials with coefficients in $\Y=\B^*$, each exponential restricted to the interval of the corresponding test.
One of the main new points is a local inequality of Zygmund type for separated frequencies. If $\B$ is superreflexive, then, after renorming, for some $1<r<2$ and all sufficiently large $\Lambda$,
\[
\avgint_Z\Big|\sum_j y_j\e^{i\xi_jx}\Big|_\Y^r\d x
\leq\Big(1+\frac C\Lambda\Big)\sum_j|y_j|_\Y^r,\qquad
|\xi_j-\xi_k|\geq\frac{\Lambda}{\ell(Z)},\quad j\neq k.
\]
The point is the constant, arbitrarily close to one independently of the number of frequencies. For a bounded number of frequencies, Dirichlet's theorem on simultaneous approximation supplies a short translation which approximately changes the signs of some of the exponentials and leaves the others nearly unchanged. Passing below the exponent of the dual Clarkson inequality removes the restriction on the number of frequencies, see Proposition \ref{p:room}.

The other new point is how to iterate this inequality without loss. Two frequencies which are well separated on $Z$ may be indistinguishable on a subinterval of $Z$. We first split the tests into collections of bounded overlap and separated scales. In each we retain at least a third of the total length, by Lemma \ref{l:clean}, in such a way that on each interval of the induction the frequencies split into clusters. Within a cluster the relative phases are essentially constant, while distinct clusters are sufficiently far apart for the preceding inequality to apply. As the spatial intervals get shorter, old clusters may merge and each new tile enters as a cluster by itself.
For $|y_j|_\Y\leq1$, let $G_\theta$ stand for the sum over the frequencies of a cluster $\theta$. We assign to $\theta$ on $Z$ the energy
\[
\mathcal E_Z(\theta)\coloneqq |Z|+\int_Z|G_\theta|_\Y^r.
\]
The use of the summand $|Z|$ is best seen when two clusters merge. We then have one copy of $|Z|$ to spare. If the separation is large enough in terms of the overlap, this suffices to absorb both the error in freezing the relative phases and the loss in the preceding inequality, see Lemma \ref{l:energy}. Therefore, when the clusters on $Z$ merge at smaller scales, the sum of the energies on $Z$ does not exceed its value at the scale $\ell(Z)$.
It is important here that all the subintervals of $Z$ at the next step have the same length. The old frequencies are then grouped in the same way on each of them, so that, summing over the subintervals first, we are back on $Z$ and may use the preceding comparison. Thus, in the inductive inequality \eqref{e:IH} of Proposition \ref{p:synth}, each tile $u$ contributes at most $2|I_u|$ when it first appears, and nothing further when its cluster merges with others.

\subsection{From single tile packing to the Carleson operator}
For $\B=\C$ the second step gives a proof of the Carleson theorem in which the size of a tree is the supremum of sizes of single tiles. There is no energy lemma for trees and no bound on the overlap of trees. In the Walsh case, arguments of this kind occur in the work of Demeter and the author \cite{DDP13}*{Section 4} and in \cite{DP14}*{Section 3}. For the passage to Walsh tile type and tree estimates in UMD spaces, see Hyt\"onen, Lacey and Parissis \cite{HLP14} and Amenta and Uraltsev \cite{AU20}.

In the Fourier case the scalar bounds of Fragkos and the author \cite{DPF25} use the almost orthogonality of trees of Lacey and Thiele \cite{LT00}, together with a multi-frequency Calder\'on--Zygmund decomposition in the spirit of Nazarov, Oberlin and Thiele \cite{NOT10}. We use the tile operators of Li, Martikainen, Vuorinen and the author \cite{DLMV}, introduced there in the study of the bilinear Hilbert transform in intermediate UMD spaces. In place of the energy lemma \cite{DLMV}*{Lemma 3.13}, where the interpolation assumption enters, we use the size lemma of Proposition \ref{p:size}, a consequence of $(\mathsf{SP}_q)$. The resulting bound for the model sums is Proposition \ref{p:model}.

\subsection{New technical points}
\subsubsection*{Model sums without tails}
In \eqref{e:model} the input of a bitile is localized in frequency and the output is cut off sharply to its spatial interval. On complete collections the spatial indicators at a given frequency interval sum to one on the top interval, so that only an average in frequency is needed to recover the operator, see Lemma \ref{l:average}. On a level of the size decomposition, at each point, the longest contributing bitile selects a tree containing all the other contributing bitiles, see Lemma \ref{l:onetree}.

\subsubsection*{Trees as maximal truncations}
The removal of the preceding levels leaves no gaps in the spatial scales of a tree reaching a given point, among those occurring in the tree, see Lemma \ref{l:nested}. Freezing the multipliers at the top frequency of the tree reduces its model sum, up to errors controlled by the size, to maximal truncations of three fixed Calder\'on--Zygmund multipliers. Their $L^p$ bounds, of order $p$ as $p\to\infty$, yield the exponential estimate of Proposition \ref{p:tree}. It is this exponential decay which allows for an arbitrary finite packing exponent $q$ in the summation of the levels, see Lemma \ref{l:sum}.

\subsubsection*{A projection bounded by single tile sizes}
We apply these multipliers to a smooth frequency truncation of $f$ at the top frequency, stopped at the last scale reached by the tree at each point. The truncations are themselves multipliers of unit tiles near the tree, whence the bound by the size. Correcting the integral of the error at each cut, as in \cite{DLMV}*{Section 5.2}, makes the errors seen from larger spatial scales summable, see Proposition \ref{p:psp}.

The pointwise estimates outside exceptional sets follow the scheme of \cites{DP14,DDP14}, see also Demeter \cite{Dem15}*{Section 4} for the Walsh case. In the Fourier setting of Demeter, Lacey, Tao and Thiele \cite{DLTT08}, the tails of the wave packets require control of the overlap of dilates of the top intervals. Here the model sum of each tree vanishes off its top interval. The Fourier phase-space projection goes back to Muscalu, Tao and Thiele \cite{MTT02}. For a construction in arbitrary dimension, also common to lacunary and non-lacunary trees, see Fraccaroli, Saari and Thiele \cite{FST22}.

\subsection{Complements}\label{ss:compl}
The proof of Theorem \ref{t:A} applies to the maximally modulated H\"or\-man\-der--Mihlin multipliers. For $m:\R\setminus\{0\}\to\C$ of class $\mathcal C^{N_1+1}$, with $N_1$ as in Subsection \ref{ss:not}, let
\[
\|m\|_{\HM}\coloneqq\sup_{0\leq\alpha\leq N_1+1}\sup_{\xi\neq0}|\xi|^\alpha\left|\partial^\alpha m(\xi)\right|,\qquad\Car_mf(x)\coloneqq\sup_{N\in\R}\Big|\int_\R\widehat f(\xi)m(\xi-N)\e^{ix\xi}\d\xi\Big|_\B,
\]
the latter for $\|m\|_{\HM}<\infty$ and Schwartz functions $f:\R\to\B$. The Carleson operator \eqref{e:carl} is $\Car_m$ with $m=\ind_{(-\infty,0)}$.
\begin{theoremAtwo}\label{t:HM}
Let $\B$ be a UMD space, $1<p<\infty$ and $\|m\|_{\HM}<\infty$. Then
\[
\|\Car_mf\|_{L^p(\R)}\lesssim\|m\|_{\HM}\|f\|_{L^p(\R;\B)}.
\]
\end{theoremAtwo}
For instance, taking $m(\xi)=|\xi|^{i\gamma}$, $\gamma\in\R$, yields
\[
\Big\|\sup_{N\in\R}\Big|\int_\R\widehat f(\xi)|\xi-N|^{i\gamma}\e^{i\cdot\xi}\d\xi\Big|_\B\Big\|_{L^p(\R)}
\lesssim(1+|\gamma|)^{N_1+1}\|f\|_{L^p(\R;\B)}.
\]
As soon as $\gamma\neq0$ the multiplier of a bitile depends on the modulation frequency, whence the freezing argument of Subsection \ref{ss:tree}. In the scalar case, for smooth symbols, see the sparse bounds of Fragkos and the author \cite{DPF25}*{Theorem B}. For the weighted inequalities deduced from a weak type bound for a maximally modulated singular integral, see Grafakos, Martell and Soria \cite{GMS05}.

The single tile packing property in fact characterizes superreflexive spaces.
\begin{theoremsub}\label{t:sr}
A Banach space has the single tile packing property $(\mathsf{SP}_q)$ for some $2\leq q<\infty$ if and only if it is superreflexive.
\end{theoremsub}
Shakhmurov and Shahmurov \cite{SSconv}*{Theorem B} also prove this characterization, using the truncated counting estimate of the first version of this article. The link in both directions is a Littlewood--Paley characterization of martingale cotype, see Xu \cite{Xu98}, Mart\'inez, Torrea and Xu \cite{MTX06}, and Hyt\"onen and Merikoski \cite{HM19}. In Subsection \ref{ss:sr} we use it to replace the only appeal to the UMD property in the proof of Theorem \ref{t:B}, in Lemma \ref{l:fat}. Thus the UMD property is needed only in the passage from single tile packing to Theorem \ref{t:A}.

Finally, the maximal inequalities of Theorems \ref{t:A} and \ref{t:HM} pass to closed subspaces and to quotients with the same constants, see Subsection \ref{ss:subq} for this and the dependence on the UMD constant $\beta_p(\B)$. Thus Theorem \ref{t:A} was already known for subquotients of UMD Banach lattices and of intermediate UMD spaces. The Kalton--Peck space $Z_2$ of \cite{KP79} is such a subquotient, although, according to Shakhmurov and Shahmurov \cite{SS26}*{Theorem 1.1}, it is not itself isomorphic to an intermediate UMD space.
\begin{question}\label{q:subq}
Is every UMD space isomorphic to a subquotient of an intermediate UMD space?
\end{question}
Whatever the answer, the proof of Theorem \ref{t:A} uses no representation of $\B$.

\subsection{Structure of the article}
Section \ref{s:def} contains the definitions. Section \ref{s:model} introduces the model sums and deduces Theorems \ref{t:A} and \ref{t:HM} and Corollary \ref{c:T} from Proposition \ref{p:model} and Theorem \ref{t:B}. Section \ref{s:imrn} collects the lemmas from \cite{DLMV}. Sections \ref{s:orth} and \ref{s:pack} contain the proof of Theorem \ref{t:B}, the former the local orthogonality estimates and the latter the selection of clean collections, the induction on clusters and the packing argument. Section \ref{s:size} deduces the size lemma from the single tile packing property \eqref{e:SP}. Section \ref{s:pw} proves Proposition \ref{p:model} by pointwise estimates outside exceptional sets. Section \ref{s:compl} contains the proof of Theorem \ref{t:sr} and the discussion of subquotients.
\section{Definitions}\label{s:def}
\subsection{Notation}\label{ss:not}
Throughout, $\B$ is a complex Banach space with norm $|\cdot|_\B$. For an $\B$-valued function $f$ on $\R$, we write $|f|_\B$ for the function $x\mapsto|f(x)|_\B$, and $\M$ is the Hardy--Littlewood maximal function. The center and the length of an interval $I$ are $c(I)$ and $\ell(I)$, and $AI$ is the interval with the same center and length $A\ell(I)$. We use the Japanese bracket notation $\av x\coloneqq(1+|x|^2)^{\frac12}$, and, for an interval $I$, $0<p<\infty$ and a scalar function $f$, the averages
\[
\langle f\rangle_{p,I}\coloneqq\left(\frac1{|I|}\int_I|f|^p\right)^{\frac1p}.
\]
For $\Lambda>0$, a finite set $\Xi\subset\R$ is \emph{$\Lambda$-separated} if $|\xi-\xi'|\geq\Lambda$ for all $\xi\neq\xi'\in\Xi$, and a finite family $(\xi_j)$ of real numbers is $\Lambda$-separated if $|\xi_j-\xi_k|\geq\Lambda$ for all indices $j\neq k$. With the normalization of the Fourier transform
\[
\widehat f(\xi)\coloneqq\frac1{2\pi}\int_\R f(x)\e^{-ix\xi}\d x,\qquad\xi\in\R,
\]
the Fourier multiplier with scalar symbol $m$, and its trivial extension to $\B$-valued functions, act on Schwartz functions by
\[
T_mf(x)\coloneqq\int_\R\widehat f(\xi)m(\xi)\e^{ix\xi}\d\xi,\qquad x\in\R.
\]
We adapt the classes of \cite{DLMV}*{Section 2.2}. For an interval $I$, the class $X_I$ consists of the real smooth functions $\chi$ with
\[
\supp\widehat\chi\subset\Big[-\frac\delta{\ell(I)},\frac\delta{\ell(I)}\Big],\qquad\Big\langle\frac{x-c(I)}{\ell(I)}\Big\rangle^{-N_0}\leq\chi(x)\leq C\Big\langle\frac{x-c(I)}{\ell(I)}\Big\rangle^{-N_0},
\]
and the class $\Psi_I$ is defined by the same Fourier support condition and by the upper bound for $|\psi|$ only. For a frequency interval $\omega$, the class $M_\omega$ consists of the functions $m\in\mathcal C^{N_1}(\R)$ with
\[
\supp m\subset\omega,\qquad\sup_{0\leq\alpha\leq N_1}\ell(\omega)^\alpha\|\partial^\alpha m\|_\infty\leq1.
\]
The parameters of the classes are fixed throughout as
\[
N_0\coloneqq100,\qquad N_1\coloneqq N_0+30,\qquad0<\delta<\tfrac1{10},
\]
with $C$ sufficiently large. The class $X_I$ is nonempty. Indeed, let $\eta$ be a nonnegative Schwartz function of integral one with $\supp\widehat\eta\subset[-\delta,\delta]$, for instance the normalized square of a real band-limited Schwartz function. The weighted moments of $\eta$ give the upper bound, and the mass of $\eta$ on a fixed bounded set the lower bound, in
\[
\eta*\av\cdot^{-N_0}\simeq\av\cdot^{-N_0},
\]
so that a suitable multiple of a rescaled translate of the left hand side belongs to $X_I$. Convolution with a smooth reproducing kernel shows that, for all $\alpha\geq0$,
\[
\left|\partial^\alpha\chi(x)\right|\lesssim_\alpha\ell(I)^{-\alpha}\Big\langle\frac{x-c(I)}{\ell(I)}\Big\rangle^{-N_0},\qquad x\in\R,\quad\chi\in X_I.
\]
All interval partitions use half-open intervals. Let $\calD$ be the standard dyadic grid of $\R$, and $J\coloneqq10$. For $j\in\Z$ let
\[
\calD_j\coloneqq\left\{I\in\calD:\ell(I)=2^{-Jj}\right\}.
\]
The intervals of $\calD_j$, $j\in\Z$, are termed $J$-dyadic. Consecutive $J$-dyadic scales are $J$ generations apart, and this gap gives inclusions between the frequency windows of different scales, see  \eqref{e:windows}. Implicit constants may depend on $\B$, the parameters of the classes and fixed exponents. When the dependence on a varying exponent is displayed, the implicit constant is uniform in that exponent. For $A,B>0$, the assumption $A\gg_pB$, or $B\ll_pA$, means that $A\geq CB$ for a sufficiently large constant $C$ depending on the parameters $p$ only; without subscript, $C$ may depend on the same quantities as the implicit constants.

\subsection{Unit tiles and sizes}\label{ss:tiles}
A \emph{unit tile} is a pair $u=(I_u,\xi_u)$ of an interval $I_u\in\calD$ and a frequency $\xi_u\in\R$. Its frequency interval and its \emph{size} with respect to $f\in L^\infty(\R;\B)$ are
\[
\omega_u\coloneqq\left[\xi_u-\frac1{2\ell(I_u)},\xi_u+\frac1{2\ell(I_u)}\right),\qquad\size(u;f)\coloneqq\sup_{\zeta\in X_{I_u}}\sup_{m\in M_{\omega_u}}\left\|\zeta T_mf\right\|_{L^\infty(\R;\B)}.
\]
These are the tile \cite{DLMV}*{(3.8)}, and the quantity \cite{DLMV}*{(3.9)} with exponent $\infty$ and no vanishing condition on the multiplier. When $m\in M_{\omega_u}$, the kernel $k_m$ of $T_m$ satisfies
\[
|k_m(z)|\lesssim\frac{1}{|I_u|}\left\langle\frac {z}{\ell(I_u)}\right\rangle^{-N_1},\qquad z\in\R.
\]
Fix $z_0\in AI_u$. Enlarging the interval of radius $2^h\ell(I_u)$ centered at $x$ so that it contains $z_0$, and summing over $h\geq0$,
\[
\left|T_mf(x)\right|_\B\lesssim\sum_{h\geq0}2^{-h(N_1-1)}\left(1+\frac{|x-z_0|}{2^h \ell(I_u)}\right)\M(|f|_\B)(z_0)\lesssim\left\langle\frac{x-z_0}{\ell(I_u)}\right\rangle\M(|f|_\B)(z_0),\qquad x\in\R.
\]
Multiplying by $\zeta\in X_{I_u}$ yields, for every $A\geq1$,
\begin{equation}\label{e:max}
\size(u;f)\lesssim\inf_{AI_u}\M(|f|_\B),
\end{equation}
with implicit constant depending on $A$. As the functions of $X_{I_u}$ are bounded below,
\begin{equation}\label{e:poly}
\left|T_mf(x)\right|_\B\leq\size(u;f)\Big\langle\frac{x-c(I_u)}{\ell(I_u)}\Big\rangle^{N_0},\qquad x\in\R,\quad m\in M_{\omega_u}.
\end{equation}

\subsection{Bitiles, tops and trees}\label{ss:trees}
Let $\Omega=\bigcup_{j\in\Z}\Omega_j$ be a collection of dyadic intervals such that the intervals of $\Omega_j$ have length $2^{Jj}$ and
\begin{equation}\label{e:sepO}
\dist(\omega,\omega')\geq2^{J+10}\ell(\omega),\qquad\omega\neq\omega'\in\Omega_j.
\end{equation}
A \emph{bitile} is a pair $P=(I_P,\omega_P)\in\calD_j\times\Omega_j$, $j\in\Z$. We write
\[
\omega_{P_2}\coloneqq\omega_P+6\ell(\omega_P),
\]
so that $P_1\coloneqq I_P\times\omega_P$ and $P_2\coloneqq I_P\times\omega_{P_2}$ are tiles in the sense of \cite{DLMV}*{Section 2.2}.

Let $\rho\coloneqq2^6$. For a frequency interval $\omega$ we write
\[
\omega^\circ\coloneqq24\omega,\qquad\cl\omega\coloneqq(24+20\rho)\omega.
\]
A \emph{top} is a pair $t=(I_t,\xi_t)$ of a $J$-dyadic interval and a frequency. For a collection $\P$ of bitiles and a top $t$ let
\begin{equation}\label{e:Pt}
\P(t)\coloneqq\left\{P\in\P:I_P\subset I_t,\ \xi_t\in\cl{\omega_P}\right\},\qquad\P^\circ(t)\coloneqq\left\{P\in\P:I_P\subset I_t,\ \xi_t\in\omega_P^\circ\right\}.
\end{equation}
A \emph{tree} with top $t$ is a finite collection $\tr$ of bitiles with $\tr=\tr^\circ(t)$. The windows $\omega_P^\circ$ play the role of the intervals $\cl{\omega_{P_k}}$ of \cite{DLMV}*{Section 3.1}, and are narrower. For a tree $\tr$ let
\[
\tr(j)\coloneqq\left\{P\in\tr:\ell(I_P)=2^{-Jj}\right\},\qquad\mathbf j_\tr\coloneqq\left\{j\in\Z:\tr(j)\neq\varnothing\right\},\qquad E_j(\tr)\coloneqq\bigcup_{P\in\tr(j)}I_P.
\]
By \eqref{e:sepO}, the bitiles of $\tr(j)$ have the same frequency interval, which we denote by $\omega(j)$; this is property g1.\ of \cite{DLMV}*{Section 3.1}. The tree $\tr$ is \emph{nested} if
\begin{equation}
\label{e:nested}
E_{j'}(\tr)\subset E_j(\tr),\qquad j<j',\quad j,j'\in\mathbf j_\tr,
\end{equation}
which is property g2.\ of \cite{DLMV}*{Section 3.1}.
The two windows have different roles. Trees, and the sizes of Subsection \ref{ss:SP}, are defined with the narrow windows $\omega_P^\circ$. The size lemma of Section \ref{s:size} removes the collections $\P(t)$, defined with the wide windows $\cl{\omega_P}$, which collect the bitiles of large single tile size. Thus the sizes of the next level are measured with the same windows $\omega_P^\circ$, and no width is lost in the iteration, see Proposition \ref{p:levels}. The wide window is the narrow one enlarged by $10\rho\ell(\omega)$ on each side, which bounds the frequency displacement between a unit tile near a bitile $P$ and a selected tile above it in the proof of Proposition \ref{p:size}.

The scale gap gives the following two inclusions between windows of different scales, under the indicated intersection hypotheses. Let $\omega$ and $\omega'$ be frequency intervals with $\ell(\omega')\geq2^J\ell(\omega)$, as for two bitiles $P$ and $P'$ with $I_{P'}\subsetneq I_P$. Then
\begin{equation}\label{e:windows}
\cl\omega\subset(\omega')^\circ\quad\textrm{if }\left(\omega+6\ell(\omega)\right)\cap\left(\omega'+6\ell(\omega')\right)\neq\varnothing,\qquad\cl\omega\subset\cl{\omega'}\quad\textrm{if }\omega^\circ\cap(\omega')^\circ\neq\varnothing.
\end{equation}
Indeed, let $\eta$ be a common point of the two intervals in question. Then $|\eta-c(\omega)|\leq12\ell(\omega)$, while $|\eta-c(\omega')|$ is at most $7\ell(\omega')$ in the first case and $12\ell(\omega')$ in the second. As $24+10\rho<2^J$, each $\zeta\in\cl\omega$ satisfies
\[
|\zeta-c(\omega')|\leq(12+10\rho)\ell(\omega)+|\eta-c(\omega)|+|\eta-c(\omega')|<\ell(\omega')+|\eta-c(\omega')|,
\]
which is less than $8\ell(\omega')$ in the first case and less than $13\ell(\omega')$ in the second, as required.

\subsection{The single tile packing property}\label{ss:SP}
The unit tiles near a bitile $P$ at the frequency $\xi$ are
\[
\calU(P,\xi)\coloneqq\left\{(I,\xi):I\in\calD,\ I\cap I_P\neq\varnothing,\ \ell(I)\geq\rho^{-1}\ell(I_P)\right\}.
\]
Their spatial intervals are the dyadic intervals which contain $I_P$, and the dyadic subintervals of $I_P$ of length at least $\rho^{-1}\ell(I_P)$. The frequency intervals of the shortest ones have length $\rho\ell(\omega_P)$ and, by the choice of $\rho$, they contain $\omega_P$ whenever $\xi\in\omega_P^\circ$. Those whose intervals contain $I_P$ are essentially the tiles \cite{DLMV}*{(3.8)} of the single tile overlapping trees of \cite{DLMV}*{Section 3.2}, see also \cite{DLMV}*{Lemma 3.11}, while the shorter ones have no counterpart there. Together, they control the truncations at the top frequency in Lemma \ref{l:trunc}. The \emph{size} of a tree $\tr$ with top $t$, and the \emph{single tile size} of a bitile $P$, are
\[
\size(\tr;f)\coloneqq\sup_{P\in\tr}\sup_{u\in\calU(P,\xi_t)}\size(u;f),\qquad\size^\star(P;f)\coloneqq\sup_{\xi\in\omega_P^\circ}\sup_{u\in\calU(P,\xi)}\size(u;f).
\]
The size of an empty tree is zero. The size of a nonempty tree involves its top frequency only, and
\begin{equation}\label{e:sizeT}
\size(\tr;f)\leq\sup_{P\in\tr}\size^\star(P;f),\qquad\left\|\ind_{I_P}T_mf\right\|_{L^\infty(\R;\B)}\lesssim\size^\star(P;f),\quad m\in M_{\omega_P},
\end{equation}
the latter as $M_{\omega_P}$ is the class of multipliers of the unit tile $(I_P,c(\omega_P))\in\calU(P,c(\omega_P))$. The sizes take the place of the energies \cite{DLMV}*{(3.10)}. These combine the quantities \cite{DLMV}*{(3.9)} at the tiles \cite{DLMV}*{(3.8)}, compared with the sizes of unit tiles in Subsection \ref{ss:tiles}, and the localized $L^q$ norms \cite{DLMV}*{(3.7)} of tree operators. The latter have no counterpart in the sizes: the tree operators are estimated in Section \ref{s:pw}, through the phase-space projection.
\begin{definition}\label{d:SP}
Let $\lambda>0$. A finite collection $\calU$ of unit tiles is \emph{$\lambda$-heavy}, with respect to a function $f\in L^\infty(\R;\B)$, if $\size(u;f)\geq\lambda$ for all $u\in\calU$, and \emph{strongly disjoint} if
\[
u\neq u'\in\calU,\quad\ell(I_{u'})\leq\ell(I_u),\quad|\xi_u-\xi_{u'}|\leq10\ell(I_{u'})^{-1}\implies I_{u'}\cap3I_u=\varnothing.
\]
Let $2\leq q<\infty$. The space $\B$ has the \emph{single tile packing property} of exponent $q$ if
\begin{equation}\label{e:SP}\tag{$\mathsf{SP}_q$}
\sum_{u\in\calU}|I_u|\lesssim\lambda^{-q}|F|
\end{equation}
whenever $F\subset\R$ has finite measure, $|f|_\B\leq\ind_F$, $\lambda>0$, and $\calU$ is a $\lambda$-heavy strongly disjoint collection of unit tiles.
Note that the property \eqref{e:SP} does not depend on the choice of an equivalent norm on $\B$.
\end{definition}

\section{Reduction to the model sums}\label{s:model}
For each $\omega\in\Omega$ and $\eta\in3(\omega+6\ell(\omega))$ let $m_\omega(\cdot,\eta)\in M_\omega$, with
\begin{equation}\label{e:lip}
\ell(\omega)\left(m_\omega(\cdot,\eta)-m_\omega(\cdot,\eta')\right)\in|\eta-\eta'|M_\omega,\qquad\eta,\eta'\in3(\omega+6\ell(\omega)),
\end{equation}
and write $m_P\coloneqq m_{\omega_P}$ for a bitile $P$. Let $N:\R\to\R$ be a measurable function. The \emph{model sum} of a finite collection $\P$ of bitiles is
\begin{equation}\label{e:model}
\Car_\P f(x)\coloneqq\sum_{P\in\P}\ind_{I_P}(x)\ind_{\omega_{P_2}}(N(x))T_{m_P(\cdot,N(x))}f(x).
\end{equation}
A summand is zero if $N(x)\notin\omega_{P_2}$, even where $m_P(\cdot,N(x))$ is not defined. The multiplier of a bitile depends on the frequency $N(x)$, with the Lipschitz regularity \eqref{e:lip} at the frequency scale of the bitile, the counterpart of the adaptedness condition (v) of Bakas, Parissis, Roncal and the author \cite{BDPPR24}*{Section 5.2.3}. The Carleson operator only requires multipliers independent of $\eta$, see Subsection \ref{ss:pfA}. The collection $\P$ is \emph{complete} if
\[
\P=\left\{(I,\omega):\omega\in\Omega',\ I\in\calD,\ \ell(I)\ell(\omega)=1,\ I\subset I_0\right\}
\]
for some finite $\Omega'\subset\Omega$ and some $J$-dyadic interval $I_0$; these are the bitile analogues of the collections of \cite{DLMV}*{Section 2.3}. All estimates below are uniform in $\Omega$, in the multipliers $m_\omega$ and in $N$.

\subsubsection*{Sharp cutoffs}
The multiplier $m_P(\cdot,\eta)$ depends on $\omega_P$ and $\eta$ only, and $T_{m_P(\cdot,\eta)}$ is not localized near $I_P$. It is a convolution operator, whose kernel is concentrated at the spatial scale $\ell(I_P)=\ell(\omega_P)^{-1}$, by the kernel bound of Subsection \ref{ss:tiles}. The term of $P$ in \eqref{e:model} is localized to $I_P$ by the sharp cutoff $\ind_{I_P}$ alone. Note that if $\P$ is complete, for each $\omega\in\Omega'$ with $\ell(\omega)\ell(I_0)\geq1$, the intervals $I$ with $(I,\omega)\in\P$ partition $I_0$, so that
\[
\Car_\P f(x)=\sum_{\substack{\omega\in\Omega'\\ \ell(\omega)\ell(I_0)\geq1}}\ind_{\omega+6\ell(\omega)}(N(x))T_{m_\omega(\cdot,N(x))}f(x),\qquad x\in I_0,
\]
and $\Car_\P f=0$ outside $I_0$. The spatial intervals disappear, and these are the operators averaged in Subsection \ref{ss:pfA}. The cutoffs matter for the subcollections selected in Sections \ref{s:size} and \ref{s:pw}, whose model sums vanish outside the union of their spatial intervals. For instance, the model sum of a tree is supported in the interval of its top, and no tail estimates are needed outside the exceptional sets of Section \ref{s:pw}. 
\begin{remark}For fixed $\eta$, the operators $f\mapsto\ind_{I_P}T_{m_P(\cdot,\eta)}f$ are those of the class $\mathbb S_{P_1}$ of \cite{DLMV}*{Section 2.2}, with a sharp cutoff in place of a function of $\Psi_{I_P}$; as the model sums are linear in $f$, the frequency localization of the cutoffs is not needed.
\end{remark}

Theorem \ref{t:A} is next deduced from a uniform level set estimate for the model sums \eqref{e:model}, proved in Sections \ref{s:size} and \ref{s:pw}.
\begin{proposition}\label{p:model}
Let $\B$ be a UMD space with the property \eqref{e:SP} for some $2\leq q<\infty$. Let $F\subset\R$ be a set of finite measure and $|f|_\B\leq\ind_F$. Then
\begin{equation}\label{e:dist}
\left|\left\{x\in\R:|\Car_\P f(x)|_\B>\lambda\right\}\right|\lesssim
\begin{cases}
\lambda^{-1}\log\left(\e+\lambda^{-1}\right)|F|,&0<\lambda\leq1,\\
\e^{-c\lambda}|F|,&\lambda>1,
\end{cases}
\end{equation}
with $c>0$, uniformly over the complete collections $\P$ and the functions $N$. Consequently, for every $f\in L^p(\R;\B)$,
\[
\|\Car_\P f\|_{L^p(\R;\B)}\lesssim\|f\|_{L^p(\R;\B)},\qquad1<p<\infty.
\]
\end{proposition}

\subsection{Proof of Theorems \ref{t:A}, \ref{t:HM} and Corollary \ref{c:T}}\label{ss:pfA}
Let $\B$ be a UMD space. By Theorem \ref{t:B} and Proposition \ref{p:model}, the model sums are bounded on $L^p(\R;\B)$, $1<p<\infty$, uniformly in the complete collection $\P$, in the function $N$, in the collection $\Omega$ and in the multipliers $m_\omega$. 

Theorem \ref{t:HM} follows from the observation of Lacey and Thiele \cite{LT00} that the symbol $\ind_{(-\infty,N)}$ of the Carleson operator is an average of dilated and translated copies of the symbol of a model sum. The factor $m(\xi-N)$ is carried by the multipliers of the model sums, which depend on $N$. As the spatial intervals disappear from the model sums of complete collections, no average over spatial translations is needed. The detailed proof is as follows. Let
\[
\Omega_j\coloneqq\left\{\left[2^{Jj}2^{J+11}n,2^{Jj}\left(2^{J+11}n+1\right)\right):n\in\Z\right\},\qquad j\in\Z,
\]
let $b_0\geq0$ be a nonzero smooth function supported in $[\frac14,\frac34]$, and
\[
b_\omega\coloneqq cb_0\Big(\frac{\cdot-\inf\omega}{\ell(\omega)}\Big),\qquad\omega\in\Omega,
\]
with $c\ll1$, so that $b_\omega\in M_\omega$. For $\eta\in\R$, $0\leq\kappa\leq J$ and $R\in\N$ let
\[
a^R_{\eta,\kappa}(\xi,N)\coloneqq\sum_{|j|\leq R}\sum_{\omega\in\Omega_j}\ind_{\omega+6\ell(\omega)}\left(2^{-\kappa}N-\eta\right)b_\omega\left(2^{-\kappa}\xi-\eta\right),\qquad\xi,N\in\R.
\]
\begin{lemma}\label{l:average}
At most one term of the sum defining $a^R_{\eta,\kappa}(\xi,N)$ is nonzero. Moreover, with $D\coloneqq2^{J+11}$, there is $c_0>0$ such that
\begin{equation}\label{e:average}
\lim_{R\to\infty}\avgint_0^J\avgint_0^{2^{JR}D}a^R_{\eta,\kappa}(\xi,N)\d\eta\d\kappa=c_0\ind_{(-\infty,N)}(\xi),\qquad\xi\neq N.
\end{equation}
\end{lemma}
\begin{proof}
Let $d\coloneqq N-\xi$. The term of the interval $\omega=[2^{Jj}Dn,2^{Jj}(Dn+1))$ is
\[
cb_0(u)\ind_{[6,7)}\Big(u+\frac d{2^{\kappa+Jj}}\Big),\qquad u\coloneqq\frac{2^{-\kappa}\xi-\eta}{2^{Jj}}-Dn,
\]
and it vanishes unless $\frac14\leq u\leq\frac34$ and $5<2^{-\kappa-Jj}d<7$. The second condition fails for all $j$ if $d\leq0$, and holds for at most one $j$ if $d>0$, while the first one holds for at most one $n$. This proves the first claim, and \eqref{e:average} when $\xi>N$. Let $d>0$. For each $j$, the sum over $n\in\Z$ of the terms of the scale $j$ is a periodic function of $\eta$, of period $2^{Jj}D$, which divides $2^{JR}D$ if $|j|\leq R$. Hence its average over $[0,2^{JR}D]$ is $cD^{-1}G(2^{-\kappa-Jj}d)$, where
\[
G(v)\coloneqq\int_\R b_0(u)\ind_{[6,7)}(u+v)\d u.
\]
As $s=Jj+\kappa$ ranges over $[-JR,J(R+1))$ when $|j|\leq R$ and $\kappa\in[0,J)$, the double average in \eqref{e:average} equals
\[
\frac c{DJ}\int_{-JR}^{J(R+1)}G\left(2^{-s}d\right)\d s,
\]
which increases, as $R\to\infty$, to
\[
\frac c{DJ}\int_\R G\left(2^{-s}d\right)\d s=\frac c{DJ\log2}\int_0^\infty G(v)\frac{\d v}v=\frac c{DJ\log2}\int_\R b_0(u)\log\frac{7-u}{6-u}\d u\eqqcolon c_0>0.\qedhere
\]
\end{proof}
\begin{proof}[Proof of Theorem \ref{t:HM}]
By homogeneity, let $\|m\|_{\HM}=1$. Let $f$ be a Schwartz function and $\nu:\R\to\R$ a measurable function with finite range. Fix $R\in\N$, $\eta\in\R$ and $0\leq\kappa\leq J$. For $\omega\in\Omega$ and $\mu\in3(\omega+6\ell(\omega))$ let
\[
m_\omega(\zeta,\mu)\coloneqq b_\omega(\zeta)m\left(2^\kappa(\zeta-\mu)\right),\qquad\zeta\in\supp b_\omega,
\]
and $m_\omega(\zeta,\mu)\coloneqq0$ otherwise. If $\zeta\in\supp b_\omega$, then $4\ell(\omega)\leq\mu-\zeta\leq8\ell(\omega)$. As $\|m\|_{\HM}=1$, the Leibniz rule shows that, up to a constant factor, these multipliers belong to $M_\omega$ and satisfy \eqref{e:lip}. The change of variable $\xi\mapsto2^{-\kappa}\xi-\eta$ shows that
\[
\int_\R\widehat f(\xi)\e^{ix\xi}a^R_{\eta,\kappa}(\xi,\nu(x))m(\xi-\nu(x))\d\xi=\e^{i\eta z}\sum_{|j|\leq R}\sum_{\omega\in\Omega_j}\ind_{\omega+6\ell(\omega)}(N(z))T_{m_\omega(\cdot,N(z))}f_{\eta,\kappa}(z),
\]
where
\[
z\coloneqq2^\kappa x,\qquad N(z)\coloneqq2^{-\kappa}\nu(2^{-\kappa}z)-\eta,\qquad f_{\eta,\kappa}\coloneqq\e^{-i\eta\cdot}f(2^{-\kappa}\cdot).
\]
As $\nu$ has finite range, only the intervals $\omega$ of a finite collection $\Omega'$ contribute to the right hand side. On each of the $J$-dyadic intervals $[-2^{Jl},0)$ and $[0,2^{Jl})$, the right hand side is $\e^{i\eta z}$ times the model sum of the complete collection of bitiles with frequency intervals in $\Omega'$, once $l$ is sufficiently large. By Proposition \ref{p:model}, letting $l\to\infty$, and by scaling, the left hand side has $L^p(\R;\B)$ norm $\lesssim\|f\|_{L^p(\R;\B)}$, uniformly in $R$, $\eta$, $\kappa$ and $\nu$. By Minkowski's inequality and Fubini's theorem, the same holds for the operator whose symbol is the average of $a^R_{\eta,\kappa}(\xi,\nu(x))m(\xi-\nu(x))$ over $\eta\in[0,2^{JR}D]$ and $\kappa\in[0,J]$. By Lemma \ref{l:average}, and as $|m|\leq1$, these symbols are bounded uniformly in $R$, and they converge to $c_0\ind_{(-\infty,\nu(x))}(\xi)m(\xi-\nu(x))$ for $\xi\neq\nu(x)$ as $R\to\infty$. Dominated convergence in $\xi$ and Fatou's lemma yield
\[
\Big\|\int_{-\infty}^{\nu(\cdot)}\widehat f(\xi)m(\xi-\nu(\cdot))\e^{i\cdot\xi}\d\xi\Big\|_{L^p(\R;\B)}\lesssim\|f\|_{L^p(\R;\B)},
\]
uniformly in $\nu$. Given finitely many rational endpoints, let $\nu(x)$ be one which maximizes the norm of the integral at $x$, with ties broken by a fixed order, so that $\nu$ is measurable. As $m$ is continuous on $\R\setminus\{0\}$, the integral is continuous in its endpoint, and monotone convergence over the finite subsets of $\mathbb Q$ gives the same bound for the supremum over $N\in\R$ of the integrals over $(-\infty,N)$. The reflection $f\mapsto f(-\cdot)$, which replaces $m$ by $m(-\cdot)$ and $N$ by $-N$, gives the same bound for the integrals over $(N,\infty)$, and Theorem \ref{t:HM} follows.
\end{proof}
Theorem \ref{t:A} is the case $m=\ind_{(-\infty,0)}$; the dependence of its constant on $p$ and $\beta_p(\B)$ only is proved in Subsection \ref{ss:subq}. For Corollary \ref{c:T}, we include the short transference argument, see Kenig and Tomas \cite{KT80} for the scalar case. Let $P$ be an $\B$-valued trigonometric polynomial, let $\eta\neq0$ be a Schwartz function with Fourier support in $(-\frac14,\frac14)$, and let $f_\varepsilon\coloneqq\eta(\varepsilon\cdot)P$, $0<\varepsilon<1$. The Fourier transform of $f_\varepsilon$ is supported within $\frac\varepsilon4$ of the integers, so that the multiplier $\ind_{[-n-\frac12,n+\frac12]}$ maps $f_\varepsilon$ to $\eta(\varepsilon\cdot)S_nP$. The maximal operator of these multipliers is bounded by $2\Car$, and Theorem \ref{t:A} yields
\[
\varepsilon\int_\R|\eta(\varepsilon x)|^p\sup_{n\in\N}|S_nP(x)|_\B^p\d x\lesssim\varepsilon\int_\R|\eta(\varepsilon x)|^p|P(x)|_\B^p\d x.
\]
As $\varepsilon\to0$, the two sides converge to $\|\eta\|_{L^p(\R)}^p$ times the averages over a period of the continuous periodic functions $\sup_n|S_nP|_\B^p$ and $|P|_\B^p$. This is the maximal inequality of Corollary \ref{c:T} for $P$, and the corollary follows by the density of the trigonometric polynomials, whose partial sums are eventually constant.

\section{Bernstein's inequality and  singular integrals in Banach spaces}\label{s:imrn}
This section records the auxiliary results from \cite{DLMV} in the notation of Section \ref{s:def}. The first one is \cite{DLMV}*{Lemma 2.6}.
\begin{lemma}\label{l:bern}
Let $R>0$, and let $g$ be an $\B$-valued function on $\R$ whose Fourier transform is supported in an interval of length $2R$. Let $w:\R\to(0,\infty)$ satisfy
\[
A^{-1}\av{R|x-y|}^{-100}\leq\frac{w(x)}{w(y)}\leq A\av{R|x-y|}^{100},\qquad x,y\in\R.
\]
Then, for all $0<\alpha\leq1$,
\[
\|wg\|_{L^\infty(\R;\B)}\lesssim R^\alpha\|wg\|_{L^{\frac1\alpha}(\R;\B)},
\]
with implicit constant depending on $A$ and $\alpha$.
\end{lemma}
\begin{proof}
After a modulation, the Fourier transform of $g$ is supported in $[-R,R]$, so that $g=g*R\psi(R\cdot)$ for a Schwartz function $\psi$ whose multiplier equals one on $[-1,1]$. The upper bound on $w(x)/w(y)$ and H\"older's inequality yield
\[
w(x)|g(x)|_\B\lesssim_A\int_\R\frac{Rw(y)|g(y)|_\B}{\av{R|x-y|}^2}\d y\leq\|wg\|_{L^{\frac1\alpha}(\R;\B)}\Big\|\frac R{\av{R\cdot}^2}\Big\|_{L^{\frac1{1-\alpha}}(\R)}\lesssim R^\alpha\|wg\|_{L^{\frac1\alpha}(\R;\B)},
\]
as claimed.
\end{proof}
As in \cite{DLMV}, the lemma is applied to the weights $w=\zeta\in X_I$ with $R\sim\ell(I)^{-1}$. In particular, for a unit tile $u$, $\zeta\in X_{I_u}$, $m\in M_{\omega_u}$ and $1\leq p\leq\infty$,
\begin{equation}\label{e:bern}
\left\|\zeta T_mf\right\|_{L^\infty(\R;\B)}\lesssim|I_u|^{-\frac1p}\left\|\zeta T_mf\right\|_{L^p(\R;\B)}.
\end{equation}

The second lemma follows from the $T(1)$ theorem for UMD-valued functions of Figiel \cite{Fig90} and of H\"anninen and Hyt\"onen \cite{HH16}*{Corollary 1.7}, as in \cite{DLMV}*{Section 3.2}, where it is stated for the tree operators of that article; we restate it in the form in which it is used here.
\begin{lemma}\label{l:cz}
Let $\B$ be a UMD space, $\xi_0\in\R$ and $A\geq1$. Let $S$ be a linear operator, bounded on $L^2(\R)$ with norm at most $A$, of the form
\[
Sf(x)=\int a(x,\xi)\widehat f(\xi)\e^{ix\xi}\d\xi,\qquad\left|\partial_x^\alpha\partial_\xi^\beta a(x,\xi)\right|\leq A|\xi-\xi_0|^{\alpha-\beta},\quad\xi\neq\xi_0,\quad0\leq\alpha,\beta\leq3.
\]
Then $S$ extends to a bounded operator on $L^p(\R;\B)$, $1<p<\infty$, with norm $\lesssim_{p,\B} A$. Moreover,
\begin{equation}\label{e:czq}
\|Sf\|_{L^p(\R;\B)}\lesssim Ap\|f\|_{L^p(\R;\B)},\qquad2\leq p<\infty.
\end{equation}
\end{lemma}
We sketch the proof of \eqref{e:czq}. By modulation invariance, we may assume $\xi_0=0$. Let $K_h$ be the kernel of the operator with symbol $a(x,\xi)\varphi(2^{-h}\xi)$, where $\{\varphi(2^{-h}\cdot):h\in\Z\}$ is a smooth Littlewood--Paley partition of unity. Integration by parts in $\xi$ yields
\[
|K_h(x,y)|+2^{-h}\left|\nabla_{x,y}K_h(x,y)\right|\lesssim A2^h\av{2^h(x-y)}^{-3},\qquad x,y\in\R,
\]
and summation in $h$ shows that $S$ has a standard Calder\'on--Zygmund kernel, with constant $\lesssim A$. By the $L^2(\R)$ bound and the Calder\'on--Zygmund theorem for UMD spaces, the adjoint $S^*$ is bounded on $L^2(\R;\B^*)$ with norm $\lesssim A$, and it is of weak type $(1,1)$ by the Calder\'on--Zygmund decomposition. Marcinkiewicz interpolation for $1<v\leq\frac32$, and interpolation with the $L^2$ bound for $\frac32\leq v\leq2$, yield
\[
\|S^*\|_{L^v(\R;\B^*)\to L^v(\R;\B^*)}\lesssim\frac A{v-1},\qquad1<v\leq2,
\]
and \eqref{e:czq} follows by duality.

\section{Exponential sums in Banach spaces}\label{s:orth}
This section develops  almost-orthogonality inequalities for Banach-space valued exponential sums, to be used in the proof of  Theorem \ref{t:B}. Throughout this and the next section, $\Y\coloneqq\B^*$, with norm $|\cdot|_\Y$, and $|G|_\Y$ is the function $t\mapsto|G(t)|_\Y$ for a $\Y$-valued function $G$, as in Subsection \ref{ss:not}.

The estimates of this section  are local in the sense that each of them takes place on a single interval, or around a single frequency, that is, a single Littlewood--Paley tree. Apart from Lemma \ref{l:fat}, which uses the UMD property, the only property of the space which they use is Clarkson's inequality, see Subsection \ref{ss:cl}. The most basic is Proposition \ref{p:room}. On an interval $I$, exponentials with coefficients in $\Y$ and $\Lambda\ell(I)^{-1}$-separated frequencies are orthogonal in $L^r$, below the exponent of Clarkson's inequality, with constant $1+O(\Lambda^{-1})$. Subsections \ref{ss:bessel} and \ref{ss:fat} contain a Bessel inequality for local Fourier coefficients, the test of a heavy tile by one of them, and a Carleson measure estimate for the tiles near a single frequency. In Subsections \ref{ss:clusters} and \ref{ss:energy}, Proposition \ref{p:room} is extended to frequencies which are not separated: these are grouped into clusters, whose almost orthogonality is recorded by the properties of their energy, in Lemma \ref{l:energy}.

Sums of modulated coefficients appear throughout this section and the next, and are denoted as follows. Let $\mathbb J$ stand for a generic finite set of indices $j$, associated to frequencies $\xi_j\in\R$ and coefficients $w_j$, which are elements of $\Y$ or $\Y$-valued functions. Write
\begin{equation}
\label{e:Gs}
G_S\coloneqq\sum_{j\in S}w_j\e^{i\xi_j\cdot},\qquad S\subset\mathbb J,
\end{equation}
and $G=G_{\mathbb J}$ when the index set is clear from context. The indices are integers in Subsection \ref{ss:one}, frequencies in Subsections \ref{ss:clusters} and \ref{ss:energy}, and tiles in Proposition \ref{p:synth}.
\subsection{Clarkson's inequality}\label{ss:cl}
For $2\leq q<\infty$ and $1<r\leq2$, we consider Clarkson's inequality of exponent $q$ for the norm of $\B$, and its dual form of exponent $r$ for the norm of $\Y$:
\begin{align}
\label{e:cl}\tag{$\mathsf C_q$}
&|a|_\B^q+|b|_\B^q\leq\tfrac12\left(|a+b|_\B^q+|a-b|_\B^q\right),\qquad a,b\in\B,
\\
\label{e:dcl}\tag{$\mathsf C^*_r$}
&\tfrac12\left(|a+b|_\Y^r+|a-b|_\Y^r\right)\leq|a|_\Y^r+|b|_\Y^r,\qquad a,b\in\Y.
\end{align}
\begin{lemma}\label{l:cl}
Every superreflexive space, in particular every UMD space, has an equivalent norm which satisfies \eqref{e:cl} for some $2\leq q<\infty$. If the norm of $\B$ satisfies $(\mathsf C_{q_0})$, then it satisfies \eqref{e:cl} for every $q\geq q_0$, and the norm of $\Y$ satisfies $(\mathsf C^*_{r_0})$ with $r_0=q_0'$.
\end{lemma}
\begin{proof}
UMD spaces are superreflexive, as observed by Maurey \cite{Mau75}*{Exp.~II, Remarque~4}. By the renorming theorem of Pisier \cite{Pis75}, a superreflexive space has an equivalent norm such that, for some $q_0\geq2$ and $0<c\leq1$,
\[
|a|_\B^{q_0}+c|b|_\B^{q_0}\leq\tfrac12\left(|a+b|_\B^{q_0}+|a-b|_\B^{q_0}\right),\qquad a,b\in\B.
\]
Averaging the $q_0$-th power of this norm over the rotations $x\mapsto\e^{i\theta}x$ yields an equivalent norm of the complex space with the same property. Let $q\geq\frac{q_0}c$. By symmetry and homogeneity, we may assume $|a|_\B=1\geq|b|_\B$. The power mean inequality and Bernoulli's inequality yield
\[
\tfrac12\left(|a+b|_\B^q+|a-b|_\B^q\right)\geq\left(1+c|b|_\B^{q_0}\right)^{\frac q{q_0}}\geq1+\tfrac{qc}{q_0}|b|_\B^{q_0}\geq1+|b|_\B^q.
\]
The same power mean argument, with $c=1$, shows that $(\mathsf C_{q_0})$ implies \eqref{e:cl} for $q\geq q_0$, so that the exponent may be enlarged at no cost. For the last claim, $(\mathsf C_{q_0})$ is equivalent to the fact that the map
\[
(u,v)\mapsto2^{-\frac1{r_0}}(u+v,u-v),\qquad r_0=q_0',
\]
is a contraction on $\ell^{q_0}_2(\B)$. Its adjoint, which is given by the same formula on $\ell^{r_0}_2(\Y)$, is then a contraction, and this is $(\mathsf C^*_{r_0})$.
\end{proof}

\subsection{One interval}\label{ss:one}
Throughout this subsection the norm of $\Y$ satisfies $(\mathsf C^*_{r_0})$ for some $1<r_0\leq2$, and the coefficients $y_1,\ldots,y_m\in\Y$ and the frequencies $\xi_1,\ldots,\xi_m\in\R$ are indexed by $\{1,\ldots,m\}$. Thus
\[
G(t)=\sum_{j=1}^my_j\e^{i\xi_jt},\qquad t\in\R.
\]
The main result of this subsection is Proposition \ref{p:room}. It is used in Subsection \ref{ss:clusters} in the form of Lemma \ref{l:slow}.
\begin{lemma}\label{l:si} The following statements hold.
\begin{enumerate}[label=(\alph*)]
\item\label{i:const} If $\{\xi_1,\ldots,\xi_m\}$ is $2\pi$-separated, then
\[
\int_0^1|G|_\Y^{r_0}\leq A_0\sum_{j=1}^m|y_j|_\Y^{r_0},
\]
with an absolute constant $A_0\geq1$.
\item\label{i:rank} Let $0<\varepsilon<1$ and $\Lambda\geq(Cm^{r_0}\varepsilon^{-1})^m$. If $\{\xi_1,\ldots,\xi_m\}$ is $\Lambda$-separated, then
\[
\int_0^1|G|_\Y^{r_0}\leq(1+\varepsilon)\sum_{j=1}^m|y_j|_\Y^{r_0}.
\]
\end{enumerate}
\end{lemma}
\begin{proof}
We first show that, if $\xi_1,\ldots,\xi_m$ are pairwise distinct integers, then
\begin{equation}\label{e:period}
\langle|G|_\Y\rangle_{r_0,[0,2\pi]}^{r_0}\leq\sum_{j=1}^m|y_j|_\Y^{r_0}.
\end{equation}
We argue by induction on $m$, the case $m=1$ being an identity. Let $m\geq2$. Multiplying $G$ by $\e^{-i\xi_1\cdot}$, which changes neither $|G|_\Y$ nor the assumptions on the frequencies, we may assume $\xi_1=0$. Let $2^a$ be the largest power of two dividing the nonzero integers $\xi_2,\ldots,\xi_m$, and let $G_+$ and $G_-$ be the sums of the terms of $G$ for which $2^{-a}\xi_j$ is even and odd, respectively. Both are nonempty, as $2^{-a}\xi_j$ vanishes for $j=1$ and is odd for some $j$, and
\[
G(t+2^{-a}\pi)=G_+(t)-G_-(t).
\]
As the average over $[0,2\pi]$ of the $2\pi$-periodic function $|G|_\Y^{r_0}$ is invariant under translations, $(\mathsf C^*_{r_0})$ yields
\[
\begin{split}
\langle|G|_\Y\rangle_{r_0,[0,2\pi]}^{r_0}&=\tfrac12\langle|G_++G_-|_\Y\rangle_{r_0,[0,2\pi]}^{r_0}+\tfrac12\langle|G_+-G_-|_\Y\rangle_{r_0,[0,2\pi]}^{r_0}
\\
&\leq\langle|G_+|_\Y\rangle_{r_0,[0,2\pi]}^{r_0}+\langle|G_-|_\Y\rangle_{r_0,[0,2\pi]}^{r_0},
\end{split}
\]
and the induction hypothesis applies to $G_+$ and $G_-$, which have fewer terms.

\noindent \ref{i:const}. Let $\xi_j=2\pi n_j+\theta_j$ with $n_j$ integer and $0\leq\theta_j<2\pi$; by the $2\pi$-separation, the integers $n_j$ are pairwise distinct. Let $\phi$ be a smooth function, equal to one on $[0,1]$ and supported in $(-1,2)$, and let $c_k(\theta)$ be the Fourier coefficients of the $3$-periodic extension of $\phi \e^{i\theta\cdot}$. Then
\[
\e^{i\theta t}=\sum_{k\in\Z}c_k(\theta)\e^{\frac{2\pi ikt}3},\quad0\leq t\leq1,\qquad\sum_{k\in\Z}\sup_{0\leq\theta<2\pi}|c_k(\theta)|\lesssim1,
\]
so that
\[
G(t)=\sum_{k\in\Z}H_k\Big(\frac{2\pi t}3\Big),\quad0\leq t\leq1,\qquad H_k(s)\coloneqq\sum_{j=1}^mc_k(\theta_j)y_j\e^{i(3n_j+k)s}.
\]
The function $H_k$ has the pairwise distinct integer frequencies $3n_j+k$. By the change of variables $s=\frac{2\pi t}3$, and by \eqref{e:period} for $H_k$, with the coefficients $c_k(\theta_j)y_j$,
\[
\int_0^1\Big|H_k\Big(\frac{2\pi t}3\Big)\Big|_\Y^{r_0}\d t\leq3\langle|H_k|_\Y\rangle_{r_0,[0,2\pi]}^{r_0}\leq3\sup_\theta|c_k(\theta)|^{r_0}\sum_{j=1}^m|y_j|_\Y^{r_0}.
\]
The triangle inequality in $L^{r_0}([0,1];\Y)$ concludes.

\noindent \ref{i:rank}. Let $0<\delta<1$, let $R\coloneqq\lceil\delta^{-1}\rceil$, and let
\[
\tau_m\coloneqq\delta R^{1-m},\qquad S\coloneqq\sum_{j=1}^m|y_j|_\Y.
\]
We prove by induction on $m$ that, if $\{\xi_1,\ldots,\xi_m\}$ is $\Lambda$-separated with $\Lambda\tau_m\geq2\pi$, then
\begin{equation}\label{e:dir}
\int_0^1|G|_\Y^{r_0}\leq\sum_{j=1}^m|y_j|_\Y^{r_0}+C(m-1)\delta S^{r_0}.
\end{equation}
This implies the claim with $\delta\coloneqq\varepsilon(Cm^{r_0})^{-1}$, the constant of the statement being $2\pi C$, as
\[
S^{r_0}\leq m^{r_0-1}\sum_{j=1}^m|y_j|_\Y^{r_0},\qquad\Lambda\tau_m\geq2^{1-m}\delta^m\Lambda\geq2\pi,
\]
where $R\leq2\delta^{-1}$ was used. The case $m=1$ is immediate. Let $m\geq2$. Multiplying $G$ by $\e^{-i\xi_1\cdot}$, which changes neither $|G|_\Y$ nor the separation, we may assume $\xi_1=0$. As in the proof of \eqref{e:period}, we translate $G$ by a number $\tau$ such that each factor $\e^{i\xi_j\tau}$ is close to $1$ or to $-1$, and both cases occur. By Dirichlet's theorem on simultaneous approximation \cite{Sch80}*{Chapter II, Section 1}, applied to the numbers $\xi_j\tau_m\pi^{-1}$, $2\leq j\leq m$, there are an integer $1\leq p\leq R^{m-1}$ and integers $n_1=0,n_2,\ldots,n_m$ such that, with $\tau\coloneqq p\tau_m\in[\tau_m,\delta]$,
\[
\left|\xi_j\tau-\pi n_j\right|\leq\pi R^{-1}\leq\pi\delta,\qquad j=1,\ldots,m.
\]
As $\Lambda\tau_m\geq2\pi$, we have $n_j\ne0$ for $j\geq2$. Divide $\tau$ and every $n_j$ by the largest common power of two dividing $n_2,\ldots,n_m$. The approximation error decreases and $0<\tau\leq\delta$. There is an odd $n_j$, while $n_1=0$. Let $G_+$ and $G_-$ be the sums of the terms with $n_j$ even and with $n_j$ odd, respectively, so that $G_+-G_-=\sum_{j=1}^m\e^{i\pi n_j}y_j\e^{i\xi_j\cdot}$. As $|\e^{i\alpha}-\e^{i\beta}|\leq|\alpha-\beta|$ for real $\alpha$ and $\beta$, the approximation above yields
\[
\left|G(t+\tau)-\left(G_+(t)-G_-(t)\right)\right|_\Y=\Big|\sum_{j=1}^m\left(\e^{i\xi_j\tau}-\e^{i\pi n_j}\right)y_j\e^{i\xi_jt}\Big|_\Y\leq\pi\delta S.
\]
As $|G|_\Y\leq S$, the translation by $\tau$ changes the integral over $[0,1]$ only near the endpoints:
\[
\left|\int_0^1|G(\cdot+\tau)|_\Y^{r_0}-\int_0^1|G|_\Y^{r_0}\right|=\left|\int_1^{1+\tau}|G|_\Y^{r_0}-\int_0^\tau|G|_\Y^{r_0}\right|\leq\tau S^{r_0}.
\]
As $|G_+-G_-|_\Y\leq S$, the first estimate and the mean value theorem give
\[
|G(t+\tau)|_\Y^{r_0}\leq|G_+(t)-G_-(t)|_\Y^{r_0}+C\delta S^{r_0}.
\]
Hence, by the second estimate with $\tau\leq\delta$, this bound and $(\mathsf C^*_{r_0})$,
\[
\begin{split}
\int_0^1|G|_\Y^{r_0}&\leq\tfrac12\int_0^1|G_++G_-|_\Y^{r_0}+\tfrac12\int_0^1|G(\cdot+\tau)|_\Y^{r_0}+\delta S^{r_0}
\\
&\leq\tfrac12\int_0^1|G_++G_-|_\Y^{r_0}+\tfrac12\int_0^1|G_+-G_-|_\Y^{r_0}+C\delta S^{r_0}
\\
&\leq\int_0^1|G_+|_\Y^{r_0}+\int_0^1|G_-|_\Y^{r_0}+C\delta S^{r_0}.
\end{split}
\]
The induction hypothesis applies to $G_+$ and $G_-$, which are nonempty and thus have fewer terms, as $\tau_m$ decreases with $m$. As their numbers of terms add up to $m$, the error terms add up to at most $C(m-1)\delta S^{r_0}$.
\end{proof}
Below the exponent of Clarkson's inequality, the constant is close to one as soon as the separation is large, for any number of frequencies.
\begin{proposition}\label{p:room}
Let $1<r<r_0$ and $0<\varepsilon\leq1$. If $I$ is an interval and $\{\xi_1,\ldots,\xi_m\}$ is $\Lambda\ell(I)^{-1}$-separated, with $\Lambda\gg_{r_0,r}\varepsilon^{-1}$, then
\begin{equation}\label{e:win}
\langle|G|_\Y\rangle_{r,I}^r\leq(1+\varepsilon)\sum_{j=1}^m|y_j|_\Y^r.
\end{equation}
\end{proposition}
\begin{proof}
By translation and scaling, it suffices to consider $I=[0,1]$, so that $\{\xi_1,\ldots,\xi_m\}$ is $\Lambda$-separated. We show that there are $\Lambda_0\geq2\pi$ and $C$, depending on $r_0$ and $r$ only, such that
\begin{equation}\label{e:room}
\int_0^1|G|_\Y^r\leq\Big(1+\frac{C}\Lambda\Big)\sum_{j=1}^m|y_j|_\Y^r,\qquad\Lambda\geq\Lambda_0;
\end{equation}
then \eqref{e:win} holds if $\Lambda\geq\max\{\Lambda_0,C\}\varepsilon^{-1}$.

\subsubsection*{Reductions} Discard zero coefficients; \eqref{e:room} is immediate for at most one remaining term. By homogeneity and relabelling, and multiplying $G$ by $\e^{-i\xi_1\cdot}$, which changes neither $|G|_\Y$ nor the separation, assume
\[
1=|y_1|_\Y\geq|y_2|_\Y\geq\cdots\geq|y_m|_\Y>0,\qquad\xi_1=0.
\]
For a set $S$ of indices let $y_S\coloneqq(y_j)_{j\in S}$, with $\ell^p$ norm $|y_S|_{\ell^p}$, and write $y$ when $S$ is the set of all indices. The proof combines the three estimates below. The first two follow from Lemma \ref{l:si}, and lose its constants; the third is an expansion of $G$ around its largest term, and loses $\frac C\Lambda$. Throughout, $\Lambda\geq2\pi$, and $A_0$ and $C_0\geq1$ are the constants of Lemma \ref{l:si}\ref{i:const} and \ref{i:rank}.

\subsubsection*{The crude bound} For every nonempty set $S$ of indices, by H\"older's inequality and Lemma \ref{l:si}\ref{i:const},
\[
\Big(\int_0^1|G_S|_\Y^r\Big)^{\frac{r_0}r}\leq\int_0^1|G_S|_\Y^{r_0}\leq A_0|y_S|_{\ell^{r_0}}^{r_0}\leq A_0\max_{j\in S}|y_j|_\Y^{r_0-r}|y_S|_{\ell^r}^r.
\]

\subsubsection*{Few terms} Let $k\geq2$ be an integer and $0<\varepsilon_0<1$, both fixed in the conclusion, and let $\Lambda\geq(C_0k^{r_0}\varepsilon_0^{-1})^k$. If $S$ contains $1$ and $2$ and has at most $k$ elements, then
\[
\int_0^1|G_S|_\Y^r\leq(1+\varepsilon_0)\Big(|y_S|_{\ell^r}^r-\Big(1-\frac r{r_0}\Big)|y_2|_\Y^r\Big).
\]
Indeed, by H\"older's inequality and Lemma \ref{l:si}\ref{i:rank},
\[
\int_0^1|G_S|_\Y^r\leq\Big(\int_0^1|G_S|_\Y^{r_0}\Big)^{\frac r{r_0}}\leq\left((1+\varepsilon_0)|y_S|_{\ell^{r_0}}^{r_0}\right)^{\frac r{r_0}}\leq(1+\varepsilon_0)|y_S|_{\ell^{r_0}}^r.
\]
As $(a+b)^\theta\leq a^\theta+b^\theta$ and $(1+a)^\theta\leq1+\theta a$ for $a,b\geq0$ and $0<\theta\leq1$, and as $|y_2|_\Y\leq1$,
\[
|y_S|_{\ell^{r_0}}^r\leq\left(1+|y_2|_\Y^{r_0}\right)^{\frac r{r_0}}+\sum_{\substack{j\in S\\j\geq3}}|y_j|_\Y^r\leq1+\frac r{r_0}|y_2|_\Y^r+\sum_{\substack{j\in S\\j\geq3}}|y_j|_\Y^r=|y_S|_{\ell^r}^r-\Big(1-\frac r{r_0}\Big)|y_2|_\Y^r.
\]

\subsubsection*{Expansion around the largest term} Let $h\coloneqq G-y_1$, the sum of the terms with $j\geq2$. Then
\[
\int_0^1|G|_\Y^r\leq1+\frac C\Lambda\Big(\sum_{j=2}^m|y_j|_\Y^r\Big)^{\frac1r}+\frac{2r}{r_0}\int_0^1|h|_\Y^{r_0},\qquad C\coloneqq2r\Big(2\sum_{n\geq1}n^{-r'}\Big)^{\frac1{r'}}.
\]
Indeed, let $x^*$ be a norming functional of $y_1$. As
\[
|y_1-h(t)|_\Y\geq\re\langle x^*,y_1-h(t)\rangle=1-\re\langle x^*,h(t)\rangle,
\]
Bernoulli's inequality gives
\[
|y_1-h(t)|_\Y^{r_0}\geq\max\{1-\re\langle x^*,h(t)\rangle,0\}^{r_0}\geq1-r_0\re\langle x^*,h(t)\rangle.
\]
Inequality $(\mathsf C^*_{r_0})$ for $y_1$ and $h(t)$ then gives
\[
|G(t)|_\Y^{r_0}\leq2+2|h(t)|_\Y^{r_0}-|y_1-h(t)|_\Y^{r_0}\leq1+r_0\re\langle x^*,h(t)\rangle+2|h(t)|_\Y^{r_0},
\]
whence, as $s^{\frac r{r_0}}\leq1+\frac r{r_0}(s-1)$ for $s\geq0$,
\[
|G(t)|_\Y^r\leq1+r\re\langle x^*,h(t)\rangle+\tfrac{2r}{r_0}|h(t)|_\Y^{r_0}.
\]
We integrate over $[0,1]$. On either side of $\xi_1=0$ the $n$-th frequency in order of distance is at least $n\Lambda$ away. As $\big|\int_0^1\e^{i\xi t}\d t\big|\leq2|\xi|^{-1}$, H\"older's inequality bounds the integral of the middle term by
\[
r\sum_{j=2}^m\frac{2|y_j|_\Y}{|\xi_j|}\leq2r\Big(\sum_{j=2}^m|\xi_j|^{-r'}\Big)^{\frac1{r'}}\Big(\sum_{j=2}^m|y_j|_\Y^r\Big)^{\frac1r}\leq\frac{C}\Lambda\Big(\sum_{j=2}^m|y_j|_\Y^r\Big)^{\frac1r}.
\]

\subsubsection*{Conclusion} It remains to fix the constants and to combine the three estimates. Let
\[
m_0\coloneqq\left(2^{r_0}A_0^r\right)^{\frac1{r_0-r}},\qquad a_0\coloneqq\Big(\frac{r_0}{4rA_0}\Big)^{\frac1{r_0-r}},\qquad\gamma\coloneqq\Big(1-\frac r{r_0}\Big)a_0^r,
\]
\[
\varepsilon_0\coloneqq\frac\gamma{2m_0},\qquad k\coloneqq\bigg\lceil\bigg(\frac{2^{r+1}rm_0A_0^{\frac1{r_0}}}\gamma\bigg)^{\frac{r_0r}{r_0-r}}\bigg\rceil,\qquad\Lambda_0\coloneqq\max\left\{2\pi,(C_0k^{r_0}\varepsilon_0^{-1})^k\right\}.
\]
Then $a_0<1<m_0$, so that $0<\gamma<1$ and $0<\varepsilon_0<1$, and
\[
A_0^{\frac r{r_0}}m_0^{-\frac{r_0-r}{r_0}}=\frac12,\qquad\frac{2rA_0}{r_0}a_0^{r_0-r}=\frac12,\qquad\varepsilon_0m_0=\frac\gamma2,\qquad r2^{r-1}m_0A_0^{\frac1{r_0}}k^{-\frac{r_0-r}{r_0r}}\leq\frac\gamma4.
\]
Let $\Lambda\geq\Lambda_0$. One of the following three cases applies.

Suppose first that the terms are many, namely $|y|_{\ell^r}^r\geq m_0$. By the crude bound for $G$, as $|y_j|_\Y\leq1$,
\[
\int_0^1|G|_\Y^r\leq\left(A_0|y|_{\ell^r}^r\right)^{\frac r{r_0}}\leq A_0^{\frac r{r_0}}m_0^{-\frac{r_0-r}{r_0}}|y|_{\ell^r}^r=\tfrac12|y|_{\ell^r}^r.
\]

Suppose next that one term is large, namely $|y_2|_\Y\leq a_0$. By the expansion, by the crude bound for $h$, whose coefficients have norm at most $a_0$, and as $|y|_{\ell^r}\geq1$,
\[
\int_0^1|G|_\Y^r\leq1+\frac{C}\Lambda|y|_{\ell^r}^r+\frac{2rA_0}{r_0}a_0^{r_0-r}\sum_{j=2}^m|y_j|_\Y^r\leq\Big(1+\frac{C}\Lambda\Big)|y|_{\ell^r}^r.
\]

In the remaining case there are few comparable terms, namely $|y_2|_\Y>a_0$ and $|y|_{\ell^r}^r<m_0$. Let $S\coloneqq\{1,\ldots,\min\{k,m\}\}$. By the bound for few terms, as $|y_2|_\Y>a_0$ and $|y_S|_{\ell^r}^r<m_0$,
\[
\int_0^1|G_S|_\Y^r\leq(1+\varepsilon_0)\left(|y_S|_{\ell^r}^r-\gamma\right)\leq|y_S|_{\ell^r}^r-\gamma+\varepsilon_0m_0=|y_S|_{\ell^r}^r-\tfrac\gamma2.
\]
If $m\leq k$, then $G_S=G$ and this concludes. Otherwise let $S'\coloneqq\{k+1,\ldots,m\}$. As $k|y_{k+1}|_\Y^r\leq|y|_{\ell^r}^r<m_0$, the crude bound for $G_{S'}$ gives
\[
\Big(\int_0^1|G_{S'}|_\Y^r\Big)^{\frac1r}\leq\left(A_0|y_{k+1}|_\Y^{r_0-r}|y|_{\ell^r}^r\right)^{\frac1{r_0}}\leq A_0^{\frac1{r_0}}m_0^{\frac1r}k^{-\frac{r_0-r}{r_0r}}.
\]
Let $x$ and $z$ be the $L^r([0,1];\Y)$ norms of $G_S$ and $G_{S'}$. By the last two displays and the choice of $k$, both are at most $m_0^{\frac1r}$. By Minkowski's inequality and the mean value theorem,
\[
\int_0^1|G|_\Y^r\leq(x+z)^r\leq x^r+r(x+z)^{r-1}z\leq x^r+r2^{r-1}m_0A_0^{\frac1{r_0}}k^{-\frac{r_0-r}{r_0r}}\leq|y_S|_{\ell^r}^r-\tfrac\gamma2+\tfrac\gamma4\leq|y|_{\ell^r}^r.
\]
\end{proof}
\begin{remark*}
If $\Y$ is a Hilbert space, then \eqref{e:win} holds at the exponent $r=2$ for $\Lambda\geq2\pi\varepsilon^{-1}$. This is an inequality of large sieve type, which follows, by expanding the square, from the generalization of Hilbert's inequality due to Montgomery and Vaughan, see \cite{MV74}*{Corollary 2}. Proposition \ref{p:room} is a counterpart of it under $(\mathsf C^*_{r_0})$, below the exponent $r_0$.
\end{remark*}
The inequality \eqref{e:win} persists, up to an additive error, when the coefficients $y_j$ are replaced by functions which vary slowly on $I$. The \emph{oscillation} on a set $E$ of a function $w:E\to\Y$ is
\[
\osc_E(w)\coloneqq\sup_{x,x'\in E}|w(x)-w(x')|_\Y,
\]
and similarly for scalar functions.
\begin{lemma}\label{l:slow}
Let $1<r<r_0$, $0<\varepsilon\leq1$ and $\Lambda\gg_{r_0,r}\varepsilon^{-1}$. Let $I$ be an interval, let $\{\xi_1,\ldots,\xi_m\}$ be $\Lambda\ell(I)^{-1}$-separated, and let $w_1,\ldots,w_m:I\to\Y$ be bounded measurable functions. Then
\begin{equation}\label{e:slow}
\Big\langle\Big|\sum_{j=1}^mw_j\e^{i\xi_j\cdot}\Big|_\Y\Big\rangle_{r,I}\leq(1+\varepsilon)^{\frac1r}\Big(\sum_{j=1}^m\langle|w_j|_\Y\rangle_{r,I}^r\Big)^{\frac1r}+3\sum_{j=1}^m\osc_I(w_j).
\end{equation}
\end{lemma}
\begin{proof}
Fix $x_0\in I$ and let $\delta_j\coloneqq\osc_I(w_j)$. Then
\[
\Big|\sum_{j=1}^mw_j(x)\e^{i\xi_jx}-\sum_{j=1}^mw_j(x_0)\e^{i\xi_jx}\Big|_\Y\leq\sum_{j=1}^m\delta_j,\qquad|w_j(x_0)|_\Y\leq|w_j(x)|_\Y+\delta_j,\qquad x\in I.
\]
Hence, by \eqref{e:win} for the coefficients $w_j(x_0)$, and by Minkowski's inequality in $L^r(I)$ and in $\ell^r$, the left hand side of \eqref{e:slow} is at most
\[
(1+\varepsilon)^{\frac1r}\Big(\sum_{j=1}^m|w_j(x_0)|_\Y^r\Big)^{\frac1r}+\sum_{j=1}^m\delta_j\leq(1+\varepsilon)^{\frac1r}\Big[\Big(\sum_{j=1}^m\langle|w_j|_\Y\rangle_{r,I}^r\Big)^{\frac1r}+\sum_{j=1}^m\delta_j\Big]+\sum_{j=1}^m\delta_j,
\]
and $(1+\varepsilon)^{\frac1r}\leq2$.
\end{proof}
\subsection{Local Fourier coefficients}\label{ss:bessel}
For an interval $I$ and $f\in L^1(I;\B)$, we write
\[
\widehat f_I(\xi)\coloneqq\avgint_If(x)\e^{-ix\xi}\d x,\qquad\xi\in\R,
\]
for the local Fourier coefficients of $f$ on $I$. In dual form, Lemma \ref{l:si}\ref{i:const} is a Bessel inequality for the local Fourier coefficients, with the exponent of Clarkson's inequality.
\begin{lemma}\label{c:bessel}
Let the norm of $\B$ satisfy $(\mathsf C_{q_0})$, let $I$ be an interval, $f\in L^{q_0}(I;\B)$, and let $\{\xi_1,\ldots,\xi_m\}$ be $2\pi\ell(I)^{-1}$-separated. Then
\[
\sum_{j=1}^m\big|\widehat f_I(\xi_j)\big|_\B^{q_0}\lesssim\langle|f|_\B\rangle_{q_0,I}^{q_0}.
\]
\end{lemma}
\begin{proof}
By Lemma \ref{l:cl}, the norm of $\Y$ satisfies $(\mathsf C^*_{r_0})$ with $r_0=q_0'$. Let $(y_j)\in\ell^{r_0}(\Y)$ have norm one. By H\"older's inequality, and by Lemma \ref{l:si}\ref{i:const} applied, after scaling, to the frequencies $-\xi_j$,
\[
\Big|\sum_{j=1}^m\big\langle y_j,\widehat f_I(\xi_j)\big\rangle\Big|\leq\langle|f|_\B\rangle_{q_0,I}\Big\langle\Big|\sum_{j=1}^my_j\e^{-i\xi_j\cdot}\Big|_\Y\Big\rangle_{r_0,I}\lesssim\langle|f|_\B\rangle_{q_0,I}.
\]
The claim follows by taking the supremum over $(y_j)$ and raising to the power $q_0$.
\end{proof}
\begin{remark*}
Lemma \ref{c:bessel} is not new in substance. If $\B$ has Fourier type $r_0\in(1,2]$, namely
\[
\Big(\sum_{k\in\Z}\big|\widehat f_{[0,2\pi)}(k)\big|_\B^{r_0'}\Big)^{\frac1{r_0'}}\lesssim\langle|f|_\B\rangle_{r_0,[0,2\pi)},\qquad f\in L^{r_0}([0,2\pi);\B),
\]
the expansion in the proof of Lemma \ref{l:si}\ref{i:const} and H\"older's inequality yield Lemma \ref{c:bessel} with $q_0=r_0'$. Every B-convex space, in particular every UMD space, has Fourier type $r_0$ for some $r_0>1$, by a theorem of Bourgain \cites{Bou82,Bou88}. Local Fourier coefficients and the Fourier type of $\B$ play a similar role in the work of Parcet, Soria and Xu \cite{PSX13}, who proved that, if $\B$ is a UMD space, the partial sums of the Fourier series of every $f\in L\log^{1+\delta}L(\T;\B)$, $\delta>0$, are $o(\log\log n)$ almost everywhere. The same argument in $\Y$ yields Lemma \ref{l:si}\ref{i:const}, after enlarging $q_0$. The constant $1+\varepsilon$ of Proposition \ref{p:room}, with $\varepsilon\simeq\Lambda^{-1}$, on the other hand, is not of this type: it relies on the constant one in $(\mathsf C^*_{r_0})$, and Proposition \ref{p:synth} pays it once for each merger of clusters, hence at most $D-1$ times along each branch of the induction.
\end{remark*}
A heavy tile is detected by a single local Fourier coefficient of $f$, on a translate of its interval and at a nearby frequency. This is the test used in the proof of Proposition \ref{p:trunc}.
\begin{lemma}\label{l:same}
There is a constant $C_1\geq1$ such that the following holds. Let $\|f\|_\infty\leq1$, $0<\lambda\leq1$, and let $u$ be a unit tile with $\size(u;f)\geq\lambda$. Then there are integers $n_u,k_u$ with $|n_u|,|k_u|\leq C_1\lambda^{-1}$ and
\[
\big|\widehat f_{Q_u}(\eta_u)\big|_\B\gtrsim\lambda,\qquad Q_u\coloneqq I_u+n_u\ell(I_u),\quad\eta_u\coloneqq\xi_u-\frac{2\pi k_u}{3\ell(I_u)}.
\]
\end{lemma}
\begin{proof}
Let $I\coloneqq I_u$ and $\ell\coloneqq\ell(I)$. Choose $x_u\in\R$, $\zeta_u\in X_I$ and $m_u\in M_{\omega_u}$ with
\[
\left|\zeta_u(x_u)T_{m_u}f(x_u)\right|_\B\geq\tfrac\lambda2.
\]
The kernel of $T_{m_u}$ is $\e^{i\xi_u\cdot}$ times a function $\kappa_u$ whose Fourier transform is supported in an interval of length $\ell^{-1}$ centered at the origin. Thus
\[
\zeta_u(x_u)T_{m_u}f(x_u)=\e^{i\xi_ux_u}\int b_u(y)\e^{-i\xi_uy}f(y)\d y,\qquad b_u(y)\coloneqq\zeta_u(x_u)\kappa_u(x_u-y).
\]
The factor $\zeta_u(x_u)$ localizes $b_u$ near $I$, wherever $x_u$ lies: by the bounds on the derivatives of $m_u$, the upper bound in the definition of $X_I$, and as $\av{a+b}\lesssim\av a\av b$,
\[
\left|\partial^\alpha b_u(y)\right|\lesssim\ell^{-1-\alpha}\Big\langle\frac{x_u-c(I)}\ell\Big\rangle^{-N_0}\Big\langle\frac{x_u-y}\ell\Big\rangle^{-N_1}\lesssim\ell^{-1-\alpha}\Big\langle\frac{y-c(I)}\ell\Big\rangle^{-12},\qquad\alpha\leq2.
\]
For $n\in\Z$ let $I_n\coloneqq I+n\ell$. Expanding in a Fourier series the $3\ell$-periodic extension of $b_u\phi(\ell^{-1}(\cdot-\inf I_n))$, which agrees with $b_u$ on $I_n$, with $\phi$ as in the proof of Lemma \ref{l:si}\ref{i:const},
\[
\frac\lambda2\lesssim\sum_{n,k\in\Z}\gamma_{n,k}\big|\widehat f_{I_n}(\eta_{u,k})\big|_\B,\qquad\gamma_{n,k}\coloneqq\av n^{-12}\av k^{-2},\quad\eta_{u,k}\coloneqq\xi_u-\frac{2\pi k}{3\ell}.
\]
As $\|f\|_\infty\leq1$, each summand is at most $\gamma_{n,k}$, and the summands with $\max\{|n|,|k|\}>C_1\lambda^{-1}$ add up to $\lesssim C_1^{-1}\lambda$. Hence, if $C_1$ is large, the remaining summands add up to $\gtrsim\lambda$. As the weights $\gamma_{n,k}$ are summable, one of them satisfies $|\widehat f_{I_n}(\eta_{u,k})|_\B\gtrsim\lambda$.
\end{proof}
\subsection{Fat trees}\label{ss:fat}
A UMD space has cotype $q_0$ for some $2\leq q_0<\infty$. The next lemma is the only step of the proof of Theorem \ref{t:B} which uses the UMD property and the cotype of $\B$. It concerns \emph{fat trees}, that is, collections whose tiles have frequencies within $\Lambda\ell(I_u)^{-1}$ of a common frequency, and it is used in the proof of Lemma \ref{l:sep}. In the scalar case, the Carleson measure estimate \eqref{e:fat} follows from the almost orthogonality of trees, as in the work of Lacey and Thiele \cite{LT00}. Here, orthogonality is replaced by the boundedness of the Calder\'on--Zygmund operators of Lemma \ref{l:cz}, uniformly over the choices of signs, and by the cotype of $\B$.
\begin{lemma}\label{l:fat}
Let $\B$ be a UMD space of cotype $q_0$, $\Lambda\geq10$, $\xi_0\in\R$, $\lambda>0$ and $\|f\|_\infty\leq1$. Let $\calU$ be a $\lambda$-heavy strongly disjoint collection of unit tiles with
\[
|\xi_u-\xi_0|\leq\Lambda\ell(I_u)^{-1},\qquad u\in\calU.
\]
Then, for every dyadic interval $I_0$,
\begin{equation}\label{e:fat}
\sum_{\substack{u\in\calU\\ I_u\subset I_0}}|I_u|\lesssim\Lambda^C\lambda^{-q_0}|I_0|.
\end{equation}
\end{lemma}
\begin{proof}
By modulation invariance, $\xi_0=0$. By strong disjointness, at most $\Lambda$ tiles of $\calU$ have the same interval, and the tiles with $|\xi_u|\leq4\ell(I_u)^{-1}$ have pairwise disjoint intervals. Let
\[
\calU'\coloneqq\left\{u\in\calU:|\xi_u|>4\ell(I_u)^{-1}\right\}.
\]
For $u\in\calU'$ choose $\zeta_u\in X_{I_u}$ and $m_u\in M_{\omega_u}$ with $\|\zeta_uT_{m_u}f\|_\infty\geq\frac\lambda2$, so that, by \eqref{e:bern},
\begin{equation}\label{e:fat1}
\lambda^{q_0}|I_u|\lesssim\left\|\zeta_uT_{m_u}f\right\|^{q_0}_{L^{q_0}(\R;\B)}.
\end{equation}
For a choice of signs $\varepsilon=(\varepsilon_u)$ let
\[
R_\varepsilon g\coloneqq\sum_{u\in\calU'}\varepsilon_u\zeta_uT_{m_u}g.
\]
The symbol of $R_\varepsilon$ is
\[
a_\varepsilon(x,\xi)\coloneqq\sum_{u\in\calU'}\varepsilon_u\zeta_u(x)m_u(\xi),\qquad\supp m_u\subset\left\{\xi:3\ell(I_u)^{-1}\leq|\xi|\leq2\Lambda\ell(I_u)^{-1}\right\}.
\]
For each $x$ and $\xi$, the sum of the functions $|\zeta_u(x)|$ over the tiles $u$ of a given length with $\xi\in\omega_u$ is $\lesssim1$, and $\xi\in\omega_u$ for $O(1+\log\Lambda)$ lengths only. Hence $a_\varepsilon$ satisfies the assumption of Lemma \ref{l:cz}, with $\xi_0=0$ and $A\lesssim\Lambda^C$, as soon as the operators $R_\varepsilon$ are bounded on $L^2(\R)$ with norm $\lesssim\Lambda^C$, uniformly in the signs. Let $R_{\varepsilon,a}$ be the sum of the terms with $\ell(I_u)=a$. As at most $\Lambda$ tiles have the same interval, the kernel of $R_{\varepsilon,a}$ is bounded by
\[
C\sum_{\substack{u\in\calU'\\ \ell(I_u)=a}}\Big\langle\frac{x-c(I_u)}a\Big\rangle^{-N_0}\frac1a\Big\langle\frac{x-y}a\Big\rangle^{-N_0}\lesssim\frac\Lambda a\Big\langle\frac{x-y}a\Big\rangle^{-N_0},
\]
so that $R_{\varepsilon,a}$ is bounded on $L^2(\R)$ with norm $\lesssim\Lambda$, by Schur's test. By the Fourier support of $\zeta_u$, the input and output frequency supports of $R_{\varepsilon,a}$ lie in
\[
\left\{\xi:2a^{-1}\leq|\xi|\leq3\Lambda a^{-1}\right\}.
\]
These annuli are pairwise disjoint within each of $O(1+\log\Lambda)$ residue classes of the lengths $a$, and Plancherel's theorem yields the $L^2(\R)$ bound. By Lemma \ref{l:cz},
\[
\left\|R_\varepsilon g\right\|_{L^{q_0}(\R;\B)}\lesssim\Lambda^C\|g\|_{L^{q_0}(\R;\B)},
\]
and, as $L^{q_0}(\R;\B)$ has cotype $q_0$, averaging over the signs yields
\begin{equation}\label{e:fat2}
\sum_{u\in\calU'}\left\|\zeta_uT_{m_u}g\right\|^{q_0}_{L^{q_0}(\R;\B)}\lesssim\Lambda^C\|g\|^{q_0}_{L^{q_0}(\R;\B)}.
\end{equation}
Let $I_0$ be a dyadic interval. By the decay of the kernels,
\[
\left\|\zeta_uT_{m_u}\left(f\ind_{\R\setminus3I_0}\right)\right\|^{q_0}_{L^{q_0}(\R;\B)}\lesssim\Big(\frac{\ell(I_u)}{\ell(I_0)}\Big)^{10}|I_u|,\qquad I_u\subset I_0,
\]
and the sum of the right hand sides over the tiles $u\in\calU'$ with $I_u\subset I_0$ is $\lesssim\Lambda|I_0|$. Therefore, by \eqref{e:fat1}, and by \eqref{e:fat2} for $g=f\ind_{3I_0}$,
\[
\lambda^{q_0}\sum_{\substack{u\in\calU'\\ I_u\subset I_0}}|I_u|\lesssim\Lambda^C\left\|f\ind_{3I_0}\right\|^{q_0}_{L^{q_0}(\R;\B)}+\Lambda|I_0|\lesssim\Lambda^C|I_0|.
\]
As the tiles of $\calU\setminus\calU'$ have pairwise disjoint intervals, and $\lambda\lesssim1$ by \eqref{e:max}, this proves \eqref{e:fat}.
\end{proof}

\subsection{Clusters}\label{ss:clusters}
Proposition \ref{p:room} applies to frequencies which are separated at the scale of the interval. In Section \ref{s:pack}, the frequencies which are present on an interval are those of up to $D$ nested tiles, at arbitrary mutual distances. This subsection and the next organize the relations among such frequencies, at a given scale $s$, into two distinct regimes, and a large parameter $K$ creates the distinction: distances which are smaller than $s^{-1}$ by the factor $K$ are not seen on an interval of length $s$, while distances which are larger than $s^{-1}$ by the factor $K$ are those of Proposition \ref{p:room}. The scale is clean when no gap between consecutive frequencies is of intermediate size, and the frequencies then split into clusters. Lemma \ref{l:cell} is the version of Lemma \ref{l:slow} which applies to this organization. The energy of Subsection \ref{ss:energy}, which counts the clusters besides measuring them in $L^r$, does not exceed at smaller spatial scales its value at a clean scale, see Lemma \ref{l:energy}. This comparison is the form in which orthogonality is carried through the scales in Section \ref{s:pack}.

\subsubsection*{Clean sets of frequencies} Let $D\geq2$ and $K\geq1$, let $\Xi$ be a set of at most $D$ real numbers, and $s>0$. The \emph{clusters} of $\Xi$ at scale $s$ are the sets $\Xi\cap L$, where $L$ is a connected component of
\[
\bigcup_{\xi\in\Xi}\Big[\xi,\xi+\frac1{DKs}\Big].
\]
They form a partition of $\Xi$, which we denote by $\mathcal K_s(\Xi)$. The set $\Xi$ is \emph{$K$-clean at scale $s$} if
\[
s(\xi'-\xi)\notin\Big(\frac1{DK},K\Big)\qquad\textrm{for all consecutive points }\xi<\xi'\textrm{ of }\Xi.
\]
Equivalently, $\mathcal K_\sigma(\Xi)=\mathcal K_s(\Xi)$ for $\frac s{DK^2}<\sigma\leq s$: no clusters merge in a window of scales of ratio $DK^2$ below $s$.
By Lemma \ref{l:cleanset}\ref{i:cs-res} below, on an interval of length $s$ the frequencies of each cluster are \emph{frozen}. By this we mean that their exponentials agree up to phase factors which vary by at most $K^{-1}$, so that the cluster acts as a single frequency. If $\Xi$ is clean, different clusters are also \emph{resolved}: they are at mutual distance at least $Ks^{-1}$, as required by Proposition \ref{p:room} on such an interval.
\begin{lemma}\label{l:cleanset}
Let $\Xi$ be a set of at most $D$ real numbers and $s>0$.
\begin{enumerate}[label=(\alph*)]
\item\label{i:cs-res} Each $\theta\in\mathcal K_s(\Xi)$ satisfies $s\diam\theta\leq K^{-1}$. If $\Xi$ is $K$-clean at scale $s$, then $s\dist(\theta,\theta')\geq K$ for distinct $\theta,\theta'\in\mathcal K_s(\Xi)$.
\item\label{i:cs-mon} If $0<s'\leq s$, then each element of $\mathcal K_{s'}(\Xi)$ is a union of elements of $\mathcal K_s(\Xi)$.
\end{enumerate}
\end{lemma}
\begin{proof}
\ref{i:cs-res}. A connected component $L$ is the union of at most $D$ intervals of length $(DKs)^{-1}$, hence $s\ell(L)\leq K^{-1}$. Two consecutive points of $\Xi$ in different clusters are at distance greater than $(DKs)^{-1}$, hence at least $Ks^{-1}$ if $\Xi$ is clean, and the distance between two clusters is at least such a distance.

\noindent\ref{i:cs-mon}. The union of the intervals $[\xi,\xi+(DKs)^{-1}]$ increases as $s$ decreases.
\end{proof}
\subsubsection*{Orthogonality of clusters} In the rest of this section, $D\geq2$ and $K\geq1$ are fixed, and \emph{clean} stands for $K$-clean. On an interval $Z$, the clusters of a set of frequencies which is clean at scale $\ell(Z)$ are almost orthogonal. In the next lemma, the notation \eqref{e:Gs} is referenced with $\Xi\equiv \mathbb{J}$.
\begin{lemma} \label{l:cell}
Let $1<r<r_0\leq2$, let the norm of $\Y$ satisfy $(\mathsf C^*_{r_0})$, and let $K\gg_{r_0,r}1$. Let $Z$ be an interval, let $\Xi$ be a set of at most $D$ real numbers which is clean at scale $\ell(Z)$, and let $w_\xi\in\Y$ with $|w_\xi|_\Y\leq1$, $\xi\in\Xi$. Then, for every $\mathcal K'\subset\mathcal K_{\ell(Z)}(\Xi)$,
\begin{equation}\label{e:cell}
\int_Z|G_{\bigcup\mathcal K'}|_\Y^r\leq\left(1+CK^{-1}\right)\sum_{\theta\in\mathcal K'}\int_Z|G_\theta|_\Y^r+CK^{-1}\Big(\#\bigcup\mathcal K'\Big)^2|Z|,
\end{equation}
where $C$ depends on $r_0$ and $r$ only.
\end{lemma}
\begin{proof}
Let $\varepsilon\coloneqq CK^{-1}$, where $C$ is so large that Lemma \ref{l:slow} applies for $\Lambda\geq C\varepsilon^{-1}$. Then $\varepsilon\leq1$, as $K\gg_{r_0,r}1$. For $\theta\in\mathcal K'$ choose $\eta_\theta\in\theta$, so that
\[
G_\theta=W_\theta\e^{i\eta_\theta\cdot},\qquad W_\theta\coloneqq\sum_{\xi\in\theta}w_\xi\e^{i(\xi-\eta_\theta)\cdot}.
\]
By Lemma \ref{l:cleanset}\ref{i:cs-res}, $\ell(Z)|\xi-\eta_\theta|\leq K^{-1}$ for $\xi\in\theta$, and the frequencies $\eta_\theta$ form a $K\ell(Z)^{-1}$-separated set. Hence each term of $W_\theta$ oscillates by at most $K^{-1}$ on $Z$, and Lemma \ref{l:slow}, with $\Lambda=K$, yields
\[
\langle|G_{\bigcup\mathcal K'}|_\Y\rangle_{r,Z}\leq\left(1+CK^{-1}\right)^{\frac1r}\Big(\sum_{\theta\in\mathcal K'}\langle|G_\theta|_\Y\rangle_{r,Z}^r\Big)^{\frac1r}+3K^{-1}\#\bigcup\mathcal K'.
\]
As $|G_\theta|_\Y\leq\#\theta$, the first summand on the right hand side is at most $2\#\bigcup\mathcal K'$. Raising to the power $r\leq2$, \eqref{e:cell} follows, after enlarging $C$, from the elementary inequality
\[
(a+b)^r\leq a^r+r(a+b)^{r-1}b,\qquad a,b\geq0.\qedhere
\]
\end{proof}
\subsection{Cluster energy}\label{ss:energy}
Lemma \ref{l:cell} is applied in Section \ref{s:pack} on intervals of many scales, and its errors have to be summed. This is done by means of the following quantity. Throughout this subsection, $1<r<r_0\leq2$ and the norm of $\Y$ satisfies $(\mathsf C^*_{r_0})$.
\begin{definition}\label{d:energy}
Let $Z$ be an interval, let $\Xi$ be a set of at most $D$ real numbers, and let $w_\xi\in\Y$ with $|w_\xi|_\Y\leq1$, $\xi\in\Xi$. The \emph{energy} of a nonempty set $\Theta\subset\Xi$ on an interval $Z'\subset Z$ is
\[
\mathcal E_{Z'}(\Theta)\coloneqq\int_{Z'}\left(1+|G_\Theta|_\Y^r\right),\qquad G_\Theta=\sum_{\xi\in\Theta}w_\xi\e^{i\xi\cdot}.
\]
\end{definition}
The sets $\Theta$ of interest are the clusters of $\Xi$ and their unions. In a sum of energies over clusters, the summand $1$ contributes $|Z|$ for each cluster, and this contribution decreases by at least $|Z|$ whenever two or more clusters merge. This pays for the errors in \eqref{e:cell}, and leads to the clean subadditivity \ref{i:en-sub} below.
\begin{lemma}\label{l:energy}
In the setting of Definition \ref{d:energy}, the following hold.
\begin{enumerate}[label=(\alph*)]
\item\label{i:en-add} \emph{Additivity.} If $Z$ is the union of the pairwise disjoint intervals $Z_1,\ldots,Z_n$, then, for every nonempty $\Theta\subset\Xi$,
\[
\mathcal E_Z(\Theta)=\sum_{i=1}^n\mathcal E_{Z_i}(\Theta).
\]
\item\label{i:en-sub} \emph{Clean subadditivity.} Suppose that $\Xi$ is clean at scale $\ell(Z)$ and that $K\gg_{r_0,r}D^2$. If $\mathcal K'\subset\mathcal K_{\ell(Z)}(\Xi)$ is nonempty, then
\[
\mathcal E_Z\Big(\bigcup\mathcal K'\Big)\leq\sum_{\theta\in\mathcal K'}\mathcal E_Z(\theta).
\]
\item\label{i:en-mon} \emph{Comparison with the clean scale.} Under the same assumptions on $\Xi$ and $K$, the sum on $Z$ of the energies of the clusters at a scale $s\leq\ell(Z)$ is at most its value at the scale $\ell(Z)$:
\[
\sum_{\kappa\in\mathcal K_s(\Xi)}\mathcal E_Z(\kappa)\leq\sum_{\theta\in\mathcal K_{\ell(Z)}(\Xi)}\mathcal E_Z(\theta),\qquad0<s\leq\ell(Z).
\]
\end{enumerate}
\end{lemma}
\begin{proof} Item \ref{i:en-add} is the additivity of the integral.
Let us prove item \ref{i:en-sub}. This is an identity if $\#\mathcal K'=1$. Otherwise, as $|G_\theta|_\Y\leq\#\theta$ and $r\leq2$, the two error terms in \eqref{e:cell} add up to at most
\[
\frac CK\Big(\sum_{\theta\in\mathcal K'}(\#\theta)^r+\Big(\#\bigcup\mathcal K'\Big)^2\Big)|Z|\leq\frac{2CD^2}K|Z|\leq|Z|,
\]
as $K\gg_{r_0,r}D^2$. Hence, by \eqref{e:cell}, and as $\#\mathcal K'\geq2$,
\[
\mathcal E_Z\Big(\bigcup\mathcal K'\Big)\leq2|Z|+\sum_{\theta\in\mathcal K'}\int_Z|G_\theta|_\Y^r\leq\sum_{\theta\in\mathcal K'}\mathcal E_Z(\theta).
\]
Finally, turn to \ref{i:en-mon}. By Lemma \ref{l:cleanset}\ref{i:cs-mon}, each cluster of $\Xi$ at a scale $s\leq\ell(Z)$ is a union of clusters at scale $\ell(Z)$. Hence the claim follows by applying \ref{i:en-sub} to each $\kappa\in\mathcal K_s(\Xi)$, and summing over $\kappa$.
\end{proof}
Only the cleanness of $\Xi$ at the scale $\ell(Z)$ enters \ref{i:en-mon}. Lemma \ref{l:energy} is the form in which the estimates of this section are used in the proof of Proposition \ref{p:synth}. Its Walsh counterpart is discussed in the remark after that proposition.
\begin{remark*}
Finite sets of frequencies at arbitrary mutual distances are analyzed scale by scale, through their neighborhoods, in the maximal inequality of Bourgain \cite{Bou89}*{Lemma 4.11} and in its extension by Nazarov, Oberlin and Thiele \cite{NOT10}, with constants which grow with the number of frequencies. The dichotomy between frozen and resolved frequencies corresponds to that between the tiles of one tree and distinct trees in the proofs of Carleson's theorem by Fefferman \cite{Fef73} and by Lacey and Thiele \cite{LT00}. Those estimates rest on the orthogonality of $L^2$. In Lemma \ref{l:energy}, the role of orthogonality is played by an inequality with constant one for all the clusters at once: the errors of Lemma \ref{l:cell} are absorbed by the decrease of the number of clusters, so that the estimate is iterated through the scales without loss. We are not aware of a counterpart of this mechanism in the literature.
\end{remark*}
\section{The single tile packing}\label{s:pack}
This section contains the proof of Theorem \ref{t:B}. Subsection \ref{ss:red} reduces the theorem to the packing of the $\lambda$-heavy collections whose tiles are separated by a large factor $\Lambda$ in the phase plane. Subsections \ref{ss:clean} and \ref{ss:synth} contain the synthesis estimate, Proposition \ref{p:synth}: a sum of exponentials restricted to the intervals of the tiles of a clean collection of overlap at most $D$, with coefficients in the unit ball of $\Y$, is bounded in $L^r$ in terms of the total length of the tiles. Its proof is an induction on scales, driven by the cluster energy of Lemma \ref{l:energy}. In Subsection \ref{ss:trunc}, each tile of a separated collection is tested by a local Fourier coefficient, via Lemma \ref{l:same}, the tests are split into blocks of overlap at most $D$, and Proposition \ref{p:synth} is dualized on each block. This yields the packing estimate of Proposition \ref{p:trunc}, and Subsection \ref{ss:pfB} concludes.
\subsection{Separation}\label{ss:red}
For a collection $\calU$ of unit tiles let
\begin{equation}
\label{e:ctfctn}
N_\calU=\sum_{u\in\calU}\ind_{I_u}
\end{equation}
be its \emph{counting function}. The collections whose tiles are separated by the factor $\Lambda$ are the following.
\begin{definition}\label{d:Lsep}
Let $\Lambda\geq10$. A collection $\calU$ of unit tiles is \emph{$\Lambda$-disjoint} if
\begin{equation}\label{e:Lsep}
u\neq u'\in\calU,\quad\ell(I_{u'})\leq\ell(I_u),\quad I_{u'}\subset\Lambda I_u\implies|\xi_u-\xi_{u'}|>\Lambda\ell(I_{u'})^{-1}.
\end{equation}
\end{definition}
As the triple of a dyadic interval is the union of three dyadic intervals of the same length, a $\Lambda$-disjoint collection is strongly disjoint.
The next lemma reduces the packing of strongly disjoint collections to that of $\Lambda$-disjoint ones. In its proof, a strongly disjoint collection is split into fat trees. By Lemma \ref{l:fat}, each of them is controlled by its longest tile, and the longest tiles form a $\Lambda$-disjoint collection.
\begin{lemma}\label{l:sep}
Let $\B$ be a UMD space of cotype $q_0$, $\|f\|_\infty\leq1$, $\lambda>0$ and $\Lambda\geq10$. Every $\lambda$-heavy strongly disjoint collection $\calU$ contains a $\Lambda$-disjoint collection $\calU'$ with
\[
\sum_{u\in\calU}|I_u|\lesssim\Lambda^C\lambda^{-q_0}\sum_{u\in\calU'}|I_u|.
\]
\end{lemma}
\begin{proof}
Let $\calU_0\coloneqq\calU$. For $k \geq 0 $, inductively define $\mathcal U_{k+1}$ as follows. As long as $\calU_k\neq\varnothing$, choose $u_k\in\calU_k$ of maximal length, and let
\[
\calU_k^\flat\coloneqq\left\{u\in\calU_k:I_u\subset\Lambda I_{u_k},\ |\xi_u-\xi_{u_k}|\leq\Lambda\ell(I_u)^{-1}\right\},\qquad\calU_{k+1}\coloneqq\calU_k\setminus\calU_k^\flat.
\]
As $u_k\in\calU_k^\flat$, this stops at some $n$ with $\calU_n=\varnothing$, and $\calU$ is the disjoint union of the collections $\calU_k^\flat$, $k<n$. If $k<k'$, then $\ell(I_{u_{k'}})\leq\ell(I_{u_k})$ and $u_{k'}\notin\calU_k^\flat$. Hence the collection $\calU'\coloneqq\{u_k:k<n\}$ is $\Lambda$-disjoint, the case of equal lengths being symmetric. The collection $\calU_k^\flat$ satisfies the assumptions of Lemma \ref{l:fat} with $\xi_0=\xi_{u_k}$. If $v \in \mathcal U_k^\flat$, then $I_v$ is contained in one of the at most $\Lambda+2$ dyadic intervals $I_{u_k, j}$ congruent to $I_{u_k}$ and  meeting $\Lambda I_{u_k}$. Hence, 
\[
\sum_{u\in\calU}|I_u|=\sum_{k<n}\sum_{u\in\calU_k^\flat}|I_u|\lesssim\Lambda^C\lambda^{-q_0}\sum_{k<n}|I_{u_k}|
\]
having applied \eqref{e:fat} on each $I_{u_k,j}$. 
\end{proof}
\subsection{Clean collections}\label{ss:clean}
The cluster energy of Subsection \ref{ss:energy} is combined across scales as follows. A collection of tiles is termed \emph{clean} below if, for each of its tiles $u$, the frequencies of the tiles whose intervals strictly contain $I_u$ are clean at the scale $\ell(I_u)$; this condition supplies the clean scales at which Lemma \ref{l:energy} is applied. Lemma \ref{l:clean} extracts large clean subcollections, and Proposition \ref{p:synth} is the resulting synthesis estimate.

In this subsection and the next, \emph{tile} stands for unit tile: only the interval $I_u$ and the frequency $\xi_u$ of a tile $u$ play a role.

\subsubsection*{Overlapping, separated, spaced collections} Let $D\geq2$, ${\Delta}\geq1$ and $\Lambda>0$. A finite collection $\calU$ of tiles is \emph{$D$-overlapping, ${\Delta}$-separated, $\Lambda$-spaced} if its counting function \eqref{e:ctfctn} satisfies $N_\calU\leq D$, distinct tiles of $\calU$ have distinct intervals, and
\begin{equation}\label{e:modelc}
I_{u'}\subsetneq I_u\implies  {\Delta} \ell(I_{u'})\leq\ell(I_u),\quad|\xi_u-\xi_{u'}|\geq\Lambda\ell(I_{u'})^{-1}.
\end{equation}
The first condition in \eqref{e:modelc} separates the scales of nested tiles, and the second one spaces their frequencies at the scale of the smaller interval.

\subsubsection*{Basic collections and clean tiles} Fix
\[
D\geq2,\qquad K\geq1,\qquad\Lambda\geq K,\qquad {\Delta}\geq DK^2.
\]
The clusters, the cleanness and the energy of Subsections \ref{ss:clusters} and \ref{ss:energy} are understood with these values of $D$ and $K$. Below, a \emph{basic collection} is a $D$-overlapping, ${\Delta}$-separated, $\Lambda$-spaced collection of tiles, and \emph{clean} stands for $K$-clean. The lower bound on $\Lambda$ resolves $\xi_u$ from the frequencies of the longer tiles at the scale of $I_u$, in the proof of Proposition \ref{p:synth}, and the lower bound on ${\Delta}$ is used in Lemma \ref{l:clean}. Finally, Proposition \ref{p:synth} requires $K\gg_{r_0,r}D^2$.

Let $\calU$ be a basic collection and $u\in\calU$. The tiles $u'\in\calU$ with $I_{u'}\supset I_u$ have nested intervals, hence pairwise distinct frequencies by \eqref{e:modelc}, and there are at most $D$ of them, as $N_\calU\leq D$. Thus the set
\[
\Xi_\calU(u)\coloneqq\left\{\xi_{u'}:u'\in\calU,\ I_{u'}\supsetneq I_u\right\}
\]
has at most $D-1$ points. The tile $u$ is \emph{clean} in $\calU$ if $\Xi_\calU(u)$ is clean at scale $\ell(I_u)$, and $\calU$ is \emph{clean} if all its tiles are.
\begin{lemma} \label{l:clean}
Every basic collection $\calU$ contains a clean basic collection $\calU'$ with $N_\calU\leq3N_{\calU'}$.
\end{lemma}
\begin{proof}
For a tile $u$, the gaps which prevent cleanness at the scale $\ell(I_u)$ lie in the window
\[
W_u\coloneqq\frac1{\ell(I_u)}\Big(\frac1{DK},K\Big).
\]
If $I_{u'}\subsetneq I_u$, then ${\Delta}\ell(I_{u'})\leq\ell(I_u)$ by \eqref{e:modelc}, and $W_{u'}$ lies to the right of $W_u$, as ${\Delta}\geq DK^2$.

\subsubsection*{Selection} The tiles of $\calU'$ are selected from the longest to the shortest, by the rule
\[
u\in\calU'\iff\left\{\xi_{u'}:u'\in\calU',\ I_{u'}\supsetneq I_u\right\}\textrm{ is clean at scale }\ell(I_u),\qquad u\in\calU.
\]
We say that the tiles of $\calU'$ are \emph{kept}, and that the other tiles of $\calU$ are \emph{discarded}. The set in the rule only involves kept tiles which are longer than $u$. Thus the rule is a recursion on the length: when $u$ is reached, the longer tiles have already been kept or discarded. The collection $\calU'$ is basic, as a subcollection of $\calU$. For a kept tile $u$, the set in the rule is $\Xi_{\calU'}(u)$. Thus the rule says that each kept tile is clean in $\calU'$, that is, $\calU'$ is clean.

\subsubsection*{Counting} Fix $x\in\R$, and let $v_1,\ldots,v_N$ be the tiles of $\calU$ whose intervals contain $x$, so that $N=N_\calU(x)$. Their intervals are distinct dyadic intervals with a common point, and we order them so that
\[
I_{v_1}\supsetneq I_{v_2}\supsetneq\cdots\supsetneq I_{v_N}.
\]
An interval which contains $I_{v_j}$ contains $x$. Hence the tiles of $\calU$ whose intervals strictly contain $I_{v_j}$ are $v_1,\ldots,v_{j-1}$, and the set in the rule for $v_j$ is
\[
S_j\coloneqq\left\{\xi_{v_i}:i<j,\ v_i\in\calU'\right\}.
\]
With this notation, the rule reads
\[
v_j\textrm{ is discarded}\iff\textrm{two consecutive points of }S_j\textrm{ are at a distance in }W_{v_j}.
\]
For instance, $v_1$ and $v_2$ are kept, as $S_1$ is empty and $S_2$ has one point. Then $v_3$ is discarded if and only if $|\xi_{v_1}-\xi_{v_2}|\in W_{v_3}$, and in this case $v_4$ is kept, as $S_4=S_3$ and the same distance does not lie in $W_{v_4}$. In general, the count rests on three facts.
\begin{enumerate}
\item The set $S_{j+1}$ is $S_j\cup\{\xi_{v_j}\}$ if $v_j$ is kept, and $S_j$ otherwise. A new point creates at most two new pairs of consecutive points, and $N_{\calU'}(x)$ of the tiles $v_j$ are kept. Hence
\[
\#\left\{\textrm{pairs of points which are consecutive in some }S_j\right\}\leq2N_{\calU'}(x).
\]
\item To each discarded tile $v_j$ we assign one of these pairs, consecutive in $S_j$ and at a distance in $W_{v_j}$.
\item The windows $W_{v_1},\ldots,W_{v_N}$ are pairwise disjoint and a pair has one distance, so that no pair is assigned to two tiles.
\end{enumerate}
Therefore
\[
\#\left\{j:v_j\textrm{ is discarded}\right\}\leq2N_{\calU'}(x),\qquad N_\calU(x)\leq3N_{\calU'}(x).\qedhere
\]
\end{proof}
\subsection{Synthesis on a clean collection}\label{ss:synth}
This subsection contains the synthesis estimate for clean basic collections, Proposition \ref{p:synth}. Its proof realizes the framework of Subsections \ref{ss:clusters} and \ref{ss:energy} on a family of dyadic intervals, the cells, by an induction from longer to shorter cells. On a cell $Z$, the frequencies of the tiles whose intervals contain $Z$ form a clean set at scale $\ell(Z)$. This is the setting of Lemma \ref{l:energy}, and the energy of the clusters of these tiles controls their sum on $Z$. The induction descends from a cell $Z$ to its subcells, the dyadic subintervals of $Z$ whose length is the largest among the intervals of tiles strictly contained in $Z$. On the way down, the clusters merge, and their total energy on $Z$ does not exceed that of the clusters at the scale $\ell(Z)$, while the tiles whose intervals are subcells enter as new clusters of one tile each. The cleanness of the collection is what makes the subcells cells, so that the induction proceeds. The functions which are synthesized are the exponentials restricted to the intervals of the tiles,
\[
\psi_u\coloneqq\ind_{I_u}\e^{i\xi_u\cdot}.
\]
In Subsection \ref{ss:trunc}, they test the heavy tiles through Lemma \ref{l:same}.
\begin{proposition}\label{p:synth}
Let $1<r<r_0\leq2$, let the norm of $\Y$ satisfy $(\mathsf C^*_{r_0})$, and let $K\gg_{r_0,r}D^2$. Let $\calU$ be a clean basic collection and, for $u\in\calU$, let $y_u\in\Y$ with $|y_u|_\Y\leq1$. Then
\begin{equation}\label{e:synth}
\int_\R\Big|\sum_{u\in\calU}y_u\psi_u\Big|_\Y^r\lesssim\sum_{u\in\calU}|I_u|.
\end{equation}
\end{proposition}
\begin{proof}
In this proof, the notation \eqref{e:Gs} is referenced with $\calU\equiv\mathbb J$ and with the coefficients $w_u\coloneqq y_u\ind_{I_u}$. Thus
\[
G_S=\sum_{u\in S}y_u\psi_u,\qquad S\subset\calU,
\]
and $G=G_\calU$ is the sum in \eqref{e:synth}.

\subsubsection*{Cells} For a dyadic interval $Z$, let
\[
\mathcal A_Z\coloneqq\left\{v\in\calU:I_v\supset Z\right\},\qquad\mathcal L_Z\coloneqq\left\{v\in\calU:I_v\subsetneq Z\right\}.
\]
As dyadic intervals are nested or disjoint, the tiles whose intervals meet $Z$ are those of $\mathcal A_Z$ and $\mathcal L_Z$, so that $G\ind_Z=(G_{\mathcal A_Z}+G_{\mathcal L_Z})\ind_Z$. The intervals of the tiles of $\mathcal A_Z$ are nested. Thus $\#\mathcal A_Z\leq D$, as $N_\calU\leq D$, and the frequencies of the tiles of $\mathcal A_Z$ are pairwise distinct, by \eqref{e:modelc}. Accordingly, we identify each subcollection of $\mathcal A_Z$ with the set of the frequencies of its tiles. This defines the following objects.
\begin{itemize}
\item For $s>0$, the partition $\mathcal K_s(\mathcal A_Z)$ of $\mathcal A_Z$ into clusters at scale $s$, and the cleanness of $\mathcal A_Z$ at scale $s$.
\item The \emph{cells}: $Z$ is a cell if $\mathcal A_Z\neq\varnothing$ and $\mathcal A_Z$ is clean at scale $\ell(Z)$. The clusters of a cell $Z$ form the partition $\mathcal K_Z\coloneqq\mathcal K_{\ell(Z)}(\mathcal A_Z)$.
\item For $u\in\calU$, the collection $\mathcal A_{I_u}\setminus\{u\}$ of the tiles whose intervals strictly contain $I_u$, which is identified with $\Xi_\calU(u)$.
\end{itemize}
Let $u\in\calU$. By \eqref{e:modelc} and the lower bound on $\Lambda$, the frequency $\xi_u$ is at distance at least $\Lambda\ell(I_u)^{-1}\geq K\ell(I_u)^{-1}$ from $\Xi_\calU(u)$, which is clean at scale $\ell(I_u)$, as $u$ is clean. Hence $\Xi_\calU(u)\cup\{\xi_u\}$, which is identified with $\mathcal A_{I_u}$, is clean at scale $\ell(I_u)$, and its clusters are those of $\Xi_\calU(u)$ together with $\{\xi_u\}$. In other words, $I_u$ is a cell, and
\[
\mathcal K_{I_u}=\mathcal K_{\ell(I_u)}\left(\mathcal A_{I_u}\setminus\{u\}\right)\cup\left\{\{u\}\right\}.
\]

\subsubsection*{Energy on a cell} Let $Z$ be a cell. On $Z$, the coefficients of the tiles $v\in\mathcal A_Z$ are the constants $y_v$, as $Z\subset I_v$. As $\mathcal A_Z$ is clean at scale $\ell(Z)$, Definition \ref{d:energy} and Lemma \ref{l:energy} apply on $Z$, with $\mathcal A_Z$ in place of $\Xi$, and
\[
\mathcal E_{Z'}(\Theta)=\int_{Z'}\left(1+|G_\Theta|_\Y^r\right),\qquad\varnothing\neq\Theta\subset\mathcal A_Z,\quad Z'\subset Z.
\]
On the cell $Z$, the three items of Lemma \ref{l:energy} say the following.
\begin{enumerate}[label=(\alph*)]
\item The energy on $Z$ is the sum of the energies on the intervals of a partition of $Z$, such as the subcells below.
\item The energy of the clusters of $Z$ controls the sum of the tiles whose intervals contain $Z$:
\[
\int_Z|G_{\mathcal A_Z}|_\Y^r\leq\mathcal E_Z(\mathcal A_Z)\leq\sum_{\theta\in\mathcal K_Z}\mathcal E_Z(\theta).
\]
\item When the scale decreases below $\ell(Z)$, the clusters of $\mathcal A_Z$ merge, by Lemma \ref{l:cleanset}\ref{i:cs-mon}, and the sum of their energies on $Z$ is at most its value at the scale $\ell(Z)$.
\end{enumerate}

\subsubsection*{Subcells} Let $Z$ be a cell with $\mathcal L_Z\neq\varnothing$. The \emph{subcells} of $Z$ are the dyadic subintervals of $Z$ of length
\[
s_Z\coloneqq\max_{v\in\mathcal L_Z}\ell(I_v),
\]
and $\mathcal S_Z$ denotes their collection. As $s_Z<\ell(Z)$, the subcells partition $Z$. The descent from $Z$ to its subcells has the following properties.
\begin{enumerate}[label=(\roman*)]
\item\label{i:sub-anc} If $Z'\in\mathcal S_Z$, the tiles whose intervals strictly contain $Z'$ are those of $\mathcal A_Z$. Indeed, if $I_v\supsetneq Z'$, then $I_v$ and $Z$ are nested, and $I_v\subsetneq Z$ would contradict the maximality of $s_Z$. Hence $\mathcal A_{Z'}=\mathcal A_Z\cup\{u\}$ if $Z'=I_u$ for a tile $u$, and $\mathcal A_{Z'}=\mathcal A_Z$ otherwise.
\item\label{i:sub-clean} The collection $\mathcal A_Z$ is clean at scale $s_Z$. Indeed, let $u\in\mathcal L_Z$ with $\ell(I_u)=s_Z$. Then $I_u$ is a subcell, and $\mathcal A_{I_u}\setminus\{u\}=\mathcal A_Z$ by \ref{i:sub-anc}. As $u$ is clean, this collection is clean at scale $\ell(I_u)=s_Z$.
\item\label{i:sub-cell} Each subcell $Z'$ is a cell, and
\[
\mathcal K_{Z'}=\begin{cases}\mathcal K_{s_Z}(\mathcal A_Z)\cup\left\{\{u\}\right\}&\textrm{if }Z'=I_u\textrm{ for a tile }u,\\ \mathcal K_{s_Z}(\mathcal A_Z)&\textrm{otherwise.}\end{cases}
\]
Indeed, if $Z'=I_u$, this is the last display of the Cells paragraph, by \ref{i:sub-anc}. Otherwise, $\mathcal A_{Z'}=\mathcal A_Z$ is nonempty and clean at scale $s_Z=\ell(Z')$, by \ref{i:sub-clean}.
\item\label{i:sub-part} The interval of each tile of $\mathcal L_Z$ is a subcell, or is strictly contained in exactly one subcell. Thus
\[
\mathcal L_Z=\bigcup_{Z'\in\mathcal S_Z}\left(\mathcal L_{Z'}\cup\left\{u\in\calU:I_u=Z'\right\}\right),
\]
the union is disjoint, and $\#\mathcal L_{Z'}<\#\mathcal L_Z$ for $Z'\in\mathcal S_Z$, as a tile of $\mathcal L_Z$ whose interval has length $s_Z$ belongs to no $\mathcal L_{Z'}$.
\end{enumerate}

\subsubsection*{Induction} We claim that, for every cell $Z$,
\begin{equation}\label{e:IH}
\int_Z|G|_\Y^r\leq\sum_{\theta\in\mathcal K_Z}\mathcal E_Z(\theta)+\sum_{v\in\mathcal L_Z}\mathcal E_{I_v}(\{v\}).
\end{equation}
The first sum is the energy of the clusters of the tiles whose intervals contain $Z$. The second one is the energy of the tiles whose intervals are strictly contained in $Z$, each on its own interval, which is a cell. We argue by induction on $\#\mathcal L_Z$. If $\mathcal L_Z=\varnothing$, then $G\ind_Z=G_{\mathcal A_Z}\ind_Z$, and \eqref{e:IH} is the inequality displayed in the paragraph Energy on a cell, that is, Lemma \ref{l:energy}\ref{i:en-sub} on $Z$. Otherwise, by \ref{i:sub-cell} and \ref{i:sub-part}, each subcell $Z'$ of $Z$ is a cell with $\#\mathcal L_{Z'}<\#\mathcal L_Z$, so that \eqref{e:IH} holds on $Z'$, and the clusters of $Z'$ are those of $\mathcal K_{s_Z}(\mathcal A_Z)$, together with $\{u\}$ if $Z'=I_u$. Summing \eqref{e:IH} over the subcells, the energies of the new clusters $\{u\}$ join the second sum, by \ref{i:sub-part}, and
\[
\int_Z|G|_\Y^r=\sum_{Z'\in\mathcal S_Z}\int_{Z'}|G|_\Y^r\leq\sum_{\kappa\in\mathcal K_{s_Z}(\mathcal A_Z)}\sum_{Z'\in\mathcal S_Z}\mathcal E_{Z'}(\kappa)+\sum_{v\in\mathcal L_Z}\mathcal E_{I_v}(\{v\}).
\]
By Lemma \ref{l:energy}\ref{i:en-add} and \ref{i:en-mon},
\[
\sum_{\kappa\in\mathcal K_{s_Z}(\mathcal A_Z)}\sum_{Z'\in\mathcal S_Z}\mathcal E_{Z'}(\kappa)=\sum_{\kappa\in\mathcal K_{s_Z}(\mathcal A_Z)}\mathcal E_Z(\kappa)\leq\sum_{\theta\in\mathcal K_Z}\mathcal E_Z(\theta),
\]
and \eqref{e:IH} follows.

\subsubsection*{Conclusion} Let $Z_1,\ldots,Z_n$ be the maximal elements, under inclusion, of the collection $\{I_u:u\in\calU\}$. These dyadic intervals are pairwise disjoint. As distinct tiles have distinct intervals, each $Z_i$ is the interval of exactly one tile $u_i$, and $\mathcal A_{Z_i}=\{u_i\}$ by maximality, so that $Z_i$ is a cell with $\mathcal K_{Z_i}=\{\{u_i\}\}$. Each tile of $\calU$ is one of the tiles $u_i$, or belongs to exactly one of the collections $\mathcal L_{Z_i}$. As $\psi_u$ vanishes outside $I_u$ for $u\in\calU$, the sum $G$ in \eqref{e:synth} vanishes outside $Z_1\cup\cdots\cup Z_n$. Hence, by \eqref{e:IH} on each $Z_i$,
\[
\begin{split}
\int_\R|G|_\Y^r=\sum_{i=1}^n\int_{Z_i}|G|_\Y^r&\leq\sum_{i=1}^n\Big(\mathcal E_{Z_i}(\{u_i\})+\sum_{v\in\mathcal L_{Z_i}}\mathcal E_{I_v}(\{v\})\Big)\\
&=\sum_{u\in\calU}\mathcal E_{I_u}(\{u\})\leq2\sum_{u\in\calU}|I_u|,
\end{split}
\]
which is \eqref{e:synth}.
\end{proof}
\begin{remark*}
Two models clarify the roles of the assumptions of Proposition \ref{p:synth} and the structure of its proof. If $\Y$ is a Hilbert space and $\Lambda\geq D$, then \eqref{e:synth} holds with $r=2$ for every basic collection $\calU$, clean or not. Indeed, let $u,u'\in\calU$ with $I_{u'}\subsetneq I_u$. Then $\ell(I_{u'})|\xi_u-\xi_{u'}|\geq\Lambda$ by \eqref{e:modelc}, and
\[
\Big|\int_\R\psi_u\overline{\psi_{u'}}\Big|=\Big|\int_{I_{u'}}\e^{i(\xi_u-\xi_{u'})x}\d x\Big|\leq2\Lambda^{-1}|I_{u'}|.
\]
For each $u'$ there are at most $D-1$ such tiles $u$, and expanding the square yields
\[
\int_\R\Big|\sum_{u\in\calU}y_u\psi_u\Big|_\Y^2\leq\left(1+4D\Lambda^{-1}\right)\sum_{u\in\calU}|I_u|.
\]
This $TT^*$ argument compares two exponentials at a time. Under $(\mathsf C^*_{r_0})$, orthogonality is available in the form \eqref{e:win} only, that is for all the exponentials which are present on an interval at once. The cells are the intervals where this form applies, and cleanness provides them.

We then compare to the case where the tiles are pairwise disjoint dyadic rectangles $t=I_t\times\omega_t$ of area one of the Walsh phase plane, with the Walsh wave packets $w_t$ of \cite{DP14}*{Section 3}, renormalized in $L^\infty$, in place of the functions $\psi_u$. If $Z\subset I_t$ is a dyadic interval, and $\omega$ is the dyadic interval of length $\ell(Z)^{-1}$ which contains $\omega_t$, then
\[
w_t\ind_Z=\pm w_{Z\times\omega}.
\]
In other words, on $Z$ the wave packet of $t$ is, up to the sign, the wave packet of the tile with interval $Z$ below $t$ in the Fefferman order. Thus every such $Z$ is a cell. Its clusters correspond to the tiles with interval $Z$ which lie below a tile of the collection, and the functions $G_\kappa$ are constant multiples of their wave packets on $Z$. Two of these tiles are \emph{frequency brothers} if their frequency intervals are the lower and upper halves $\omega_1,\omega_2$ of a dyadic interval $\omega'$, that is, if they are the two tiles of a bitile. In this case, if $Z_1,Z_2$ are the two halves of $Z$,
\[
w_{Z\times\omega_1}=w_{Z_1\times\omega'}+w_{Z_2\times\omega'},\qquad w_{Z\times\omega_2}=w_{Z_1\times\omega'}-w_{Z_2\times\omega'},
\]
and merging is the passage from the two frequency brothers to the tiles $Z_1\times\omega'$ and $Z_2\times\omega'$. If $a,b\in\Y$ are the coefficients of the frequency brothers, then $aw_{Z\times\omega_1}+bw_{Z\times\omega_2}=(a+b)w_{Z_1\times\omega'}+(a-b)w_{Z_2\times\omega'}$, and \eqref{e:dcl} reads
\[
\frac{|Z|}2\left(|a+b|_\Y^r+|a-b|_\Y^r\right)\leq|Z|\left(|a|_\Y^r+|b|_\Y^r\right).
\]
Thus merging does not increase the energy without the summand $1$, the counterpart of Lemma \ref{l:energy}\ref{i:en-mon} holds for the latter, and the induction yields \eqref{e:synth} with no restriction on the overlap. This is the inductive procedure mentioned in the Introduction. In the Fourier case, the frequencies of a cluster on a cell $Z$ lie in an interval of length $(K\ell(Z))^{-1}$, different clusters are at distance at least $K\ell(Z)^{-1}$, by Lemma \ref{l:cleanset}\ref{i:cs-res}, and merging produces the errors in \eqref{e:cell}. The summand $1$ in the energy absorbs them, under the restriction $K\gg_{r_0,r}D^2$ on the overlap. In both models, the proof uses the same two properties of the energy, the additivity \ref{i:en-add} and the comparison with the clean scale \ref{i:en-mon} of Lemma \ref{l:energy}.
\end{remark*}
\subsection{The packing of separated collections}\label{ss:trunc}
Let $\B$ be a UMD space. By Lemma \ref{l:cl}, $\B$ has an equivalent norm satisfying $(\mathsf C_{q_0})$ for some $2\leq q_0<\infty$. As \eqref{e:SP}, the UMD property and the cotype do not depend on the choice of an equivalent norm, we replace the norm of $\B$ by this one, and $\Y$ carries its dual norm. By possibly enlarging $q_0$, assume that $\B$ has cotype $q_0$ as well. Denote $r_0\coloneqq q_0'$ and fix $1<r<r_0$. We prove that the single tile packing property holds with a finite exponent $q$ depending on $q_0$ and $r$. For $\|f\|_\infty\leq1$ the size is bounded by an absolute  constant  via \eqref{e:max}. Thus it suffices to deal with the case $0<\lambda\lesssim 1$. By enlarging the implicit constant, it actually suffices to work with $\lambda\in\{2^{-n}:n\in\N\}$, and we do so below. In what follows, the assumption $\|f\|_\infty\leq1$ is also understood to hold without further explicit mention.

\subsubsection*{Parameters} Let $C_0\geq2$ be a power of two such that Proposition \ref{p:synth} holds for $K\geq C_0D^2$, let $C_1$ be the constant of Lemma \ref{l:same}, and $B\coloneqq\lceil r'\rceil$. For a power of two $C_\sharp\geq2$, let
\begin{equation}\label{e:par}
D\coloneqq C_\sharp\lambda^{-B},\qquad K\coloneqq C_0D^2,\qquad\Delta\coloneqq DK^2,\qquad R\coloneqq C_1\lambda^{-1},\qquad\Lambda\coloneqq K+6R.
\end{equation}
The numbers $D$, $K$ and $\Delta$ are powers of two, as $\lambda^{-1}$ is. Here $D$ is the overlap at which Proposition \ref{p:synth} is applied, and $K$ the corresponding constant; $R$ bounds the displacements in Lemma \ref{l:same}; and $\Lambda$ is the separation of the collections under study, which spaces the frequencies of their tests by the factor $K$, see \eqref{e:space} below. Subsection \ref{ss:clean} is used with these values of $D$, $K$ and $\Delta$, and with $K$ in place of $\Lambda$.

The core of the proof is the following packing estimate for $\Lambda$-disjoint collections. The UMD property and the cotype of $\B$ enter the proof of Theorem \ref{t:B} through Lemma \ref{l:sep} only, as Proposition \ref{p:trunc} holds in every space with a norm satisfying $(\mathsf C_{q_0})$.
\begin{proposition}\label{p:trunc}
There exists a power of two $C_\sharp$ such that the following holds for the parameters \eqref{e:par}. If $F\subset\R$ is a set of finite measure, $|f|_\B\leq\ind_F$, and $\calU$ is a $\lambda$-heavy $\Lambda$-disjoint collection, then
\begin{equation}\label{e:trunc}
\sum_{u\in\calU}|I_u|\lesssim\lambda^{-A}|F|,\qquad A\coloneqq q_0+r'+1.
\end{equation}
\end{proposition}
No bound on the overlap of $\calU$ is assumed. The overlap $D$ of \eqref{e:par} is that of the blocks into which the proof splits the collection. It affects \eqref{e:trunc} through the logarithm of $\Delta$ only, which accounts for the summand $1$ in $A$.

\begin{proof}[Proof of Proposition \ref{p:trunc}]
The proof is by duality. Each tile $u$ of the collection is tested by a local Fourier coefficient of $f$, that is, by an exponential restricted to a dyadic interval $Q_u$ of the length of $I_u$, and sums of these exponentials are estimated by Proposition \ref{p:synth}. That proposition requires a clean basic collection. The tests are first split into classes, at a cost controlled by the Bessel inequality of Lemma \ref{c:bessel}, so that the tests of a class have distinct intervals and separated scales. Each class is then split into blocks of $D$ consecutive generations. A block has overlap at most $D$, and a clean subcollection of it is extracted by Lemma \ref{l:clean}. A point which lies in $N$ intervals of a class lies in at most $1+N/D$ blocks. Thus, when the estimates for the blocks are summed, the surplus is the total length of the class times a multiple of $D^{-1}$, and it is absorbed as $D$ is large.

\subsubsection*{Tests} For $u\in\calU$, let $n_u$, $k_u$, $Q_u$ and $\eta_u$ be as in Lemma \ref{l:same}, so that $|n_u|,|k_u|\leq R$ and, for a constant $c>0$, the norm of $\widehat f_{Q_u}(\eta_u)$ is at least $c\lambda$. Let $y_u\in\Y$ be a norming functional of $\widehat f_{Q_u}(\eta_u)$, and
\[
\psi_u\coloneqq\ind_{Q_u}\e^{-i\eta_u\cdot}.
\]
The interval $Q_u$ is dyadic and $\ell(Q_u)=\ell(I_u)$, so that $(Q_u,-\eta_u)$ is a unit tile, and $\psi_u$ is the function of Subsection \ref{ss:synth} for this tile. By the definition of the local Fourier coefficients,
\begin{equation}\label{e:test}
\Big\langle y_u,\int_\R\psi_uf\Big\rangle=|Q_u|\big|\widehat f_{Q_u}(\eta_u)\big|_\B\geq c\lambda|Q_u|.
\end{equation}
For $\calU'\subset\calU$, let $\mathcal W(\calU')$ be the collection of the tiles $(Q_u,-\eta_u)$, $u\in\calU'$.

\subsubsection*{Separation} Let $u\neq v\in\calU$ with $Q_v\subset Q_u$. Then $\ell(I_v)\leq\ell(I_u)$ and $I_v\subset(4R+1)I_u\subset\Lambda I_u$, so that $|\xi_u-\xi_v|>\Lambda\ell(I_v)^{-1}$ by \eqref{e:Lsep}. As $|\eta_u-\xi_u|\leq\frac{2\pi}3R\ell(I_u)^{-1}$, and the same holds for $v$,
\begin{equation}\label{e:space}
|\eta_u-\eta_v|>\Big(\Lambda-\frac{4\pi}3R\Big)\ell(I_v)^{-1}\geq K\ell(Q_v)^{-1},\qquad u\neq v\in\calU,\quad Q_v\subset Q_u.
\end{equation}
In particular, distinct tiles of $\calU$ give distinct tiles of $\mathcal W(\calU)$.

\subsubsection*{Classes} Let $Q$ be a dyadic interval. By \eqref{e:space}, the frequencies $\eta_u$ of the tiles $u\in\calU$ with $Q_u=Q$ are pairwise distinct, and they form a $2\pi\ell(Q)^{-1}$-separated set, as $K\geq2\pi$. Hence, by \eqref{e:test} and Lemma \ref{c:bessel},
\[
(c\lambda)^{q_0}\cdot\#\left\{u\in\calU:Q_u=Q\right\}\leq\sum_{\substack{u\in\calU\\ Q_u=Q}}\big|\widehat f_Q(\eta_u)\big|_\B^{q_0}\lesssim\langle|f|_\B\rangle_{q_0,Q}^{q_0}\leq1.
\]
Thus at most $C\lambda^{-q_0}$ tiles of $\calU$ have the same interval $Q_u$, and $\calU$ splits into $\lesssim\lambda^{-q_0}\log_2\Delta$ classes, according to the residue of $\log_2\ell(Q_u)$ modulo $\log_2\Delta$, and so that distinct tiles of a class have distinct intervals $Q_u$. Let $\mathcal V$ be a class. Distinct tiles of $\mathcal W(\mathcal V)$ have distinct intervals, and the lengths of two nested ones differ at least by the factor $\Delta$. Together with \eqref{e:space}, this shows that $\mathcal W(\mathcal V)$ is $\Delta$-separated and $K$-spaced.

\subsubsection*{Blocks} For $u\in\mathcal V$, let $g(u)$ be the number of the tiles $v\in\mathcal V$ with $Q_v\supsetneq Q_u$. For integers $b\geq0$, let
\[
\mathcal V_b\coloneqq\left\{u\in\mathcal V:bD\leq g(u)<(b+1)D\right\},\qquad E_b\coloneqq\bigcup_{u\in\mathcal V_b}Q_u,\qquad E\coloneqq\bigcup_{u\in\mathcal V}Q_u.
\]
Fix $x\in\R$ and let $N\coloneqq N_{\mathcal W(\mathcal V)}(x)$. The intervals $Q_u$, $u\in\mathcal V$, which contain $x$ are distinct and nested, and an interval which contains one of them contains $x$. Hence the values of $g$ at the corresponding tiles are $0,1,\ldots,N-1$. Thus at most $D$ of these tiles belong to $\mathcal V_b$, and $x\in E_b$ if and only if $bD<N$. It follows that each collection $\mathcal W(\mathcal V_b)$ is $D$-overlapping, hence basic, and that
\begin{equation}\label{e:blocks}
\sum_{b\geq0}\ind_{E_b}=\Big\lceil\frac{N_{\mathcal W(\mathcal V)}}D\Big\rceil\leq\ind_E+\frac{N_{\mathcal W(\mathcal V)}}D.
\end{equation}

\subsubsection*{Synthesis and duality} Fix $b\geq0$. By Lemma \ref{l:clean}, there is $\mathcal V_b'\subset\mathcal V_b$ such that $\mathcal W(\mathcal V_b')$ is a clean basic collection and $N_{\mathcal W(\mathcal V_b)}\leq3N_{\mathcal W(\mathcal V_b')}$. Integrating,
\[
S_b\coloneqq\sum_{u\in\mathcal V_b}|Q_u|\leq3S_b',\qquad S_b'\coloneqq\sum_{u\in\mathcal V_b'}|Q_u|.
\]
The norm of $\Y$ satisfies $(\mathsf C^*_{r_0})$ by Lemma \ref{l:cl}, and $K=C_0D^2$. Hence Proposition \ref{p:synth}, for the tiles of $\mathcal W(\mathcal V_b')$ and the coefficients $y_u$, yields
\[
\int_\R\Big|\sum_{u\in\mathcal V_b'}y_u\psi_u\Big|_\Y^r\lesssim S_b'.
\]
The functions $\psi_u$, $u\in\mathcal V_b'$, vanish outside $E_b$. Thus, summing \eqref{e:test} over $u\in\mathcal V_b'$, and by H\"older's inequality,
\[
c\lambda S_b'\leq\int_{E_b}\Big|\sum_{u\in\mathcal V_b'}y_u\psi_u\Big|_\Y|f|_\B\lesssim(S_b')^{\frac1r}\Big(\int_{E_b}|f|_\B^{r'}\Big)^{\frac1{r'}}.
\]
Therefore, for a constant $C_2$ depending only on $r$, $c$ and the constant in \eqref{e:synth}, hence not on $C_\sharp$,
\begin{equation}\label{e:S}
S_b\leq P\int_{E_b}|f|_\B^{r'},\qquad P\coloneqq C_2\lambda^{-r'}.
\end{equation}

\subsubsection*{Summation} Let $S\coloneqq\sum_{u\in\mathcal V}|Q_u|$, which is the integral of $N_{\mathcal W(\mathcal V)}$. Summing \eqref{e:S} over $b$, by \eqref{e:blocks} and as $|f|_\B\leq\ind_F$,
\[
S=\sum_{b\geq0}S_b\leq P\int_\R\Big(\ind_E+\frac{N_{\mathcal W(\mathcal V)}}D\Big)|f|_\B^{r'}\leq P|F|+\frac PDS.
\]
Let $C_\sharp\geq2C_2$. Then $D\geq2P$ by \eqref{e:par}, as $B\geq r'$, and therefore $S\leq2P|F|$. As $|I_u|=|Q_u|$ for $u\in\calU$, summing over the classes yields
\[
\sum_{u\in\calU}|I_u|\lesssim\lambda^{-q_0}\log_2\Delta\cdot\lambda^{-r'}|F|.
\]
As $\Delta=C_0^2C_\sharp^5\lambda^{-5B}$, this is \eqref{e:trunc}.
\end{proof}
\subsection{Proof of Theorem \ref{t:B}}\label{ss:pfB}
The assumptions and the normalizations of Subsection \ref{ss:trunc} are in force, with $C_\sharp$ as in Proposition \ref{p:trunc}. Let $F\subset\R$ be a set of finite measure, $|f|_\B\leq\ind_F$, and let $\calU$ be a $\lambda$-heavy strongly disjoint collection. By Lemma \ref{l:sep}, $\calU$ contains a $\Lambda$-disjoint collection $\calU'$, and Proposition \ref{p:trunc} applies to $\calU'$, which is $\lambda$-heavy. Hence
\[
\sum_{u\in\calU}|I_u|\lesssim\Lambda^C\lambda^{-q_0}\sum_{u\in\calU'}|I_u|\lesssim\Lambda^C\lambda^{-q_0-A}|F|.
\]
As $\Lambda\lesssim\lambda^{-2B}$ by \eqref{e:par}, the right hand side is $\lesssim\lambda^{-q}|F|$ for a suitable $q$, which is \eqref{e:SP}.
\section{The size lemma}\label{s:size}
In this section, $\B$ is a Banach space with the property \eqref{e:SP}, $F\subset\R$ is a set of finite measure and $|f|_\B\leq\ind_F$. By \eqref{e:max}, there is an absolute constant $\lambda_0$ such that $\size^\star(P;f)<2\lambda_0$ for all bitiles $P$. The main result of this section is the following decomposition of a collection of bitiles into levels.
\begin{proposition}\label{p:levels}
Let $\P$ be a finite collection of bitiles. There are finite collections $\bT_n$, $n\geq0$, of tops, with
\begin{equation}\label{e:topsn}
\sum_{t\in\bT_n}|I_t|\lesssim2^{qn}|F|,\qquad\bigcup_{t\in\bT_n}I_t\subset\left\{\M\ind_F\gtrsim2^{-n}\right\},
\end{equation}
such that the collections defined recursively by
\[
\P^{(0)}\coloneqq\P,\qquad\P_n\coloneqq\bigcup_{t\in\bT_n}\P^{(n)}(t),\qquad\P^{(n+1)}\coloneqq\P^{(n)}\setminus\P_n,
\]
satisfy
\begin{equation}\label{e:leveln}
\size^\star(P;f)<2^{1-n}\lambda_0,\qquad P\in\P^{(n)}.
\end{equation}
Moreover,
\[
\ind_{I_P}T_mf=0,\qquad m\in M_{\omega_P},\quad P\in\P\setminus\bigcup_{n\geq0}\P_n.
\]
\end{proposition}
The levels are obtained by iterating the next proposition, the analogue of the energy lemma \cite{DLMV}*{Lemma 3.13}.
\begin{proposition}\label{p:size}
Let $\lambda>0$ and let $\P$ be a finite collection of bitiles. There is a finite collection $\bT$ of tops, with
\begin{equation}\label{e:tops}
\sum_{t\in\bT}|I_t|\lesssim\lambda^{-q}|F|,\qquad\bigcup_{t\in\bT}I_t\subset\left\{\M\ind_F\gtrsim\lambda\right\},
\end{equation}
such that
\[
\size^\star(P;f)<\lambda,\qquad P\in\P\setminus\bigcup_{t\in\bT}\P(t).
\]
\end{proposition}
\begin{proof}[Proof of Proposition \ref{p:levels}]
Apply Proposition \ref{p:size} to $\P^{(n)}$ and $\lambda=2^{-n}\lambda_0$, for $n=0,1,\ldots$ in turn; as $\lambda_0$ is absolute, \eqref{e:tops} yields \eqref{e:topsn}. A bitile which belongs to all the collections $\P^{(n)}$ has $\size^\star(P;f)=0$, and the last claim follows from \eqref{e:sizeT}.
\end{proof}
\begin{proof}[Proof of Proposition \ref{p:size}]
Assume $\P\neq\varnothing$, the other case being immediate. The tops are placed above a strongly disjoint collection of heavy unit tiles, which is selected greedily.

\subsubsection*{Heavy tiles} For each $P\in\P$ with $\size^\star(P;f)\geq\lambda$, choose $\xi\in\omega_P^\circ$ and a unit tile $v(P)\in\calU(P,\xi)$ with $\size(v(P);f)>\frac\lambda2$, and let $\mathcal V_0$ be the finite collection of these tiles. We say that a unit tile $v$ is \emph{below} the unit tile $u$ if
\begin{equation}\label{e:below}
I_v\subset3I_u,\qquad|\xi_v-\xi_u|\leq10\ell(I_v)^{-1}.
\end{equation}

\subsubsection*{Selection} Let $\mathcal V\coloneqq\mathcal V_0$. As long as $\mathcal V$ is nonempty, select a tile of $\mathcal V$ of maximal length, and remove from $\mathcal V$ all the tiles below it. As $\mathcal V_0$ is finite, the selection stops. The lengths of the selected tiles $u_1,u_2,\ldots$ are nonincreasing, and $u_n$ is not below $u_m$ when $m<n$. The triple of a dyadic interval is a union of three dyadic intervals of the same length, with the same half-open convention, so that a dyadic interval of at most this length is either contained in the triple or disjoint from it. Therefore
\[
|\xi_{u_n}-\xi_{u_m}|\leq10\ell(I_{u_n})^{-1}\implies I_{u_n}\cap3I_{u_m}=\varnothing,\qquad m<n,
\]
and this implication is symmetric in the two tiles when their lengths are equal. Hence the collection $\calU$ of the selected tiles is $\frac\lambda2$-heavy and strongly disjoint, and by \eqref{e:SP}
\begin{equation}\label{e:selected}
\sum_{u\in\calU}|I_u|\lesssim\lambda^{-q}|F|.
\end{equation}
Moreover, each $v\in\mathcal V_0$ is below some $u\in\calU$ with $\ell(I_v)\leq\ell(I_u)$.

\subsubsection*{Tops} For $u\in\calU$ let
\[
j_u\coloneqq\Big\lfloor\frac1J\log_2\frac1{2^8\ell(I_u)}\Big\rfloor,
\]
so that $2^{-Jj_u}$ is the least $J$-dyadic length not smaller than $2^8\ell(I_u)$, and let $\bT(u)$ be the collection of the tops $(I,\xi_u)$ with $I\in\calD_{j_u}$ and $I\cap2^8I_u\neq\varnothing$; there are at most two such intervals, and they are contained in $2^{J+10}I_u$. Let $\bT$ be the union of the collections $\bT(u)$, $u\in\calU$. Then \eqref{e:tops} follows from \eqref{e:selected} and \eqref{e:max}, as $\calU$ is $\frac\lambda2$-heavy.

\subsubsection*{Bitiles of large size} Let $P\in\P$ with $\size^\star(P;f)\geq\lambda$, and write $v(P)=(I,\xi)$. Then $v(P)$ is below some $u\in\calU$ with $\ell(I)\leq\ell(I_u)$. The interval $I_P$ meets $I\subset3I_u$, and
\[
\ell(I_P)\leq\rho\ell(I)\leq\rho\ell(I_u),\qquad\textrm{whence}\qquad I_P\subset(3+2\rho)I_u\subset2^8I_u.
\]
As $I_P$ is $J$-dyadic and not longer than the intervals of the tops of $\bT(u)$, it is contained in $I_t$ for some $t\in\bT(u)$. Moreover, by \eqref{e:below},
\[
|\xi-\xi_u|\leq10\ell(I)^{-1}\leq10\rho\ell(\omega_P),\qquad\textrm{whence}\qquad\xi_t=\xi_u\in(24+20\rho)\omega_P=\cl{\omega_P}.
\]
Thus $P\in\P(t)$.
\end{proof}
\section{Pointwise estimates outside exceptional sets}\label{s:pw}
This section contains the proof of Proposition \ref{p:model}. The scheme is that of \cite{DP14}*{Section 3} and \cite{DDP14}*{Section 7}. The model sum of a tree satisfies an exponential estimate, at each point a single tree suffices at each level of Proposition \ref{p:levels}, and the exceptional sets of the trees are removed. The density of the trees plays no role.

The function $N$ is fixed throughout. Lemma \ref{l:onetree} reduces the model sum of a level, at each point, to the model sum of a single tree, up to one bitile controlled by the size. The phase-space projection of such a tree is the subject of Proposition \ref{p:psp}, and Proposition \ref{p:tree} provides the exponential estimate for the tree operator via maximal truncations of three fixed multipliers. The projection is constructed in Subsections \ref{ss:stop} and \ref{ss:cut}, and Proposition \ref{p:psp} is proved in Subsection \ref{ss:psp}. The levels are summed in Subsections \ref{ss:sum} and \ref{ss:pfmodel}.

\subsection{Chains and levels}\label{ss:chains}
For a collection $\P$ of bitiles and $x\in\R$, the \emph{chain} of $\P$ at $x$ is
\[
\P[x]\coloneqq\left\{P\in\P:x\in I_P,\ N(x)\in\omega_{P_2}\right\},\qquad\textrm{so that}\qquad\Car_\P f(x)=\sum_{P\in\P[x]}T_{m_P(\cdot,N(x))}f(x).
\]
By \eqref{e:sepO}, distinct bitiles of a chain have distinct lengths.

In the rest of this subsection and in Subsection \ref{ss:pfmodel}, $\B$, $F$ and $f$ are as in Section \ref{s:size}, $\P$ is a finite collection of bitiles, and $\bT_n$, $\P^{(n)}$ and $\P_n$ are those of Proposition \ref{p:levels}: $\P^{(n)}$ is what remains of $\P$ after $n$ steps, and $\size^\star(P;f)<2^{1-n}\lambda_0$ for $P\in\P^{(n)}$. The level $\P_n$ is defined with the wide windows, and the trees of the level with the narrow ones, see \eqref{e:Pt}:
\[
\P_n=\bigcup_{t\in\bT_n}\P^{(n)}(t),\qquad\tr_t\coloneqq\left(\P^{(n)}\right)^\circ(t)\subset\P^{(n)}(t),\qquad t\in\bT_n.
\]
\begin{lemma}\label{l:onetree}
Let $n\geq0$. The model sum $\Car_{\P_n}f$ of the level vanishes outside the union of the intervals $I_t$, $t\in\bT_n$, and
\begin{equation}\label{e:onetree}
\left|\Car_{\P_n}f(x)\right|_\B\lesssim2^{-n}+\max_{\substack{t\in\bT_n\\ x\in I_t}}\left|\Car_{\tr_t}f(x)\right|_\B,\qquad x\in\bigcup_{t\in\bT_n}I_t.
\end{equation}
\end{lemma}
\begin{proof}
The chain $\P_n[x]$ is empty if $x$ lies outside the intervals $I_t$, $t\in\bT_n$. Let $x\in\R$ with $\P_n[x]\neq\varnothing$, let $P$ be the bitile of largest spatial length in $\P_n[x]$, and $t\in\bT_n$ with $P\in\P^{(n)}(t)$. Let $P'\in\P_n[x]\setminus\{P\}$, so that $I_{P'}\subsetneq I_P$. As $N(x)$ belongs to $\omega_P+6\ell(\omega_P)$ and to $\omega_{P'}+6\ell(\omega_{P'})$, the windows of the two bitiles are nested, $\cl{\omega_P}\subset\omega_{P'}^\circ$, by the first inclusion of \eqref{e:windows}. As $\xi_t\in\cl{\omega_P}$ and $I_{P'}\subset I_t$, we obtain $P'\in\tr_t$. As $\tr_t\subset\P^{(n)}(t)\subset\P_n$, it follows that
\[
\P_n[x]\setminus\{P\}\subset\tr_t[x]\subset\P_n[x].
\]
Thus $\Car_{\P_n}f(x)-\Car_{\tr_t}f(x)$ is either zero or $\Car_{\{P\}}f(x)$, and \eqref{e:onetree} follows from \eqref{e:sizeT} and \eqref{e:leveln}.
\end{proof}
Lemma \ref{l:onetree} plays the role of the crown inequality \cite{DP14}*{(3.4)}. The longest bitile of the chain selects a top, possibly one of several. Neither a partition of the level into disjoint trees nor a bound on the overlap of the trees is needed.

The removal of the levels creates no gaps in the trees. If a bitile remains after the removal of some levels, so does every longer bitile above it whose narrow window meets its own, as the wide window of a tree which removed the longer bitile would also have collected the shorter one. This is the content of the next lemma: the definition of \emph{nested trees} may be found in \eqref{e:nested}.
\begin{lemma}\label{l:nested}
Let $n\geq0$. If $P'\in\P^{(n)}$ and $P\in\P$ satisfy
\[
I_{P'}\subsetneq I_P,\qquad\omega_{P'}^\circ\cap\omega_P^\circ\neq\varnothing,
\]
then $P\in\P^{(n)}$. In particular, if $\P$ is complete, then the trees $\tr_t$, $t\in\bT_n$, are nested.
\end{lemma}
\begin{proof}
Suppose that $P\notin\P^{(n)}$. Then $P$ must have been selected earlier, whence $P\in\P^{(k)}(t')$ for some $k<n$ and $t'\in\bT_k$, that is $I_P\subset I_{t'}$ and $\xi_{t'}\in\cl{\omega_P}$. As $I_{P'}\subsetneq I_P$ and the narrow windows of $P$ and $P'$ meet, the wide windows are nested, $\cl{\omega_P}\subset\cl{\omega_{P'}}$, by the second inclusion of \eqref{e:windows}. Hence $\xi_{t'}\in\cl{\omega_{P'}}$. As $I_{P'}\subset I_{t'}$ and $P'\in\P^{(k)}$, we obtain $P'\in\P^{(k)}(t')\subset\P_k$, which contradicts $P'\in\P^{(n)}$.

Let now $\P$ be complete, with $I_0$ as in the definition of completeness. Let $t\in\bT_n$, let $j<j'$ in $\mathbf j_{\tr_t}$ and $P'\in\tr_t(j')$, and let $I$ be the interval of $\calD_j$ which contains $I_{P'}$. Both $I_t$ and $I_0$ contain $I_{P'}$ and the spatial intervals of the bitiles of $\tr_t(j)$, whose length is $\ell(I)$. As all these intervals are $J$-dyadic, $I\subset I_t\cap I_0$, and the bitile $P\coloneqq(I,\omega(j))$ belongs to $\P$. As $\xi_t\in \omega(j)^\circ\cap \omega(j')^\circ$, the first part yields $P\in\P^{(n)}$. Hence $P\in\tr_t$, and $I_{P'}\subset E_j(\tr_t)$.
\end{proof}

\subsection{The tree estimate}\label{ss:tree}
The model sum of a tree $\tr$ involves $f$ through the functions $T_mf$, $m\in M_{\omega_P}$, $P\in\tr$, only. The next proposition replaces $f$ by a function which is bounded by the size of the tree and supported near its top interval, up to an error which is controlled in every $L^p$ norm. It is proved in Subsection \ref{ss:psp}.
\begin{proposition}\label{p:psp}
Let $\B$ be a Banach space, $\tr$ a tree with top $t$, $f\in L^\infty(\R;\B)$ and $\sigma\coloneqq\size(\tr;f)$. There is $\Pi_\tr f\in L^\infty(\R;\B)$, supported in $2I_t$, such that the function
\begin{equation}
\label{e:Rtdef}
\mathcal R_\tr f\coloneqq\sum_{P\in\tr}\ind_{I_P}\sup_{m\in M_{\omega_P}}\left|T_m(f-\Pi_\tr f)\right|_\B
\end{equation}
satisfies
\begin{equation}\label{e:pspab}
\left\|\Pi_\tr f\right\|_{L^\infty(\R;\B)}\lesssim\sigma,\qquad\left\|\mathcal R_\tr f\right\|_{L^p(\R)}\lesssim p\sigma|I_t|^{\frac1p},\quad1\leq p<\infty.
\end{equation}
\end{proposition}
At each point $x$, the model sum of a tree involves the scales of the tree at which the frequency $N(x)$ is seen. The first of them, the one of largest spatial scale, contributes a single term, controlled by the size. The others form the lacunary part. There, $N(x)$ is close to the top frequency relative to the scale, the selector of the bitile is the dyadic interval of the scale which contains the top frequency, or one of its two neighbors, and the multiplier may be frozen at the top frequency, at the cost of a geometric series of single tile terms, as in \cite{BDPPR24}*{Lemma 6.14}. Thus, on the projection, the lacunary part is controlled by the maximal truncations of three fixed lacunary multipliers, one for each position of the selector.
\begin{proposition}\label{p:tree}
Let $\B$ be a UMD space, $\tr$ a nested tree with top $t$, $f\in L^\infty(\R;\B)$ and $\sigma\coloneqq\size(\tr;f)$. Then
\begin{equation}\label{e:treeq}
\left\|\Car_\tr f\right\|_{L^p(\R;\B)}\lesssim p\sigma|I_t|^{\frac1p},\qquad2\leq p<\infty.
\end{equation}
Consequently, for some $c>0$,
\begin{equation}\label{e:treeexp}
\left|\left\{x\in I_t:\left|\Car_\tr f(x)\right|_\B>\tau\sigma\right\}\right|\lesssim \e^{-c\tau}|I_t|,\qquad\tau>0.
\end{equation}
\end{proposition}
The estimate \eqref{e:treeexp} is the counterpart of \cite{DP14}*{Lemma 3.2}.
The proof of Proposition \ref{p:tree} and the construction of the projection use Littlewood--Paley truncations at the top frequency. Let $\varphi\in\mathcal C^\infty_c((-\frac12,\frac12))$ be even and equal to one on $[-\frac14,\frac14]$. For a tree $\tr$ with top $t$ and $j\in\Z$, let the truncation $\mathrm{LP}_j$ be the Fourier multiplier operator with symbol
\[
L_j(\cdot-\xi_t),\qquad L_j(\xi)\coloneqq\varphi\Big(\frac\xi{\rho2^{Jj}}\Big).
\]
As $\rho=2^6$, the symbol $L_j$ equals one on $[-16\cdot2^{Jj},16\cdot2^{Jj}]$ and is supported in $(-32\cdot2^{Jj},32\cdot2^{Jj})$.
\begin{proof}
The function $\Car_\tr f$ is supported in $I_t$. Let $\Pi_\tr f$ be the function of Proposition \ref{p:psp}. For $j\in\mathbf j_\tr$, let
\[
W_j\coloneqq\omega(j)+6\cdot2^{Jj}
\]
be the selector of the bitiles of $\tr(j)$, a dyadic interval of length $2^{Jj}$. For $x\in I_t$, the scales which enter the model sum at $x$ are those of
\[
\mathbf j(x)\coloneqq\left\{j\in\mathbf j_\tr:x\in E_j(\tr),\ N(x)\in W_j\right\}.
\]
Let $x\in I_t$ with $\mathbf j(x)\neq\varnothing$, as $\Car_\tr f(x)=0$ otherwise, and let $k$ be the least element of $\mathbf j(x)$. We split the model sum at $x$ into the term of the first scale and the lacunary part:
\[
\Car_\tr f(x)=T_{m_{\omega(k)}(\cdot,N(x))}f(x)+\sum_{j\in\mathbf j(x)\setminus\{k\}}T_{m_{\omega(j)}(\cdot,N(x))}f(x).
\]
Appealing to the definition \eqref{e:Rtdef} of $\mathcal R_\tr$, as $m_{\omega(j)}(\cdot,N(x))\in M_{\omega_P}$ for the bitile $P\in\tr(j)$ with $x\in I_P$, replacing $f$ by $\Pi_\tr f$ in all terms costs at most $\mathcal R_\tr f(x)$. The kernels of the multipliers of $M_{\omega(j)}$ have $L^1$ norm $\lesssim1$, so that $|T_m\Pi_\tr f|_\B\lesssim\sigma$ for $m\in M_{\omega(j)}$, by the first bound of \eqref{e:pspab}. This bounds the term of the first scale.

As $N(x)\in W_k$ and $\xi_t\in\omega(k)^\circ$,
\[
|N(x)-\xi_t|\leq19\cdot2^{Jk}<2^{Jj},\qquad j>k.
\]
Hence, if $j\in\mathbf j(x)\setminus\{k\}$, then $\xi_t$ lies in $W_j$ or in one of its two neighbors, so that $N(x),\xi_t\in3W_j$, and $j$ belongs to one of the sets
\[
\mathbf j_v\coloneqq\left\{j\in\mathbf j_\tr:\xi_t+2^{Jj}v\in W_j\right\},\qquad v\in\{-1,0,1\}.
\]
By \eqref{e:lip}, as in \cite{BDPPR24}*{Lemma 6.14}, the multiplier of the scale $j$ may be frozen at the top frequency, at the cost of $\lesssim2^{-J(j-k)}\sigma$:
\[
m_{\omega(j)}(\cdot,N(x))-m_{\omega(j)}(\cdot,\xi_t)\in19\cdot2^{-J(j-k)}M_{\omega(j)}.
\]
The frozen lacunary part selects consecutive scales of each set $\mathbf j_v$. Indeed, let $j\in\mathbf j_v$ with $j>k$. As $|N(x)-\xi_t|<2^{Jj}$, the condition $N(x)\in W_j$ means that a point of $2^{Jj}\Z$ lies in $(\xi_t,N(x)]$ if $v=1$, in $(N(x),\xi_t]$ if $v=-1$, and in neither interval if $v=0$. As $2^{Jj'}\Z\subset2^{Jj}\Z$ for $j<j'$, this condition imposes an upper cutoff on $j$ if $v\neq0$, and a lower cutoff if $v=0$. As $\tr$ is nested, the condition $x\in E_j(\tr)$ imposes just an upper cutoff. Thus the scales of $\mathbf j(x)\setminus\{k\}$ in $\mathbf j_v$ are those of $\mathbf j_v\cap(l_v',l_v]$, for some integers $l_v'\leq l_v$. Collecting the errors,
\[
\Big|\Car_\tr f(x)-\sum_{v=-1}^1\left(R_{v,l_v}-R_{v,l_v'}\right)\Pi_\tr f(x)\Big|_\B\lesssim\mathcal R_\tr f(x)+\sigma,\qquad R_{v,l}\coloneqq\sum_{\substack{j\in\mathbf j_v\\ j\leq l}}T_{m_{\omega(j)}(\cdot,\xi_t)}.
\]
The operators $R_{v,l}$ are the partial sums of the three fixed operators
\[
R_v\coloneqq\sum_{j\in\mathbf j_v}T_{m_{\omega(j)}(\cdot,\xi_t)},\qquad v\in\{-1,0,1\}.
\]
As $\xi_t\in3W_j$ and $\omega(j)=W_j-6\cdot2^{Jj}$ for $j\in\mathbf j_v$, their multipliers are defined and supported in the annuli
\[
\left\{\xi:4\cdot2^{Jj}\leq|\xi-\xi_t|\leq8\cdot2^{Jj}\right\},\qquad j\in\mathbf j_v,
\]
which are pairwise disjoint. Hence the symbol of $R_v$ satisfies the assumptions of Lemma \ref{l:cz} with $\xi_0=\xi_t$. We now perform the standard trick of realizing a spatial truncation via frequency cutoff, see for instance Duoandikoetxea and Rubio de Francia \cite{DRdF86}, Lacey and Thiele \cite{LT00}*{Section 6} and \cite{DDP14}*{Lemma 3.2}. The partial sum $R_{v,l}$ keeps the scales $j\leq l$ of $R_v$, that is the spatial scales $2^{-Jj}\geq2^{-Jl}$. On the frequency side, $\mathrm{LP}_l$ keeps the frequencies within $16\cdot2^{Jl}$ of $\xi_t$ and removes those at distance larger than $32\cdot2^{Jl}$. As $4\cdot2^{J(l+1)}>32\cdot2^{Jl}$, it keeps the annuli of the scales $j\leq l$ and removes the others, whence $R_{v,l}=\mathrm{LP}_lR_v$, with no error term. On the spatial side, $\mathrm{LP}_l$ is the convolution with a modulated $L^1$-normalized dilate, at the scale $2^{-Jl}$, of a Schwartz function. Therefore
\begin{equation}\label{e:maxtr}
\sup_{l\in\Z}\left|R_{v,l}\Pi_\tr f\right|_\B=\sup_{l\in\Z}\left|\mathrm{LP}_lR_v\Pi_\tr f\right|_\B\lesssim\M\left(|R_v\Pi_\tr f|_\B\right).
\end{equation}
Altogether, by \eqref{e:maxtr},
\begin{equation}\label{e:treept}
\left|\Car_\tr f\right|_\B\lesssim\mathcal R_\tr f+\ind_{I_t}\Big(\sigma+\sum_{v=-1}^1\M\left(|R_v\Pi_\tr f|_\B\right)\Big).
\end{equation}
Let $p\geq2$. As the maximal theorem holds on $L^p(\R)$ with a constant uniform in $p\geq2$, \eqref{e:czq} and \eqref{e:pspab} give
\[
\left\|\M\left(|R_v\Pi_\tr f|_\B\right)\right\|_{L^p(\R)}\lesssim\left\|R_v\Pi_\tr f\right\|_{L^p(\R;\B)}\lesssim p\|\Pi_\tr f\|_{L^p(\R;\B)}\lesssim p\sigma|I_t|^{\frac1p}.
\]
Together with \eqref{e:treept} and the second bound of \eqref{e:pspab}, this proves \eqref{e:treeq}. By Chebyshev's inequality, the left hand side of \eqref{e:treeexp} is at most $(Cp\tau^{-1})^p|I_t|$ for all $p\geq2$, and \eqref{e:treeexp} follows by choosing $p$ proportional to $\tau$ when $\tau$ is large.
\end{proof}

\subsection{Stopping sets and truncations}\label{ss:stop}
The function $\Pi_\tr f$ of Proposition \ref{p:psp} follows the phase-space projection of non-lacunary trees in \cite{DLMV}*{Section 5.2}, which adapts the construction of Muscalu, Tao and Thiele \cite{MTT02}*{Sections 7 and 8} to UMD spaces. It is a smooth frequency truncation of $f$ at the top frequency, at the last scale reached by the tree at each point, as in \cite{DLMV}*{(5.3)}, corrected near the points where this scale jumps, as in \cite{DLMV}*{(5.9)}. Here the stopping sets are read off the tree, in place of the sets of \cite{DLMV}*{Section A.5}, and the projection serves all trees. For the lacunary trees of that article, \cite{DLMV}*{Section 5.1} takes the tree operator itself, whose bound is built into the energies \cite{DLMV}*{(3.7)}. With the sizes, such a bound is the outcome of Propositions \ref{p:psp} and \ref{p:tree}. This subsection introduces the stopping sets, the frequency truncations and the stopped truncation, and defines $\Pi_\tr f$ as the stopped truncation corrected near the jumps. The corrections are constructed in Subsection \ref{ss:cut}, and Proposition \ref{p:psp} is proved in Subsection \ref{ss:psp}.

For the empty tree we take $\Pi_\tr f=0$. Until the end of Subsection \ref{ss:psp}, $\tr$ is a nonempty tree with top $t$, the function $f$ and $\sigma$ are as in Proposition \ref{p:psp}, and $\ell(I_t)=2^{-Jj_t}$. The statement of Proposition \ref{p:psp} is invariant under modulation: replacing $f$ by $\e^{-i\xi_t\cdot}f$, and translating by $-\xi_t$ the top frequency, the frequency intervals of the bitiles and their multipliers, we assume that $\xi_t=0$. As $\xi_t\in\omega(j)^\circ$,
\begin{equation}\label{e:band}
\omega(j)\subset[-13\cdot2^{Jj},13\cdot2^{Jj}],\qquad j\in\mathbf j_\tr.
\end{equation}
The translated frequency intervals need not be dyadic: only their lengths, the uniqueness of the frequency interval at each scale and \eqref{e:band} are used below.

\subsubsection*{Stopping sets} The dyadic intervals which contain the spatial interval of some bitile of the tree form the collection
\[
\Sm(\tr)\coloneqq\left\{A\in\calD:I_P\subset A\textrm{ for some }P\in\tr\right\}.
\]
For $j\geq j_t$, the stopping set $U_j$ is the union of the intervals of length $2^{-Jj}$ of this collection, that is
\[
U_j\coloneqq\bigcup_{A\in\Sm(\tr,j)}A,\qquad\Sm(\tr,j)\coloneqq\Sm(\tr)\cap\calD_j.
\]
These sets are decreasing in $j$, with
\[
U_{j_t}=I_t,\qquad E_j(\tr)\subset U_j,\qquad U_j=\varnothing\quad\textrm{if }2^{-Jj}<\min_{P\in\tr}\ell(I_P).
\]
The connected components of $U_j$, and the gaps between them, are unions of intervals of $\calD_j$. Thus $\partial U_j$ is finite, each of its points is the left or the right endpoint of exactly one component, and
\begin{equation}\label{e:half}
\ind_{U_j}=\sum_{y\in\partial U_j}H_{j,y},\qquad H_{j,y}\coloneqq\begin{cases}\ind_{[y,\infty)}&\textrm{if }y\textrm{ is a left endpoint,}\\-\ind_{[y,\infty)}&\textrm{if }y\textrm{ is a right endpoint.}\end{cases}
\end{equation}
To each $y\in\partial U_j$ we associate an interval of length $2^{-Jj-2}$, at distance $2^{-Jj-2}$ from $y$, on the side of $y$ opposite to its component, as in \cite{DLMV}*{Lemma A.9}:
\[
I_{j,y}\coloneqq\begin{cases}\left(y-2^{-Jj-1},y-2^{-Jj-2}\right)&\textrm{if }y\textrm{ is a left endpoint,}\\[2pt]\left(y+2^{-Jj-2},y+2^{-Jj-1}\right)&\textrm{if }y\textrm{ is a right endpoint.}\end{cases}
\]
\begin{lemma}\label{l:geo}
The intervals $I_{j,y}$, where $j\geq j_t$ and $y\in\partial U_j$, are pairwise disjoint and contained in $2I_t$, and $I_{j,y}$ does not meet $U_j$.
\end{lemma}
\begin{proof}
Let $y\in\partial U_j$. The gap of $U_j$ which ends at $y$, on the side of $I_{j,y}$, has length at least $2^{-Jj}$. Hence $I_{j,y}$ lies in this gap, at distance at least $2^{-Jj-2}$ from $U_j$, and within $2^{-Jj-1}\leq\ell(I_t)/2$ of $I_t$. Thus intervals of the scale $j$ in different gaps are disjoint, and so are the two intervals in one gap, which lie within $2^{-Jj-1}$ of its two endpoints. Finally let $j'>j$ and $y'\in\partial U_{j'}$. As $U_{j'}\subset U_j$, the interval $I_{j',y'}$ lies within $2^{-Jj'-1}<2^{-Jj-2}$ of $U_j$, and does not meet $I_{j,y}$.
\end{proof}

\subsubsection*{Frequency truncations}We have reduced to $\xi_t=0$ by modulation invariance. Hence the truncation $\mathrm{LP}_j$ of Subsection \ref{ss:tree} has symbol $L_j$, which equals one on $[-16\cdot2^{Jj},16\cdot2^{Jj}]$. This interval contains the frequency intervals $\omega(k)$, $k\in\mathbf j_\tr$, $k\leq j$, by \eqref{e:band}. For $j>j_t$, let $\Delta_j\coloneqq\mathrm{LP}_j-\mathrm{LP}_{j-1}$.
\begin{lemma}\label{l:trunc}
Let $j\geq j_t$.
\begin{enumerate}[label=(\alph*)]
\item\label{i:tra} If $j\in\mathbf j_\tr$ and $m\in M_{\omega(j)}$, then $T_m\mathrm{LP}_j=T_m$.
\item\label{i:trb} If $j>j_t$, the symbol of $\Delta_j$ is even and vanishes on $[-16\cdot2^{J(j-1)},16\cdot2^{J(j-1)}]$.
\item\label{i:trc} If $A\in\Sm(\tr,j)$, then
\[
|\mathrm{LP}_jf(z)|_\B\lesssim\sigma\langle2^{Jj}(z-c(A))\rangle^{N_0},\qquad z\in\R,
\]
and the same bound holds for $\mathrm{LP}_{j-1}f$ if $j>j_t$.
\end{enumerate}
\end{lemma}
\begin{proof}
Claims \ref{i:tra} and \ref{i:trb} follow from the properties of $L_j$ and $L_{j-1}$ stated before the lemma. For \ref{i:trc}, by the definition of $\Sm(\tr)$ there is $P\in\tr$ with $I_P\subset A$. Let $x_0\in I_P$ and, for $k\in\{j,j-1\}$, let $V_k$ be the dyadic interval of length $\rho^{-1}2^{-Jk}$ which contains $x_0$. As $\rho^{-1}2^{-Jj}<2^{-Jj}\leq\rho^{-1}2^{-J(j-1)}$,
\[
V_j\subset A\subset V_{j-1},\qquad\ell(V_k)\geq\rho^{-1}2^{-Jj}\geq\rho^{-1}\ell(I_P),
\]
so that $(V_k,0)\in\calU(P,0)$. The frequency interval of this unit tile is $[-\frac{\rho2^{Jk}}2,\frac{\rho2^{Jk}}2)$, and $L_k$ is a fixed multiple of one of its multipliers. By \eqref{e:poly} and the previous display,
\[
|\mathrm{LP}_kf(z)|_\B\lesssim\sigma\Big\langle\frac{z-c(V_k)}{\ell(V_k)}\Big\rangle^{N_0}\lesssim\sigma\langle2^{Jj}(z-c(A))\rangle^{N_0},\qquad z\in\R.\qedhere
\]
\end{proof}
For $x\in I_t$, let $j_x$ be the largest $j\geq j_t$ with $x\in U_j$, the last scale reached by the tree at $x$, which exists as $U_{j_t}=I_t$ and $U_j=\varnothing$ for all large $j$. For $x\notin I_t$, let $j_x\coloneqq j_t$. The \emph{stopped truncation} of $f$ is defined as
\[
\widetilde\Pi_\tr f(x)\coloneqq\ind_{I_t}(x)\mathrm{LP}_{j_x}f(x),\qquad x\in\R.
\]
 As the sets $U_j$ are decreasing, a point $x\in I_t$ belongs to $U_j$ exactly for $j_t\leq j\leq j_x$. Writing $\mathrm{LP}_{j_x}$ as $\mathrm{LP}_{j_t}$ plus the increments $\Delta_j$, $j_t<j\leq j_x$, and as $U_j\subset I_t$ for $j\geq j_t$, we obtain
\begin{equation}\label{e:tele}
\widetilde\Pi_\tr f=\ind_{I_t}\mathrm{LP}_{j_t}f+\sum_{j>j_t}\ind_{U_j}\Delta_jf.
\end{equation}
The definition gives the size bound. The identity \eqref{e:tele} shows that $\widetilde\Pi_\tr f$ cuts the piece $\Delta_jf$ of $f$, at the frequency scale $2^{Jj}$, to the stopping set $U_j$, a union of intervals of length $2^{-Jj}$. By \eqref{e:half}, this is the sum of the sharp cuts $H_{j,y}\Delta_jf$ at the endpoints $y\in\partial U_j$. The function $\Pi_\tr f$ of Proposition \ref{p:psp} corrects each cut by a function $B_{j,y}$ supported on the interval $I_{j,y}$, constructed in Subsection \ref{ss:cut}, namely
\begin{equation}\label{e:psp}
\Pi_\tr f\coloneqq\widetilde\Pi_\tr f-\sum_{j>j_t}\sum_{y\in\partial U_j}B_{j,y}.
\end{equation}
The sums are finite, as $U_j$ is empty for all large $j$.

\subsection{A sharp cut seen from larger spatial scales}\label{ss:cut}
Let $j>j_t$ and $y\in\partial U_j$. The multipliers of the scales $k\in\mathbf j_\tr$ with $k<j$, that is of the larger spatial scales $2^{-Jk}>2^{-Jj}$, do not see the piece $\Delta_jf$. Their frequencies are at most $13\cdot2^{Jk}\leq13\cdot2^{J(j-1)}$ in absolute value, by \eqref{e:band}, and those of $\Delta_jf$ at least $16\cdot2^{J(j-1)}$, by Lemma \ref{l:trunc}\ref{i:trb}. However, the sharp cut $H_{j,y}\Delta_jf$ spreads the frequencies. The next lemma shows that these multipliers see the cut as a function of mass $\lesssim2^{-Jj}\sigma$, concentrated at $y$ at the spatial scale $2^{-Jj}$. Once its integral is removed by the correction $B_{j,y}$ of \eqref{e:psp}, supported on the interval $I_{j,y}$, they see the rest with the gain $2^{-2J(j-k)}$: one factor $2^{-J(j-k)}$ comes from the mass, the other from the cancellation. In the proof of Proposition \ref{p:psp}, one factor pays for the passage from the spatial scale $2^{-Jk}$ to the interval $I_{j,y}$, of length $2^{-Jj-2}$, and the other for the sum over the scales $k<j$.

Let $Q_j$ be the Fourier multiplier operator with symbol $\varphi(2^{-J(j-1)-1}\cdot)$, a smoothing at the spatial scale $2^{-J(j-1)}$. The integral of the cut need not converge, as $f$ is only bounded. We therefore smooth only the half-line factor: these multipliers do not see $(Q_jH_{j,y})\Delta_jf$ either, and the remainder $(H_{j,y}-Q_jH_{j,y})\Delta_jf$ is integrable. The \emph{correction} of the cut at $y$, which carries the integral of the remainder, is
\[
B_{j,y}\coloneqq\frac{\ind_{I_{j,y}}}{|I_{j,y}|}\int_\R\left(H_{j,y}-Q_jH_{j,y}\right)\Delta_jf.
\]
These are the corrections of \cite{DLMV}*{(5.9)}, with the normalized indicator of $I_{j,y}$ as the bump, and Lemma \ref{l:corr} is a pointwise form of \cite{DLMV}*{Lemma 5.4} and of the estimates of \cite{DLMV}*{Section 5.2.2}.
\begin{lemma}\label{l:corr}
Let $j>j_t$ and $y\in\partial U_j$. Then $|B_{j,y}|_\B\lesssim\sigma$. Moreover, if $k\in\mathbf j_\tr$, $k<j$ and $m\in M_{\omega(k)}$, then
\begin{equation}\label{e:corr}
\left|T_m\left(H_{j,y}\Delta_jf-B_{j,y}\right)(x)\right|_\B\lesssim2^{-2J(j-k)}\sigma\langle2^{Jk}(x-y)\rangle^{-10},\qquad x\in\R.
\end{equation}
\end{lemma}
\begin{proof}
The half-line $H_{j,y}$ is split into its smoothing $Q_jH_{j,y}$ and the remainder $H_{j,y}-Q_jH_{j,y}$. Let
\[
b\coloneqq(H_{j,y}-Q_jH_{j,y})\Delta_jf,
\]
so that $B_{j,y}$ is supported on $I_{j,y}$ and has the same integral as $b$.

\subsubsection*{The remainder is concentrated at the cut} The kernel of $Q_j$ is $2^{J(j-1)}\kappa(2^{J(j-1)}\cdot)$ for a Schwartz function $\kappa$ of integral one. Thus $(H_{j,y}-Q_jH_{j,y})(z)$ is, up to the sign, the integral of this kernel over a half-line at distance $|z-y|$ from the origin and, as the spatial scales $2^{-J(j-1)}$ and $2^{-Jj}$ are comparable,
\[
\left|(H_{j,y}-Q_jH_{j,y})(z)\right|\lesssim_s\langle2^{Jj}(z-y)\rangle^{-s},\qquad z\in\R,\quad s>0.
\]
As $y$ is an endpoint of an interval $A\in\Sm(\tr,j)$, Lemma \ref{l:trunc}\ref{i:trc} yields
\[
|\Delta_jf(z)|_\B\lesssim\sigma\langle2^{Jj}(z-y)\rangle^{N_0},\qquad z\in\R.
\]
Choosing $s=N_0+100$, it follows that
\[
|b(z)|_\B\lesssim\sigma\langle2^{Jj}(z-y)\rangle^{-100},\qquad z\in\R,
\]
and $|B_{j,y}|_\B\lesssim\sigma$, as $|I_{j,y}|=2^{-Jj-2}$.

\subsubsection*{The smoothed cut is not seen} Let $k$ and $m$ be as in the statement, and let $k_m$ be the kernel of $T_m$. Fix $x\in\R$ and let $\Gamma_x\coloneqq k_m(x-\cdot)Q_jH_{j,y}$. This is an integrable function, and its Fourier transform is supported in the sum of the Fourier supports of its two factors, the second in the sense of distributions, that is in
\[
-\omega(k)+[-2^{J(j-1)},2^{J(j-1)}]\subset[-14\cdot2^{J(j-1)},14\cdot2^{J(j-1)}],
\]
by \eqref{e:band}, as $k\leq j-1$. Hence $\Delta_j\Gamma_x=0$, by Lemma \ref{l:trunc}\ref{i:trb}. As the symbol of $\Delta_j$ is even, smooth and compactly supported, the kernel of $\Delta_j$ is even and integrable. As $f$ is bounded,
\[
T_m\left[(Q_jH_{j,y})\Delta_jf\right](x)=\int_\R\Gamma_x\Delta_jf=\int_\R(\Delta_j\Gamma_x)f=0.
\]

\subsubsection*{Cancellation} As $H_{j,y}\Delta_jf-(Q_jH_{j,y})\Delta_jf=b$, and as $B_{j,y}$ and $b$ have the same integral,
\[
T_m(H_{j,y}\Delta_jf-B_{j,y})(x)=\int_\R b(z)\frac1{|I_{j,y}|}\int_{I_{j,y}}\left[k_m(x-z)-k_m(x-w)\right]\d w\d z.
\]
As $\omega(k)\subset[-13\cdot2^{Jk},13\cdot2^{Jk}]$, the symbol $i\xi m(\xi)$ of the derivative of $k_m$ yields
\[
|k_m'(u)|\lesssim2^{2Jk}\langle2^{Jk}u\rangle^{-12},\qquad u\in\R,
\]
and, for $w\in I_{j,y}$ and $u$ between $w$ and $z$, as $k<j$,
\[
\langle2^{Jk}(x-u)\rangle^{-12}\lesssim\langle2^{Jk}(x-y)\rangle^{-12}\langle2^{Jj}(z-y)\rangle^{12}.
\]
By the mean value theorem, as $|z-w|\leq|z-y|+2^{-Jj}$, and by the bound for $b$,
\[
\begin{split}
\left|T_m(H_{j,y}\Delta_jf-B_{j,y})(x)\right|_\B&\lesssim2^{2Jk}\sigma\langle2^{Jk}(x-y)\rangle^{-12}\int_\R\left(|z-y|+2^{-Jj}\right)\langle2^{Jj}(z-y)\rangle^{-88}\d z\\
&\lesssim2^{-2J(j-k)}\sigma\langle2^{Jk}(x-y)\rangle^{-10}.
\qedhere
\end{split}
\]
\end{proof}

\subsection{Proof of Proposition \ref{p:psp}}\label{ss:psp}
For $k\geq j_t$, the projection stopped at the scale $k$ keeps the cuts and the corrections of the scales $j\leq k$ only:
\[
\widetilde\Pi_kf\coloneqq\ind_{I_t}\mathrm{LP}_{j_t}f+\sum_{j_t<j\leq k}\ind_{U_j}\Delta_jf,\qquad\Pi_kf\coloneqq\widetilde\Pi_kf-\sum_{j_t<j\leq k}\sum_{y\in\partial U_j}B_{j,y}.
\]
As in \eqref{e:tele}, $\widetilde\Pi_kf(x)=\mathrm{LP}_{\min\{j_x,k\}}f(x)$ for $x\in I_t$, and $\Pi_kf=\Pi_\tr f$ for all large $k$.
\begin{proof}[Proof of Proposition \ref{p:psp}]
Let $k\geq j_t$.
\subsubsection*{Size and support} Each $x\in I_t$ lies in an interval $A\in\Sm(\tr,j')$, where $j'\coloneqq\min\{j_x,k\}$. Hence $|\widetilde\Pi_kf|_\B\lesssim\sigma$, by Lemma \ref{l:trunc}\ref{i:trc}. By Lemma \ref{l:geo}, the corrections $B_{j,y}$ vanish off the intervals $I_{j,y}$, which are pairwise disjoint and contained in $2I_t$, and, by Lemma \ref{l:corr}, $|B_{j,y}|_\B\lesssim\sigma$. Therefore
\begin{equation}\label{e:gk}
\left\|\Pi_kf\right\|_{L^\infty(\R;\B)}\lesssim\sigma,\qquad\supp\Pi_kf\subset2I_t,
\end{equation}
and the same holds for $\Pi_\tr f$.

\subsubsection*{Comparison on a bitile} Let $k\in\mathbf j_\tr$, $P\in\tr(k)$, $x\in I_P$ and $m\in M_{\omega(k)}$. By \eqref{e:tele}, \eqref{e:psp} and \eqref{e:half},
\[
\Pi_\tr f-\Pi_kf=\sum_{j>k}\sum_{y\in\partial U_j}\left(H_{j,y}\Delta_jf-B_{j,y}\right).
\]
As $T_mf=T_m\mathrm{LP}_kf$, by Lemma \ref{l:trunc}\ref{i:tra}, it follows that
\begin{equation}\label{e:split}
T_m(f-\Pi_\tr f)(x)=T_m\left(\mathrm{LP}_kf-\Pi_kf\right)(x)-\sum_{j>k}\sum_{y\in\partial U_j}T_m\left(H_{j,y}\Delta_jf-B_{j,y}\right)(x).
\end{equation}
The function $\mathrm{LP}_kf-\Pi_kf$ vanishes on $U_k$, as $\min\{j_z,k\}=k$ for $z\in U_k$, and as the corrections of the scales $j\leq k$ are supported off $U_j\supset U_k$, by Lemma \ref{l:geo}. Moreover, by Lemma \ref{l:trunc}\ref{i:trc} with $A=I_P$ and by \eqref{e:gk},
\[
\left|\mathrm{LP}_kf(z)-\Pi_kf(z)\right|_\B\lesssim\sigma\langle2^{Jk}(z-x)\rangle^{N_0},\qquad z\in\R.
\]
As $x\in U_k$, and the kernel of $T_m$ is $\lesssim2^{Jk}\langle2^{Jk}\cdot\rangle^{-N_0-12}$ in absolute value,
\[
\begin{split}
\left|T_m\left(\mathrm{LP}_kf-\Pi_kf\right)(x)\right|_\B&\lesssim\sigma\int_{\R\setminus U_k}2^{Jk}\langle2^{Jk}(x-z)\rangle^{-12}\d z\\
&\lesssim\sigma\langle2^{Jk}\dist(x,\partial U_k)\rangle^{-10}\leq\sigma\sum_{y\in\partial U_k}\langle2^{Jk}(x-y)\rangle^{-10}.
\end{split}
\]
Together with \eqref{e:split} and \eqref{e:corr}, this yields
\begin{equation}\label{e:onP}
\left|T_m(f-\Pi_\tr f)(x)\right|_\B\lesssim\sigma\sum_{j\geq k}\sum_{y\in\partial U_j}2^{-2J(j-k)}\langle2^{Jk}(x-y)\rangle^{-10}.
\end{equation}

\subsubsection*{Summation} By the definition \eqref{e:Rtdef}, and as for each $k$ at most one $P\in\tr(k)$ satisfies $x\in I_P$, \eqref{e:onP} yields
\[
\mathcal R_\tr f(x)\lesssim\sigma\sum_{k\in\mathbf j_\tr}\sum_{j\geq k}\sum_{y\in\partial U_j}2^{-2J(j-k)}\langle2^{Jk}(x-y)\rangle^{-10},\qquad x\in\R.
\]
Let $h\geq0$ be a measurable function, $k\in\mathbf j_\tr$, $j\geq k$ and $y\in\partial U_j$. As the interval $I_{j,y}$ has length $2^{-Jj-2}$ and lies within $2^{-Jj-1}\leq2^{-Jk-1}$ of $y$,
\[
\int_\R2^{-2J(j-k)}\langle2^{Jk}(x-y)\rangle^{-10}h(x)\d x\lesssim2^{-J(2j-k)}\inf_{I_{j,y}}\M h\lesssim2^{-J(j-k)}\int_{I_{j,y}}\M h.
\]
Summing over $k\leq j$ first, and then using Lemma \ref{l:geo},
\[
\int_\R h\mathcal R_\tr f\lesssim\sigma\sum_{j\geq j_t}\sum_{y\in\partial U_j}\int_{I_{j,y}}\M h\lesssim\sigma\int_{2I_t}\M h\lesssim p\sigma|I_t|^{\frac1p}\|h\|_{L^{p'}(\R)},
\]
the last bound for $p>1$ by H\"older's inequality and the maximal theorem. For $p=1$, take $h=1$. The second bound of \eqref{e:pspab} follows by duality.
\end{proof}

\subsection{Summation of levels}\label{ss:sum}
In the proof of Proposition \ref{p:model}, the model sum of each level is bounded by the height of the level outside an exceptional set, whose measure decays exponentially in the ratio of the bound to the height. The next lemma removes a single exceptional set for all heights. Outside of it, the sum of the levels is bounded pointwise by the maximal function of $\ind_F$, up to a logarithm which comes from the first surviving level. The packing exponent $q$ determines the thresholds, and no density decomposition or counting of forests enters.
\begin{lemma}\label{l:sum}
Let $F\subset\R$ be a set of finite measure, $2\leq q<\infty$ and $c_1>0$. For $n\geq0$, let $h_n:\R\to\B$ be a measurable function which vanishes outside
\[
G_n\coloneqq\left\{\M\ind_F\geq c_1 2^{-n}\right\}.
\]
Assume that only finitely many of these functions are nonzero and that, for every $n\geq0$ and $\tau>0$, there is a set $E_n(\tau)$ with
\begin{equation}\label{e:levhyp}
|E_n(\tau)|\lesssim\e^{-c\tau}2^{qn}|F|,\qquad|h_n|_\B\lesssim(1+\tau)2^{-n}\quad\textrm{on }\R\setminus E_n(\tau),
\end{equation}
for some $c>0$. Then, for every $u\geq0$, there is a set $E(u)$ with $|E(u)|\lesssim\e^{-u}|F|$ and
\begin{equation}\label{e:sumlev}
\Big|\sum_{n\geq0}h_n(x)\Big|_\B\lesssim\M\ind_F(x)\Big(\log\frac\e{\M\ind_F(x)}+u\Big),\qquad x\in\R\setminus E(u),
\end{equation}
where the right hand side is zero if $\M\ind_F(x)=0$. The implicit constants depend only on $q$, $c$, $c_1$ and those in \eqref{e:levhyp}.
\end{lemma}
\begin{proof}
Let
\[
E(u)\coloneqq\bigcup_{n\geq0}E_n\left(B(1+n+u)\right),
\]
with $B\gg1$. By \eqref{e:levhyp},
\[
|E(u)|\lesssim|F|\sum_{n\geq0}2^{qn}\e^{-cB(1+n+u)}\lesssim\e^{-u}|F|.
\]
Let $x\notin E(u)$, and recall that $\M\ind_F(x)\leq1$. If $\M\ind_F(x)=0$, all the functions $h_n$ vanish at $x$. Otherwise, let $n_0$ be the least $n$ with $c_1 2^{-n}\leq\M\ind_F(x)$. The functions $h_n$ with $n<n_0$ vanish at $x$, and $2^{n_0}\lesssim\M\ind_F(x)^{-1}$. By \eqref{e:levhyp},
\[
\Big|\sum_{n\geq0}h_n(x)\Big|_\B\lesssim\sum_{n\geq n_0}(1+n+u)2^{-n}\lesssim(1+n_0+u)2^{-n_0}\lesssim\M\ind_F(x)\Big(\log\frac\e{\M\ind_F(x)}+u\Big).\qedhere
\]
\end{proof}

\subsection{Proof of Proposition \ref{p:model}}\label{ss:pfmodel}
\subsubsection*{Levels and exceptional sets} Let $\P$ be a complete collection of bitiles, and consider the decomposition of Proposition \ref{p:levels}. By its last claim,
\[
\Car_\P f=\sum_{n\geq0}\Car_{\P_n}f,
\]
and only finitely many terms are nonzero, as $\P$ is finite. We verify the assumptions of Lemma \ref{l:sum} for the functions $h_n\coloneqq\Car_{\P_n}f$. For $n\geq0$ and $t\in\bT_n$, the tree $\tr_t$ of Subsection \ref{ss:chains} is nested by Lemma \ref{l:nested}, and $\size(\tr_t;f)<2^{1-n}\lambda_0$ by \eqref{e:leveln} and \eqref{e:sizeT}. For $\tau>0$ let
\[
E_n(\tau)\coloneqq\bigcup_{t\in\bT_n}\left\{x\in I_t:\left|\Car_{\tr_t}f(x)\right|_\B>\tau2^{-n}\right\},\qquad|E_n(\tau)|\lesssim\e^{-c\tau}2^{qn}|F|,
\]
by \eqref{e:treeexp}, as $\lambda_0$ is absolute, and by \eqref{e:topsn}. By Lemma \ref{l:onetree}, $|\Car_{\P_n}f|_\B\lesssim(1+\tau)2^{-n}$ outside $E_n(\tau)$, and $\Car_{\P_n}f$ vanishes outside the union of the intervals $I_t$, $t\in\bT_n$, which is contained in $\{\M\ind_F\geq c_1 2^{-n}\}$, where $c_1>0$ is the implicit constant in the second part of \eqref{e:topsn}. Let $E(u)$, $u\geq0$, be the sets of Lemma \ref{l:sum}.

\subsubsection*{Small heights} Let $0<\lambda\leq1$. As $\M\ind_F\leq1$, and $a\mapsto a\log(\e/a)$ is increasing on $(0,1]$, \eqref{e:sumlev} with $u=0$ shows that the set where $|\Car_\P f|_\B>\lambda$ is contained in
\[
E(0)\cup\Big\{\M\ind_F>\frac{c_2\lambda}{\log(\e+\lambda^{-1})}\Big\}
\]
for $c_2\ll1$. The weak $(1,1)$ bound for $\M$ yields the first bound of \eqref{e:dist}.

\subsubsection*{Large heights} Let $\lambda>1$. As $\M\ind_F\log(\e/\M\ind_F)\leq1$, \eqref{e:sumlev} with $u=c_2\lambda$ shows that $|\Car_\P f|_\B\lesssim1+c_2\lambda$ outside $E(c_2\lambda)$. For $c_2\ll1$ and $\lambda\gg1$, the latter bound is at most $\lambda$, which yields the second bound of \eqref{e:dist}. For the remaining bounded range of $\lambda$, the bound at $\lambda=1$ suffices.

\subsubsection*{Strong type} Integration of \eqref{e:dist} against $v\lambda^{v-1}\d\lambda$, which converges at zero as $v>1$, yields
\[
\left\|\Car_\P f\right\|_{L^v(\R;\B)}\lesssim_v|F|^{\frac1v},\qquad|f|_\B\leq\ind_F,\quad1<v<\infty.
\]
By linearity, the triangle inequality and decomposition into the dyadic level sets of $|f|_\B$, this gives $\Car_\P:L^{v,1}(\R;\B)\to L^v(\R;\B)$. Interpolate these bounds at $1<v_0<p<v_1<\infty$ by real interpolation with secondary index $p$. The usual Lorentz interpolation identities hold also for Bochner functions, by decomposing a function according to its scalar norm. This yields the strong $L^p$ bound of Proposition \ref{p:model}.

\section{Complements}\label{s:compl}
This section proves Theorem \ref{t:sr} and the statements on subquotients of Subsection \ref{ss:compl}. Apart from the dependence of the constant of Theorem \ref{t:A} on $p$ and $\beta_p(\B)$ only, which is proved in Subsection \ref{ss:subq}, they are not used in the proofs of Theorems \ref{t:A}, \ref{t:HM} and \ref{t:B}.
\subsection{Superreflexive spaces}\label{ss:sr}
This subsection proves Theorem \ref{t:sr}. A Banach space $\B$ has \emph{martingale cotype} $p\in[2,\infty)$ if
\[
\sum_{k\geq1}\|M_k-M_{k-1}\|_{L^p(\Omega;\B)}^p\lesssim\sup_{k\geq0}\|M_k\|_{L^p(\Omega;\B)}^p
\]
for all $\B$-valued martingales $(M_k)_{k\geq0}$ on probability spaces $\Omega$. By a theorem of Pisier \cite{Pis75}, $\B$ is superreflexive if and only if it has martingale cotype $p$ for some $p<\infty$, and a norm satisfying $(\mathsf C_{q_0})$, which is uniformly convex of power type $q_0$, has martingale cotype $q_0$.

Let $\varphi_0\in\mathcal C^\infty_c(\R)$ be supported in $\{\frac12<|\xi|<2\}$, with \[\sum_{j\in\Z}\varphi_0(2^{-j}\xi)=1, \qquad   \xi\neq0,\] and let $P_j$ be the Fourier multiplier operator with symbol $\varphi_0(2^{-j}\cdot)$. The next lemma is a Littlewood--Paley form of martingale cotype.
\begin{lemma}\label{l:LP}
Let $2\leq p<\infty$. A Banach space $\B$ has martingale cotype $p$ if and only if
\begin{equation}\label{e:LP}
\sum_{j\in\Z}\|P_jf\|_{L^p(\R;\B)}^p\lesssim\|f\|_{L^p(\R;\B)}^p,\qquad f\in L^p(\R;\B).
\end{equation}
\end{lemma}
\begin{proof}
For $t>0$, let $H_t$ be the Fourier multiplier operator with symbol $-t|\xi|^2\e^{-t|\xi|^2}$, that is $H_t=t\partial_t\e^{t\Delta}$. By a theorem of Hyt\"onen and Merikoski \cite{HM19}*{Theorem 14}, with $k=0$, a case established earlier for the Poisson semigroup by Xu \cite{Xu98} and by Mart\'{\i}nez, Torrea and Xu \cite{MTX06}, the space $\B$ has martingale cotype $p$ if and only if
\[
\int_0^\infty\|H_tf\|_{L^p(\R;\B)}^p\frac{\d t}t\lesssim\|f\|_{L^p(\R;\B)}^p,\qquad f\in L^p(\R;\B).
\]
The left hand sides of the two inequalities are comparable in every Banach space. Indeed, let $4^{-j}\leq t\leq4^{1-j}$. As $t|\xi|^2\in(\frac14,16)$ on the support of $\varphi_0(2^{-j}\cdot)$, the operator $P_j$ is $H_t$ followed by a multiplier whose kernel has $L^1$ norm $\lesssim1$. Averaging over these $t$ and summing over $j$,
\[
\sum_{j\in\Z}\|P_jf\|_{L^p(\R;\B)}^p\lesssim\int_0^\infty\|H_tf\|_{L^p(\R;\B)}^p\frac{\d t}t.
\]
Conversely, let $\widetilde\varphi_0\in\mathcal C^\infty_c(\{\frac14<|\xi|<4\})$ be equal to one on the support of $\varphi_0$, and let $\widetilde P_j$ be the multiplier with symbol $\widetilde\varphi_0(2^{-j}\cdot)$. Then \[H_tf=\sum_{j\in\Z}H_t\widetilde P_jP_jf,\] and the kernel of $H_t\widetilde P_j$ has $L^1$ norm $\lesssim a(t4^j)$, where $a(s)\coloneqq\min\{s,s^{-1}\}$. H\"older's inequality then yields
\[
\int_0^\infty\|H_tf\|_{L^p(\R;\B)}^p\frac{\d t}t\lesssim\sum_{j\in\Z}\int_0^\infty a(t4^j)\|P_jf\|_{L^p(\R;\B)}^p\frac{\d t}t\lesssim\sum_{j\in\Z}\|P_jf\|_{L^p(\R;\B)}^p.\qedhere
\]
\end{proof}
\begin{proof}[Proof of Theorem \ref{t:sr}]
Both implications rest on Lemma \ref{l:LP}; compare \cite{SSconv}*{Propositions 4.2--4.4}.

\subsubsection*{Superreflexive spaces} Let $\B$ be superreflexive. By Lemma \ref{l:cl}, $\B$ has an equivalent norm satisfying $(\mathsf C_{q_0})$ for some $2\leq q_0<\infty$, and this norm has martingale cotype $q_0$. As observed in Subsections \ref{ss:fat} and \ref{ss:trunc}, the UMD property and the cotype of $\B$ enter the proof of Theorem \ref{t:B} only through Lemma \ref{l:fat}, whose proof uses them only to obtain \eqref{e:fat2}. Hence it suffices to prove \eqref{e:fat2}, where $\calU'$, $\zeta_u$ and $m_u$ are as in the proof of Lemma \ref{l:fat}.

Let $u\in\calU'$ with $\ell(I_u)=2^{-k}$. As $\supp m_u\subset\{3\cdot2^k\leq|\xi|\leq2\Lambda2^k\}$,
\[
T_{m_u}g=\sum_{j\in\mathbf j_k}T_{m_u}P_jg,\qquad\mathbf j_k\coloneqq\left\{j\in\Z:k<j<k+2+\log_2\Lambda\right\}.
\]
By the kernel bound of Subsection \ref{ss:tiles}, $|T_{m_u}P_jg|_\B\lesssim\Phi_k*|P_jg|_\B$, where $\Phi_k\coloneqq2^k\av{2^k\cdot}^{-N_1}$ has integral $\lesssim1$. As at most $\Lambda$ tiles of $\calU'$ have the same interval, the sum of the functions $\zeta_u^{q_0}$ over the tiles $u\in\calU'$ with $\ell(I_u)=2^{-k}$ is $\lesssim\Lambda$. Hence, by H\"older's inequality, as $\#\mathbf j_k\lesssim\log\Lambda$,
\[
\sum_{\substack{u\in\calU'\\ \ell(I_u)=2^{-k}}}\left\|\zeta_uT_{m_u}g\right\|^{q_0}_{L^{q_0}(\R;\B)}\lesssim\Lambda\Big\|\sum_{j\in\mathbf j_k}\Phi_k*|P_jg|_\B\Big\|^{q_0}_{L^{q_0}(\R)}\lesssim\Lambda(\log\Lambda)^{q_0-1}\sum_{j\in\mathbf j_k}\|P_jg\|^{q_0}_{L^{q_0}(\R;\B)}.
\]
Each $j$ belongs to $\lesssim\log\Lambda$ of the sets $\mathbf j_k$. Summing over $k$, Lemma \ref{l:LP} yields
\[
\sum_{u\in\calU'}\left\|\zeta_uT_{m_u}g\right\|^{q_0}_{L^{q_0}(\R;\B)}\lesssim\Lambda(\log\Lambda)^{q_0}\sum_{j\in\Z}\|P_jg\|^{q_0}_{L^{q_0}(\R;\B)}\lesssim\Lambda^C\|g\|^{q_0}_{L^{q_0}(\R;\B)},
\]
which is \eqref{e:fat2}.

\subsubsection*{The converse} Let $\B$ have $(\mathsf{SP}_q)$ for some $2\leq q<\infty$, and let $p>q$. Let $\chi\in\mathcal C^\infty_c((-\frac12,\frac12))$ with $\sum_{\theta\in\frac12\Z}\chi(\cdot-\theta)=1$, and $\Theta\coloneqq\{\theta\in\frac12\Z:16\leq|\theta|\leq64\}$. For $k\in\Z$ and $\theta\in\Theta$, let $T_{k,\theta}$ be the Fourier multiplier operator with symbol $\varphi_0(2^{-k-5}\cdot)\chi(2^{-k}\cdot-\theta)$, so that
\[
P_{k+5}=\sum_{\theta\in\Theta}T_{k,\theta}.
\]
By Lemma \ref{l:LP} and Pisier's theorem \cite{Pis75}, it suffices to show that
\[
\sum_{k\in\Z}\|T_{k,\theta}f\|_{L^p(\R;\B)}^p\lesssim\|f\|_{L^p(\R;\B)}^p,\qquad\theta\in\Theta.
\]
Fix $\theta\in\Theta$. Up to a constant factor, the symbol of $T_{k,\theta}$ belongs to $M_{\omega_u}$ for each unit tile $u=(I,\theta2^k)$ with $\ell(I)=2^{-k}$. Let $\calU$ be a finite collection of such tiles, with $k$ in a fixed residue class modulo $2$, and with intervals $I=[n2^{-k},(n+1)2^{-k})$, $n$ in a fixed residue class modulo $2$. Then $\calU$ is strongly disjoint. Indeed, distinct intervals of the same length are not adjacent, and if $\ell(I_{u'})<\ell(I_u)$, then $\ell(I_u)\geq4\ell(I_{u'})$, whence
\[
|\xi_u-\xi_{u'}|\geq\tfrac34|\theta|\ell(I_{u'})^{-1}>10\ell(I_{u'})^{-1}.
\]
Let $F\subset\R$ have finite measure, $|f|_\B\leq\ind_F$ and $\lambda>0$. As the functions of $X_I$ are bounded below on $I$, the tile $(I,\theta2^k)$ is $c\lambda$-heavy if $|T_{k,\theta}f|_\B>\lambda$ somewhere on $I$. Applying $(\mathsf{SP}_q)$ to the finite collections of $c\lambda$-heavy tiles in each of the four residue classes above, and taking the supremum over these collections,
\[
\sum_{k\in\Z}\left|\left\{|T_{k,\theta}f|_\B>\lambda\right\}\right|\lesssim\lambda^{-q}|F|.
\]
As $|T_{k,\theta}f|_\B\lesssim1$ and $p>q$, integration in $\lambda$ yields
\[
\sum_{k\in\Z}\|T_{k,\theta}f\|_{L^p(\R;\B)}^p\lesssim|F|,\qquad|f|_\B\leq\ind_F.
\]
As in   Subsection \ref{ss:pfmodel}, the decomposition of $f$ into the dyadic level sets of $|f|_\B$, and real interpolation between two exponents larger than $q$, yield the claim.
\end{proof}
\begin{remark*}
If the norm of $\B$ satisfies $(\mathsf C_{q_0})$, the proof of Theorem \ref{t:sr} yields $(\mathsf{SP}_q)$ for some $q$ depending on $q_0$ only. Conversely, $(\mathsf{SP}_q)$ yields \eqref{e:LP}, hence martingale cotype $p$, for every $p>q$. In the Walsh model there is no loss of exponent: Clarkson's inequality of exponent $q_0$ yields the disjoint tile inequality of exponent $q_0$, which yields martingale cotype $q_0$ for the dyadic filtration, see \cite{DPnote}*{Theorem B}. We do not know whether $(\mathsf{SP}_q)$ holds for every $q>q_0$ when the norm of $\B$ satisfies $(\mathsf C_{q_0})$.
\end{remark*}
\subsection{Subquotients}\label{ss:subq}
The maximal inequalities of Theorems \ref{t:A} and \ref{t:HM} pass from $\B$ to its closed subspaces and to its quotients, with the same constants. Indeed, the multipliers are scalar, hence commute with bounded operators, and a simple function with values in a quotient of $\B$ lifts to an $\B$-valued simple function with $1+\varepsilon$ times its norm at each point.
The permanence under closed subspaces also shows that the constant of Theorem \ref{t:A} depends on $\B$ only through $p$ and the UMD constant $\beta_p(\B)$ of Section \ref{s:intro}, see \cite{HNVW16}*{Chapter 4}. Indeed, otherwise there are UMD spaces $\B_n$, $n\in\N$, with $\beta_p(\B_n)\leq\beta$, for which the constant of Theorem \ref{t:A} is at least $n$. Their $\ell^p$-sum has UMD constant at most $\beta$, by Fubini's theorem, and contains each $\B_n$ isometrically, which contradicts Theorem \ref{t:A} for the $\ell^p$-sum. The same holds for Theorem \ref{t:HM}.

The Kalton--Peck space $Z_2$ of \cite{KP79} is a subquotient as above. Shakhmurov and Shahmurov showed that it is isomorphic to a quotient of a closed subspace of the UMD Banach lattice
\[
L^2(\T;\ell^{8/5})\oplus_2L^2(\T;\ell^{8/3})=\big[L^2(\T;\ell^{4/3})\oplus_2L^2(\T;\ell^4),L^2(\T;\ell^2)\oplus_2L^2(\T;\ell^2)\big]_{1/2},
\]
which is an intermediate UMD space, see \cite{SS26}*{Proposition 10.2}. In particular, $Z_2$ is a UMD space, a fact due to Kalton, see \cite{SS26}*{Section 1.2}, and it inherits the maximal inequality of Theorem \ref{t:A} from the theorem of Hyt\"onen and Lacey \cite{HL13}*{Theorem 1.1}, see also Rubio de Francia \cite{Rubio86} for UMD Banach lattices. The same observation, for Fourier series, is made in \cite{SSconv}*{Section 5.5}. On the other hand, according to \cite{SS26}*{Theorem 1.1}, the main result of that article, $Z_2$ is not isomorphic to any intermediate UMD space, as recalled in Subsection \ref{ss:compl}. This answers in the negative the question whether every UMD space is an intermediate UMD space, see \cite{SS26}*{Section 1.1} for its history, and shows that the intermediate UMD spaces, up to isomorphism, do not form a class stable under subquotients.

\subsection*{AI use declaration}
The author used Claude (Anthropic) in the research and in the writing of this article, as follows. The strategy of the proof is the author's and predates the use of AI. The time-frequency analysis is carried out with the sizes of single tiles, as in his previous work \cites{DDP13,DP14}, through a size lemma, the phase-space projections of \cite{DLMV} and pointwise estimates outside exceptional sets as in \cites{DP14,DDP14}. In this plan, the open step was a packing inequality for single tiles in every UMD space, Theorem \ref{t:B}. The starting ingredient for this step, Clarkson's inequality, which holds after renorming in every superreflexive space, was suggested by Claude. It is Lemma \ref{l:cl}, used throughout Sections \ref{s:orth} and \ref{s:pack}.

Claude was also used, within the author's strategy and under the author's direction, to work out certain details in Sections \ref{s:orth} and \ref{s:pw}. In Section \ref{s:orth}, these are the clusters, Lemmas \ref{l:cleanset} and \ref{l:cell}, and the cluster energy, Definition \ref{d:energy} and Lemma \ref{l:energy}, whose definitions Claude also helped to perfect. In Section \ref{s:pw}, this is the use of the single tile sizes in the phase-space projection, Lemma \ref{l:trunc} and Proposition \ref{p:psp}.  Claude was also used as a writing and \LaTeX{} assistant to produce the final version of the manuscript from the author's previous work, and provided editorial guidance throughout. ChatGPT (OpenAI) served, together with Claude, as a sounding board to improve the presentation.  The author independently  verified all mathematical arguments and references, and takes full responsibility for the content of the article.

\bibliographystyle{plain}
\bibliography{carlesonumd}
\end{document}